\documentclass[a4paper,reqno,11pt]{amsart}

\usepackage{amsmath,amsthm,amssymb}
\usepackage{cite}
\usepackage{appendix}
\usepackage{mathrsfs}
\usepackage{graphics,color}
\usepackage[latin1]{inputenc}
\usepackage[colorlinks=true,
            linkcolor=blue,
            urlcolor=blue,
            citecolor=blue,
            anchorcolor=blue]{hyperref}

\AtBeginDocument{%
  \raggedbottom
  \def\@textbottom{\vskip \z@ \@plus .0001fil}%
}
\makeatother

\makeatletter
\@namedef{subjclassname@2020}{\textup{2020} Mathematics Subject Classification}
\makeatother
\numberwithin{equation}{section}

\newtheorem{theorem}{Theorem}[section]
\newtheorem{lemma}[theorem]{Lemma}
\newtheorem{proposition}[theorem]{Proposition}
\newtheorem{corollary}[theorem]{Corollary}
\newtheorem{definition}[theorem]{Definition}

\newtheorem{remark}[theorem]{Remark}

\allowdisplaybreaks[4]

\begin{document}

\title[Multiple normalized solutions for a coupled fractional Schr\"odinger system]
{Multiple normalized solutions for a coupled fractional Schr\"odinger system with Sobolev-critical coupling}

\author{Shengbing Deng }
\address{School of Mathematics and Statistics, Southwest University, Chongqing 400715, People's Republic of China.}
\email{shbdeng@swu.edu.cn}

\author{Peng Liao $^*$}
\address{School of Mathematics and Statistics, Southwest University, Chongqing 400715, People's Republic of China.}
\email{liaopeng2022@163.com}

\footnotetext[1]{Corresponding author.}



\begin{abstract}
In this paper, we study normalized solutions of the coupled
fractional Schr\"odinger system
\begin{equation*}
\begin{cases}
(-\Delta)^s u+\lambda_1u
=\mu_1|u|^{p-2}u
+\nu\alpha|u|^{\alpha-2}u|v|^\beta,
& x\in\mathbb R^N,\\[1mm]
(-\Delta)^s v+\lambda_2v
=\mu_2|v|^{q-2}v
+\nu\beta|u|^\alpha|v|^{\beta-2}v,
& x\in\mathbb R^N,\\[1mm]
\displaystyle\int_{\mathbb R^N}|u|^2\,dx=a,
\qquad
\displaystyle\int_{\mathbb R^N}|v|^2\,dx=b,
\end{cases}
\end{equation*}
where $\frac12<s<1$, $N>2s$, $\mu_1,\mu_2,a,b>0$,
and $\lambda_1,\lambda_2\in\mathbb R$ are Lagrange
multipliers. We consider the mass-mixed regime
$2<p,q<2+4s/N$, $\alpha,\beta>1$, and
$\alpha+\beta=2_s^*:=2N/(N-2s)$.
For sufficiently small $\nu>0$, the system admits
two positive radial normalized solutions:
a local constrained minimizer, which is a ground state,
and a second solution of mountain-pass type.
We also establish sign properties of the Lagrange
multipliers associated with the local minimizer and prove
that the constructed Schwarz symmetric ground states
converge strongly in $H^s(\mathbb R^N)^2$, as
$\nu\to0^+$, to the pair of positive radial normalized
ground states of the decoupled scalar equations.
The proof combines fractional coupled rearrangement,
concentration--compactness via the Caffarelli--Silvestre
extension, and normalized bubble estimates that place
the mountain-pass level strictly below the critical
concentration threshold.
\end{abstract}

\maketitle
\vspace {-1cm}

\section{Introduction and statement of main result}
The motivation for the problem studied in this article arises from finding stationary
waves solutions of the following physical model:
\begin{equation}\label{eqn:time-dependent-origin-1}
\begin{cases}
(-\Delta)^s\phi_1
=i\dfrac{\partial \phi_1}{\partial t}
+\mu_1|\phi_1|^{p-2}\phi_1
+\nu\alpha |\phi_1|^{\alpha-2}\phi_1|\phi_2|^\beta,
& (x,t)\in\mathbb{R}^N\times\mathbb{R}^+,\\
(-\Delta)^s\phi_2
=i\dfrac{\partial \phi_2}{\partial t}
+\mu_2|\phi_2|^{q-2}\phi_2
+\nu\beta |\phi_1|^\alpha|\phi_2|^{\beta-2}\phi_2,
& (x,t)\in\mathbb{R}^N\times\mathbb{R}^+,\\
\phi_j(x,t)\to 0,\qquad |x|\to\infty,\quad j=1,2,
\end{cases}
\end{equation}
where $i$ represents the imaginary unit and $\phi_{j}:\mathbb{R}^N\times\mathbb{R}^+\to\mathbb{C}$ is the wave function of the $j$-th $(j=1,2)$ component, the mass of them represents the
number of particles of each component in the mean-field models for binary mixtures
of Bose-Einstein condensation, see \cite{Bagnato2015,Esry1997,Frantzeskakis2010} and references therein, $\mu_i$ and $\nu$ denote the intraspecies and
interspecies scattering lengths. The sign case for $\nu$ determines whether
the interaction between the states is attractive or repulsive, i.e., the
interaction is attractive if $\nu$ is positive, and the interaction is
repulsive if $\nu$ is negative.

An important solution, known as travelling or standing wave, is characterized by ansatz
\begin{equation}\label{eqn:definition-phi1-phi2-1}
\phi_1(x,t)=e^{i\lambda_1t}u(x),\qquad \phi_2(x,t)=e^{i\lambda_2t}v(x),
\end{equation}
for two unknown functions $u, v :\mathbb{R}^{N}\to \mathbb{R}$, where $\lambda_1, \lambda_2\in\mathbb{R}$. Because these
solutions are very similar to each other and retain their mass over time, it makes sense
to seek prescribed $L^{2}$- norm solutions (normalized  solution). Therefore, combining \eqref{eqn:time-dependent-origin-1} and \eqref{eqn:definition-phi1-phi2-1}, we arrive at the following fractional
Schr\"{o}dinger system
\begin{equation}\label{eqn:fractional-system}
\begin{cases}
(-\Delta)^s u+\lambda_1 u=\mu_1|u|^{p-2}u+\nu\alpha |u|^{\alpha-2}u|v|^\beta, & x\in \mathbb R^N,\\
(-\Delta)^s v+\lambda_2 v=\mu_2|v|^{q-2}v+\nu\beta |v|^{\beta-2}v|u|^\alpha, & x\in \mathbb R^N,\\
\displaystyle \int_{\mathbb R^N}|u|^2=a,
\qquad
\displaystyle \int_{\mathbb R^N}|v|^2=b,
\end{cases}
\end{equation}
where $\frac{1}{2}<s<1, N>2s, \lambda_1, \lambda_2$ are unknown constants, which will appear as
Lagrange multipliers, $2<p,q<2+\frac{4s}{N}, \alpha>1, \beta>1$, $\alpha+\beta=2_s^{*}:=\frac{2N}{N-2s}$ is the fractional Sobolev critical index, and $(-\Delta)^s $ is the fractional Laplacian is defined by
\begin{equation*}
(-\Delta)^s u(x)
=
C(N,s)\,\lim_{\varepsilon\to 0^{+}}
\int_{\mathbb{R}^N\setminus B_{\varepsilon}(x)}
\frac{u(x)-u(y)}{|x-y|^{N+2s}}\,dy,
\end{equation*}
where
\begin{equation*}
C(N,s)
=
\left(
\int_{\mathbb{R}^N}
\frac{1-\cos(\omega_1)}{|\omega|^{N+2s}}\,d\omega
\right)^{-1}.
\end{equation*}
For further properties of the operator,  we refer to \cite{DiNezzaPalatucciValdinoci2012}.

In recent years, coupled fractional Schr\"odinger systems have been extensively studied; see, for instance,
\cite{ColoradoOrtega2023,GuoHe2016,HePengPeng2017,GuoHe2017,ZhenHeXu2019}
and the references therein. More recently, considerable attention has been devoted to normalized solutions for fractional coupled systems. In this setting, the frequencies are determined as Lagrange multipliers associated with prescribed $L^2$-mass constraints, leading to a variational structure that differs substantially from that of fixed-frequency problems.

For problem \eqref{eqn:fractional-system}, Li et al. \cite{LiHeXuYang2020} considered the symmetric case
$p=q=2r$ and $\alpha=\beta=r$. Under the assumptions
$2s<N\leq4s$ and
$1+\frac{2s}{N}<r<\frac{N}{N-2s}$,
they established the existence of positive radially symmetric normalized solutions for sufficiently small or sufficiently large attractive coupling parameters, and proved the positivity of the corresponding Lagrange multipliers. Zhen et al. \cite{ZhenZhangRadulescu2021} studied the case
$p=q=\sigma+2$ and
$\alpha=\beta=\frac{\sigma+2}{2}$.
In the range
$\frac{4s}{N}<\sigma\leq\frac{4s}{N-2s}$,
they obtained positive radial normalized solutions for different regimes of the attractive coupling parameter by means of linking and mountain-pass arguments.

The mass-supercritical regime involving Sobolev-critical nonlinearities was further investigated by Zuo et al. \cite{ZuoRadulescu2022}. Their system contains both pure Sobolev-critical terms and general attractive product couplings. Under the assumption
$p,q,\alpha+\beta\in\left(2+\frac{4s}{N},2_s^*\right)$,
they proved the existence of positive radial normalized solutions for sufficiently large coupling strength and determined the signs of the associated Lagrange multipliers. In the fully critical case
$p=q=\alpha+\beta=2_s^*$,
they also established a nonexistence result for positive normalized solutions. More recently, Li et al. \cite{LiXuYang2026} studied a Sobolev-critical extension of \eqref{eqn:fractional-system} in the symmetric case
$p=q=r$ and $\alpha=\beta=\frac{r}{2}$,
where additional pure critical terms
$|u|^{2_s^*-2}u$ and $|v|^{2_s^*-2}v$
are present. Under suitable dimensional and exponent assumptions, they obtained normalized ground states and mountain-pass type solutions and described their asymptotic behavior as the prescribed masses tend to zero.

Related normalized fractional Schr\"odinger systems involving trapping potentials or linear couplings have also been considered; see
\cite{LiuZhangZuo2025,LiuZhangZuo2026,LiuZou2022,GuoLiang2025}
and the references therein.

Despite these developments, normalized solutions for problem
\eqref{eqn:fractional-system} with Sobolev-critical product coupling
remain much less understood. When
$\alpha+\beta=2_s^*$,
the interaction term
$\int_{\mathbb R^N}|u|^\alpha|v|^\beta\,dx$
has fractional Sobolev-critical growth and therefore leads to a genuine loss of compactness. In particular, even within the radially symmetric setting, the compact embedding of
$H_{\mathrm{rad}}^s(\mathbb R^N)$
is available only for subcritical Lebesgue exponents and hence does not yield compactness for the critical product term. Moreover, the coupled critical interaction allows the two components to concentrate simultaneously, which makes the analysis of the corresponding defect measures considerably more delicate. A further difficulty arises from the prescribed-mass constraints, since
$\lambda_1$ and $\lambda_2$ appear as unknown Lagrange multipliers and must
be controlled along the associated Palais--Smale sequences.

For comparison, we recall the corresponding local problem. When $s=1$,
problem \eqref{eqn:fractional-system} reduces to
\begin{equation}\label{eqn:laplacian-system}
\begin{cases}
 -\Delta u+\lambda_1 u
 =\mu_1|u|^{p-2}u+\nu\alpha |u|^{\alpha-2}u|v|^\beta,
 & x\in \mathbb R^N,\\
 -\Delta v+\lambda_2 v
 =\mu_2|v|^{q-2}v+\nu\beta |v|^{\beta-2}v|u|^\alpha,
 & x\in \mathbb R^N,\\
\displaystyle \int_{\mathbb R^N}|u|^2=a,
\qquad
\displaystyle \int_{\mathbb R^N}|v|^2=b.
\end{cases}
\end{equation}
This problem has been extensively studied. In the mass-subcritical regime
$p,q,\alpha+\beta<2+\frac{4}{N}$,
the constrained energy is coercive and bounded from below on the prescribed-mass constraint.
Consequently, global minimizers can typically be obtained by constrained minimization, and
the corresponding set of minimizers is orbitally stable; see
\cite{Bhattarai2016,CaoChernWei2011,GouJeanjean2016,NguyenWang2016,Ohta1996}
and the references therein.

In the pure mass-supercritical regime, particularly for
$N=3$, $p=q=4$, and $\alpha=\beta=2$,
the repulsive case was studied by Bartsch et al. \cite{BartschSoave2019},
who obtained infinitely many positive normalized solutions.
The attractive case was investigated by Bartsch et al.
\cite{BartschJeanjeanSoave2016} under mass-dependent restrictions on $\nu$,
which led to the question of determining the optimal range of the coupling parameter.
Further developments in this direction can be found in
\cite{BartschJeanjean2018,BartschZhongZou2021,JeanjeanZhangZhong2024,
Sirakov2007,WeiZhongZou2022}.

For the mass-mixed regime, characterized by
$\min\{p,q,\alpha+\beta\}<2+\frac{4}{N}<\max\{p,q,\alpha+\beta\}$,
Gou et al. \cite{GouJeanjean2018} obtained two positive normalized solutions
under suitable assumptions. In higher dimensions, however, the existence of the
second solution requires additional structural assumptions, since the lack of a
suitable Liouville-type theorem for $N\geq5$ makes the recovery of $L^2$-compactness
substantially more delicate; see also \cite{Ikoma2014}.
More recently, Guo et al. \cite{GuoHeShuaiZhong2026}
studied \eqref{eqn:laplacian-system} under $
N\geq3,
2<p,q<2+\frac4N, 
\alpha,\beta>1$ and $
\alpha+\beta=2^*.$
For sufficiently small $\nu>0$, they obtained a positive
normalized local minimizer and a second positive radial
normalized solution of mountain-pass type.
Their results extend the Sobolev-subcritical theory of
Gou and Jeanjean \cite{GouJeanjean2018} to critical product
coupling. They also established the ground-state property,
sign properties of the Lagrange multipliers, and the
decoupling limit, together with uniqueness and continuity
with respect to the prescribed masses in a small-coupling
regime. For related critical normalized problems, see
\cite{Soave2020JFA,BartschLiZou2023,ZhangZhongZhou2025}.

Motivated by the aforementioned works, we consider the nonlocal problem
\eqref{eqn:fractional-system} under
$
\frac12<s<1,  N>2s, 
2<p,q<2+\frac{4s}{N}, 
\alpha,\beta>1$ and $
\alpha+\beta=2_s^*.
$
This range includes $N=2$, where
$2_s^*=2/(1-s)<\infty$.
For sufficiently small $\nu>0$, we obtain a positive
normalized local minimizer, prove its ground-state
property, and construct a second positive radial normalized
solution of mountain-pass type. Moreover, the associated
Lagrange multipliers satisfy sign properties depending on
$N$ and $s$, and the local minimizers, chosen Schwarz
symmetric about the origin, converge strongly in
$H^s(\mathbb R^N)^2$ to the corresponding decoupled scalar
ground states as $\nu\to0^+$.

It is well known that to find the solutions of \eqref{eqn:fractional-system} means to look for the critical points of the energy functional
\begin{equation}\label{eqn:definition-energy-I-s}
I_{\nu}(u,v)
:=
\frac12([u]_s^2+[v]_s^2)
-\int_{\mathbb R^N}\Big(\frac{\mu_1}{p}|u|^p
+\frac{\mu_2}{q}|v|^q
+\nu |u|^\alpha |v|^\beta\,\Big)dx
\end{equation}
constrained to the set
\begin{equation}\label{eqn:definition-T-ab}
T(a,b):=
\left\{(u,v)\in H^s(\mathbb R^N)^2:
\|u\|_2^2=a,\ \|v\|_2^2=b\right\},
\qquad a,b\ge0.
\end{equation}
where $H^s(\mathbb{R}^N)$ be the
Sobolev space of function in $\mathbb{R}^N$ defined by
\[
H^s(\mathbb{R}^N)
:=
\left\{
u\in L^2(\mathbb{R}^N),
[u]_s^2
=
\|(-\Delta)^{\frac{s}{2}}u\|_2^2
=
\frac{C(N,s)}{2}
\iint_{\mathbb{R}^{2N}}
\frac{|u(x)-u(y)|^2}{|x-y|^{N+2s}}\,dx\,dy
<\infty
\right\},
\]
with the standard inner product
\[
(u, v)
=
\int_{\mathbb{R}^N}
\left[
(-\Delta)^{\frac{s}{2}}u\cdot (-\Delta)^{\frac{s}{2}}v
+
uv
\right]\,dx.
\]
and the corresponding norm is
$
\|u\|^2
=
 [u]_{s }^2
+
\|u\|_{L^2(\mathbb{R}^N)}^2
$.

We first establish a local variational structure for $I_\nu$ on the prescribed-mass
constraint. For sufficiently small $\nu>0$, the functional $I_{\nu}$ possesses a negative
local minimizing level below a positive energy barrier. By proving the compactness
of minimizing sequences at this level, we obtain a positive normalized local
minimizer. Our first main result is the following.

\begin{theorem}\label{thm:mass-subcritical-critical-1}
Let $ \frac{1}{2}<s<1$, $N>2s$, and   $\mu_1,\mu_2,a,b>0$.  Assume that $2<p,q<2+\frac{4s}{N},  \alpha>1, \beta>1,  \alpha+\beta=2_s^*$. Then there exist constants $\nu_0=\nu_0(a,b)>0$ and
$\rho_0=\rho_0(a,b)>0$ such that, for every $\nu\in(0,\nu_0)~\text{and}~(a_1,b_1)\in(0,a]\times(0,b],$
problem
\begin{equation}\label{eqn:fractional-system-1}
\left\{
\begin{aligned}
&(-\Delta)^s u+\lambda_1 u
=\mu_1 |u|^{p-2}u+\nu\alpha |u|^{\alpha-2}u|v|^\beta,
&&\text{in } \mathbb R^N,\\
&(-\Delta)^s v+\lambda_2 v
=\mu_2 |v|^{q-2}v+\nu\beta |v|^{\beta-2}v|u|^\alpha,
&&\text{in } \mathbb R^N,\\
&\int_{\mathbb R^N}u^2\,dx =a_1,\qquad
\int_{\mathbb R^N}v^2\,dx=b_1
\end{aligned}
\right.
\end{equation}
admits a positive normalized solution
\begin{equation*}
(u_0,v_0,\lambda_1,\lambda_2)\in H^s(\mathbb R^N)^2\times\mathbb R^2 .
\end{equation*}
Moreover, $(u_0,v_0)$ attains the local constrained minimum
\begin{equation*}
I_\nu(u_0,v_0)
=
m_{\nu,s}(a_1,b_1)
:=
\inf_{(u,v)\in A_{\rho_0}^{a_1,b_1}} I_\nu(u,v)
<0,
\end{equation*}
where
\begin{equation*}
A_{\rho_0}^{a_1,b_1}
:=
\left\{
(u,v)\in T(a_1,b_1):
[u]_s^2+[v]_s^2<\rho_0
\right\}.
\end{equation*}
In addition, $u_0$ and $v_0$ are Schwarz symmetric; in particular, they are radially symmetric and radially nonincreasing.
\end{theorem}

We next determine the sign of the Lagrange multipliers associated with the local minimizer obtained in Theorem \ref{thm:mass-subcritical-critical-1}.
A Liouville-type argument for the fractional Laplacian naturally separates the analysis into the cases $2s<N\leq 4s$ and $N>4s$.

\begin{theorem}\label{thm:positive-solution-1}
Fix $\nu\in(0,\nu_0)$ and $(a_1,b_1)\in(0,a]\times(0,b]$, where $\nu_0$ is given by Theorem \ref{thm:mass-subcritical-critical-1}.
Let $(u_0,v_0,\lambda_1,\lambda_2)$
be the positive normalized solution obtained in Theorem \ref{thm:mass-subcritical-critical-1}.
Then the following assertions hold:
\begin{enumerate}
    \item[(i)] If $2s<N\leq 4s$, then $\lambda_1>0$ and $\lambda_2>0$.

    \item[(ii)] If $N>4s$, then $\lambda_1\geq0$ and $\lambda_2\geq0$, and at least one of them is positive.
    Moreover, $\lambda_1>0$ whenever $p\leq \frac{2N-2s}{N-2s}$, and $\lambda_2>0$ whenever $q\leq \frac{2N-2s}{N-2s}$.
\end{enumerate}
\end{theorem}

We now prove that the local minimizer obtained in Theorem \ref{thm:mass-subcritical-critical-1} has the least energy among all normalized solutions.

\begin{theorem}\label{thm:ground-state-1}
Fix $\nu\in(0,\nu_0)$ and $(a_1,b_1)\in(0,a]\times(0,b]$, where $\nu_0$ is given by Theorem \ref{thm:mass-subcritical-critical-1}.
Let $(u_0,v_0,\lambda_1,\lambda_2)$ be the positive normalized solution obtained in Theorem \ref{thm:mass-subcritical-critical-1}.
Then $(u_0,v_0)$ is a ground state solution of problem \eqref{eqn:fractional-system-1}.
More precisely, $m_{\nu,s}(a_1,b_1)$ is the least energy among all normalized solutions of \eqref{eqn:fractional-system-1}.
\end{theorem}

\begin{remark}\label{rek:ground-state-2}
Theorem \ref{thm:ground-state-1} is stated for $(a_1,b_1)\in(0,a]\times(0,b]$, in accordance with the genuine coupled nature of problem \eqref{eqn:fractional-system-1}.
When exactly one of the two masses is zero, the level $m_{\nu,s}(a_1,b_1)$ is defined in the same way by restricting $I_\nu$ to the corresponding degenerate constraint, where the component with zero mass is identically zero.
In this case, the coupled system reduces to the associated scalar normalized fractional equation.
We shall use this convention in the monotonicity argument for $m_{\nu,s}$ and in the compactness analysis of minimizing sequences, namely for
$
(a_1,b_1)\in[0,a]\times[0,b]\setminus\{(0,0)\}.
$
\end{remark}

The following result describes the limit, as $\nu\to0^+$,
of the nonnegative Schwarz symmetric minimizers constructed
in Theorem~\ref{thm:mass-subcritical-critical-1}.

\begin{theorem}\label{thm:radial-solution-1}
Under the assumptions of
Theorem~\ref{thm:ground-state-1}, let
$(a_1,b_1)\in[0,a]\times[0,b]\setminus\{(0,0)\}$.
For each $\nu\in(0,\nu_0)$, if $a_1,b_1>0$, let
$\bigl(u_\nu^{a_1,b_1},v_\nu^{a_1,b_1}\bigr)$
be the nonnegative Schwarz symmetric local minimizer
attaining $m_{\nu,s}(a_1,b_1)$ constructed in
Theorem~\ref{thm:mass-subcritical-critical-1}.
If $a_1b_1=0$, set
\begin{equation*}
\bigl(u_\nu^{a_1,b_1},v_\nu^{a_1,b_1}\bigr)
:=
\begin{cases}
(0,w_{q,\mu_2,b_1}), & a_1=0,\\
(w_{p,\mu_1,a_1},0), & b_1=0.
\end{cases}
\end{equation*}
Then, as $\nu\to0^+$,
\begin{equation*}
\bigl(u_\nu^{a_1,b_1},v_\nu^{a_1,b_1}\bigr)
\longrightarrow
\bigl(w_{p,\mu_1,a_1},w_{q,\mu_2,b_1}\bigr)
\quad\text{in }H^s(\mathbb R^N)^2.
\end{equation*}
Here, for $r\in\{p,q\}$ and $\mu,c>0$,
$w_{r,\mu,c}$ denotes the unique positive radial
normalized solution of
\begin{equation*}
\begin{cases}
(-\Delta)^s w+\lambda w=\mu w^{r-1}
& \text{in }\mathbb R^N,\\
w\in H^s(\mathbb R^N),\qquad \|w\|_2^2=c,
\end{cases}
\end{equation*}
with $w_{r,\mu,0}=0$.
\end{theorem}

We finally state the second existence result. In the present mass-subcritical
and Sobolev critical coupled case, compactness for the mountain-pass sequence
requires a precise estimate of the minimax level. The following theorem establishes
the existence of a second positive radial normalized solution of mountain-pass type.

\begin{theorem}\label{thm:Fractional-mountain-pass-solution}
Under the assumptions of Theorem \ref{thm:ground-state-1}. Then, for every $ (a_1,b_1)\in(0,a]\times(0,b]$,  problem \eqref{eqn:fractional-system-1} admits a second positive radial normalized solution
$
(\bar u,\bar v,\bar\lambda_1,\bar\lambda_2) \in H^s(\mathbb R^N)^2\times\mathbb R^2
$, which is distinct from the ground-state solution obtained in Theorem \ref{thm:ground-state-1}. Moreover, $(\bar u,\bar v)$ is obtained at a mountain-pass level and satisfies
\begin{equation*}
0<I(\bar u,\bar v) < m_{\nu,s}(a_1,b_1) + \frac{2s}{N-2s}\, \nu^{-\frac{N-2s}{2s}}\, \alpha^{-\frac{\alpha(N-2s)}{4s}}\, \beta^{-\frac{\beta(N-2s)}{4s}}\, S_s^{\frac{N}{2s}}.
\end{equation*}
\end{theorem}

We now describe the estimates needed to implement the
variational approach of \cite{GuoHeShuaiZhong2026}
in the fractional setting.

For the coupled rearrangement introduced in
\cite{Shibata2017}, the fractional
P\'olya--Szeg\"o inequality \cite{AlmgrenLieb1989}
provides the corresponding non-strict seminorm estimate.
By the Caffarelli--Silvestre extension
\cite{CaffarelliSilvestre2007}, the strict rearrangement
inequality on horizontal slices, and an $L^2$
difference-quotient estimate in the extension variable,
we further prove
\begin{equation*}
[\{u,v\}^*]_s^2<[u]_s^2+[v]_s^2
\end{equation*}
for nonzero, nonnegative, radially symmetric and
radially non-increasing $u,v\in H^s(\mathbb R^N)$;
see Lemma~\ref{rek:strict-m-a-b-1}.
This establishes strict subadditivity whenever the
corresponding local minimizing levels are attained.

For compactness, the weighted energy defect measures
are defined on $\overline{\mathbb R^{N+1}_+}$,
whereas the critical nonlinear defect measures lie
on $\mathbb R^N$.
By localizing the extension equations,
Lemma~\ref{lem:Localization-fractional-energy}
identifies the boundary energy atoms in terms of
the mixed concentration masses.
Together with the fractional Sobolev trace inequality
and energy splitting, these identities exclude critical
concentration at the relevant variational levels; see
also \cite{PalatucciPisante2014,YanYangYu2015}.
The prescribed masses are then recovered through the
strict monotonicity of the local minimizing levels
and, for the mountain-pass solution, a comparison path
constructed by coupled rearrangement.

To estimate the mountain-pass level, we adapt the
normalized bubble construction of
\cite{GuoHeShuaiZhong2026} to fractional Sobolev bubbles.
The normalization corrections involve the orders
$n^{-(N-2s)/2}$ and $n^{-2s}$, whose relative size
changes at $N=6s$.
For $2s<N<6s$, the Euler--Lagrange equations and the
maximizing relation for the limiting bubble energy
cancel the leading normalization terms, leaving a
negative mixed-interaction contribution.
For $N\geq6s$, the negative contributions of the
subcritical pure powers dominate the normalization
error. Consequently,
Proposition~\ref{pro:Hn-tn-n-1} establishes
\begin{equation}\label{eqn:M-m-a1-b1-1}
0<M_{\nu,s}(a_1,b_1)
<
m_{\nu,s}(a_1,b_1)
+
\frac{2s}{N-2s}
\nu^{-\frac{N-2s}{2s}}
\alpha^{-\frac{\alpha(N-2s)}{4s}}
\beta^{-\frac{\beta(N-2s)}{4s}}
S_s^{\frac{N}{2s}}.
\end{equation}
Combining \eqref{eqn:M-m-a1-b1-1} with the concentration
estimates and the recovery of the prescribed masses
gives strong convergence of the mountain-pass sequence
in $H^s(\mathbb R^N)^2$.

The rest of the paper is organized as follows. In Section 2, we study the local
minimization problem on the prescribed-mass constraint. We establish the existence
of a local minimizer, determine the signs of the associated Lagrange multipliers,
prove its ground-state characterization, and analyze its asymptotic behavior as
$\nu\to0^+$. In Section 3, we construct a second positive radial normalized
solution by means of a mountain-pass argument. The key point is to show that the
mountain-pass level lies strictly below the fractional Sobolev critical bubbling
threshold. Appendix A collects several auxiliary results used in the proofs.

\textbf{Notations and conventions:}
\begin{itemize}
\item For $1\le r<\infty$, we write
\begin{equation*}
\|u\|_r
:=
\left(\int_{\mathbb R^N}|u|^r\,dx\right)^{1/r}.
\end{equation*}
For real-valued $u$, we set
$u^+:=\max\{u,0\}$ and $u^-:=\max\{-u,0\}$.

\item We equip $H^s(\mathbb R^N)$ with the norm
$\|u\|_{H^s}^2:=[u]_s^2+\|u\|_2^2$,
denote its continuous dual by $(H^s(\mathbb R^N))^{-1}$,
and write
$H^s(\mathbb R^N)^2:=H^s(\mathbb R^N)\times H^s(\mathbb R^N)$.
We denote its radial subspace by
$H_{\mathrm{rad}}^s(\mathbb R^N)$.

\item We define $D^{s,2}(\mathbb R^N)$ as the completion
of $C_c^\infty(\mathbb R^N)$ under the norm
$\|u\|_{D^{s,2}}:=[u]_s$ and set
\begin{equation*}
S_s
:=
\inf_{w\in D^{s,2}(\mathbb R^N)\setminus\{0\}}
\frac{[w]_s^2}{\|w\|_{2_s^*}^2}.
\end{equation*}

\item For $a,b>0$ and $T(a,b)$ defined in
\eqref{eqn:definition-T-ab}, set
\begin{equation*}
T_{\mathrm{rad}}(a,b)
:=
T(a,b)\cap\bigl(H_{\mathrm{rad}}^s(\mathbb R^N)\bigr)^2.
\end{equation*}

\item We write $\mathbb R^{N+1}_+:=\mathbb R^N\times(0,\infty)$.
For $X=\mathbb R^N$ or $X=\overline{\mathbb R^{N+1}_+}$,
$\mathcal M(X)=C_0(X)^*$ denotes the space of finite
signed Radon measures, where $C_0(X)$ consists of
continuous functions vanishing at infinity,
with the supremum norm. We use the weak-$*$ convergence
\begin{equation*}
\mu_n\rightharpoonup^*\mu
\quad\Longleftrightarrow\quad
\int_X\varphi\,d\mu_n\longrightarrow\int_X\varphi\,d\mu
\quad\text{for every }\varphi\in C_0(X).
\end{equation*}

\item Constants $C,c>0$ may vary from line to line.
For positive sequences $\{a_n\}$ and $\{b_n\}$,
$a_n\asymp b_n$ means
$c\,b_n\le a_n\le C\,b_n$
for all sufficiently large $n$, with $c,C$
independent of $n$.
For $\sigma>0$, we use
\begin{equation*}
\begin{aligned}
R_n=O(n^{-\sigma})
&\quad\Longleftrightarrow\quad
\limsup_{n\to\infty}n^\sigma|R_n|<\infty,\\
R_n=o(n^{-\sigma})
&\quad\Longleftrightarrow\quad
n^\sigma R_n\longrightarrow0.
\end{aligned}
\end{equation*}
\end{itemize}

\section{Local minimizer and a sequence of properties}
In this section, we construct a local minimizer of $I_\nu$
on $T(a_1,b_1)$ for sufficiently small $\nu>0$,
establish its ground-state property and sign properties
of the associated Lagrange multipliers, and characterize
its asymptotic profile as $\nu\to0^+$.

\begin{lemma}\label{lem:estimate-m-leq-I}
There exist $\nu_0,k_0,\rho_0>0$ such that for every
$(a_1,b_1)\in[0,a]\times[0,b]\setminus\{(0,0)\}$ and
$\nu\in(0,\nu_0)$,
\begin{equation*}
-\infty
<
m_{\nu,s}(a_1,b_1)
:=
\inf_{(u,v)\in A_{\rho_0}^{a_1,b_1}} I_\nu(u,v)
<
0
<
k_0
\leq
\inf_{(u,v)\in B_{\rho_0}^{a_1,b_1}} I_\nu(u,v),
\end{equation*}
where
\begin{equation*}
A_{\rho_0}^{a_1,b_1}
:=
\left\{(u,v)\in T(a_1,b_1):
[u]_s^2+[v]_s^2<\rho_0\right\}
\end{equation*}
and
\begin{equation*}
B_{\rho_0}^{a_1,b_1}
:=
\left\{(u,v)\in T(a_1,b_1):
\rho_0\leq[u]_s^2+[v]_s^2\leq2\rho_0\right\}.
\end{equation*}
\end{lemma}

\begin{proof}
We first recall the fractional Gagliardo--Nirenberg
inequality \cite{DiNezzaPalatucciValdinoci2012}:
for every $2<r<2_s^*$, there exists $C_r>0$,
depending only on $N,s,r$, such that
\begin{equation}\label{eqn:definition-GN-1}
\|u\|_r^r
\leq
C_r\|u\|_2^{r-\frac{\gamma_r}{s}}
[u]_s^{\frac{\gamma_r}{s}},
\qquad u\in H^s(\mathbb R^N),
\end{equation}
where $\gamma_r=\frac{N(r-2)}{2}$.

For $(u,v)\in T(a_1,b_1)$ and $t>0$, consider the
$L^2$-preserving scaling
\begin{equation*}
(t\star u)(x):=t^{\frac N2}u(tx).
\end{equation*}
For any $\rho_0>0$, one has
$(t\star u,t\star v)\in A_{\rho_0}^{a_1,b_1}$
for all sufficiently small $t>0$. Moreover,
\begin{equation}\label{eqn:scaling-energy-local}
\begin{aligned}
I_\nu(t\star u,t\star v)
&=
\frac12 t^{2s}\bigl([u]_s^2+[v]_s^2\bigr)
-\frac{\mu_1}{p}t^{\gamma_p}\|u\|_p^p
-\frac{\mu_2}{q}t^{\gamma_q}\|v\|_q^q
-\nu t^{s2_s^*}
\int_{\mathbb R^N}|u|^\alpha|v|^\beta\,dx.
\end{aligned}
\end{equation}
Since $p,q\in(2,2+\frac{4s}{N})$ and
$(a_1,b_1)\neq(0,0)$,
\begin{equation*}
0<\gamma_p,\gamma_q<2s,
\qquad
\|u\|_p^p+\|v\|_q^q>0.
\end{equation*}
Hence, \eqref{eqn:scaling-energy-local} implies
$I_\nu(t\star u,t\star v)<0$ for all sufficiently
small $t>0$, and therefore
$m_{\nu,s}(a_1,b_1)<0$.

We next establish a uniform positive lower bound
on $B_{\rho_0}^{a_1,b_1}$.
Since $\alpha+\beta=2_s^*$, H\"{o}lder's inequality and
the fractional Sobolev inequality imply
\begin{equation*}
\int_{\mathbb R^N}|u|^\alpha|v|^\beta\,dx
\leq
\|u\|_{2_s^*}^\alpha\|v\|_{2_s^*}^\beta
\leq
S_s^{-\frac{2_s^*}{2}}[u]_s^\alpha[v]_s^\beta.
\end{equation*}
For $(u,v)\in B_{\rho_0}^{a_1,b_1}$,
\eqref{eqn:definition-GN-1}, together with
$a_1\leq a$, $b_1\leq b$ and
$p-\frac{\gamma_p}{s},q-\frac{\gamma_q}{s}>0$,
gives
\begin{equation*}
\begin{aligned}
I_\nu(u,v)
&\geq
\frac12\bigl([u]_s^2+[v]_s^2\bigr)
-\frac{\mu_1C_p}{p}
\|u\|_2^{p-\frac{\gamma_p}{s}}
[u]_s^{\frac{\gamma_p}{s}}
-\frac{\mu_2C_q}{q}
\|v\|_2^{q-\frac{\gamma_q}{s}}
[v]_s^{\frac{\gamma_q}{s}}
-\nu S_s^{-\frac{2_s^*}{2}}
[u]_s^\alpha[v]_s^\beta\\
&\geq
\frac{\rho_0}{2}
-\frac{\mu_1C_p}{p}
a^{\frac p2-\frac{\gamma_p}{2s}}
(2\rho_0)^{\frac{\gamma_p}{2s}}
-\frac{\mu_2C_q}{q}
b^{\frac q2-\frac{\gamma_q}{2s}}
(2\rho_0)^{\frac{\gamma_q}{2s}}
-\nu S_s^{-\frac{2_s^*}{2}}
(2\rho_0)^{\frac{2_s^*}{2}}.
\end{aligned}
\end{equation*}
For $\rho>0$, set
\begin{equation*}
\begin{aligned}
h_\nu(\rho)
:=
\frac12
&-\frac{2^{\frac{\gamma_p}{2s}}\mu_1C_p}{p}
a^{\frac p2-\frac{\gamma_p}{2s}}
\rho^{\frac{\gamma_p-2s}{2s}}-\frac{2^{\frac{\gamma_q}{2s}}\mu_2C_q}{q}
b^{\frac q2-\frac{\gamma_q}{2s}}
\rho^{\frac{\gamma_q-2s}{2s}}
-2^{\frac{2_s^*}{2}}\nu
S_s^{-\frac{2_s^*}{2}}
\rho^{\frac{2_s^*-2}{2}}.
\end{aligned}
\end{equation*}
Thus,
\begin{equation*}
I_\nu(u,v)\geq\rho_0h_\nu(\rho_0),
\qquad (u,v)\in B_{\rho_0}^{a_1,b_1}.
\end{equation*}

Since $\gamma_p,\gamma_q<2s$, we may choose
$\rho_0=\rho_0(a,b)>0$ sufficiently large that
\begin{equation}\label{eqn:estiamte-h-1}
\begin{aligned}
\frac12
-\frac{2^{\frac{\gamma_p}{2s}}\mu_1C_p}{p}
a^{\frac p2-\frac{\gamma_p}{2s}}
\rho_0^{\frac{\gamma_p-2s}{2s}}-\frac{2^{\frac{\gamma_q}{2s}}\mu_2C_q}{q}
b^{\frac q2-\frac{\gamma_q}{2s}}
\rho_0^{\frac{\gamma_q-2s}{2s}}
>\frac14.
\end{aligned}
\end{equation}
This choice is independent of
$(a_1,b_1)\in[0,a]\times[0,b]\setminus\{(0,0)\}$.
With $\rho_0$ fixed, choose $\nu_0=\nu_0(a,b)>0$
sufficiently small that
\begin{equation*}
h_{\nu_0}(\rho_0)>0.
\end{equation*}
Since $h_\nu(\rho_0)\geq h_{\nu_0}(\rho_0)$ for
$0<\nu<\nu_0$, setting
$k_0:=\rho_0h_{\nu_0}(\rho_0)>0$ gives
\begin{equation*}
I_\nu(u,v)\geq k_0,
\qquad (u,v)\in B_{\rho_0}^{a_1,b_1},
\end{equation*}
uniformly for
$(a_1,b_1)\in[0,a]\times[0,b]\setminus\{(0,0)\}$
and $\nu\in(0,\nu_0)$.

Finally, by \eqref{eqn:definition-GN-1},
H\"{o}lder's inequality and the fractional Sobolev
inequality,
\begin{equation*}
\begin{aligned}
m_{\nu,s}(a_1,b_1)
&\geq
-\frac{\mu_1C_p}{p}
a^{\frac p2-\frac{\gamma_p}{2s}}
\rho_0^{\frac{\gamma_p}{2s}}
-\frac{\mu_2C_q}{q}
b^{\frac q2-\frac{\gamma_q}{2s}}
\rho_0^{\frac{\gamma_q}{2s}}\\
&\quad
-\nu_0S_s^{-\frac{2_s^*}{2}}
\rho_0^{\frac{2_s^*}{2}}
>-\infty.
\end{aligned}
\end{equation*}
Together with $m_{\nu,s}(a_1,b_1)<0$, this completes
the proof.
\end{proof}

For $(a_1,b_1)=(0,0)$, we extend the definitions by setting $
A_{\rho_0}^{0,0}:=\{(0,0)\}$ and $
m_{\nu,s}(0,0):=0.$

\begin{remark}\label{rem:m-A-a-b}
With the notation introduced in Lemma~\ref{lem:estimate-m-leq-I}, for every
$(a_1,b_1)\in [0,a]\times[0,b]\setminus\{(0,0)\}$ and
$\nu\in(0,\nu_0)$, we have
\begin{equation}\label{eqn:m-A-a-b-1}
m_{\nu,s}(a_1,b_1)
=
\inf_{(u,v)\in A_{\rho_0}^{a_1,b_1}} I_\nu(u,v)
=
\inf_{(u,v)\in A_{2\rho_0}^{a_1,b_1}} I_\nu(u,v).
\end{equation}
\end{remark}

We recall the coupled rearrangement introduced by Shibata~\cite{Shibata2017}.
In the fractional setting, we shall also use the fractional P\'olya--Szeg\"o
inequality~\cite{AlmgrenLieb1989}. Let $u$ and $v$ be two Borel measurable
functions on $\mathbb R^N$ which vanish at infinity. For $t>0$, define
\begin{equation*}
A^*(u,v,t):=B(0,r),
\end{equation*}
where $r\geq 0$ is chosen so that $
\operatorname{mes}(B(0,r))
=
\operatorname{mes}(\{|u|>t\})
+
\operatorname{mes}(\{|v|>t\})$.
The coupled rearrangement of $u$ and $v$ is defined by $
\{u,v\}^*(x)
:=
\int_0^\infty \chi_{A^*(u,v,t)}(x)\,dt$. Then, we have the following results.

\begin{lemma}\label{lem:estiamte-u-v-1}
The coupled rearrangement $\{u,v\}^*$ satisfies the following properties.
\begin{enumerate}
\item[(i)] $\{u,v\}^*$ is radially symmetric,
radially non-increasing, and lower semi-continuous.
For every $t>0$,
\begin{equation*}
\bigl\{x\in\mathbb R^N:\{u,v\}^*(x)>t\bigr\}
=
A^*(u,v,t).
\end{equation*}

\item[(ii)] Let $\Phi:[0,\infty)\to[0,\infty)$ be
non-decreasing, lower semi-continuous, continuous at $0$,
and satisfy $\Phi(0)=0$. Then
\begin{equation*}
\{\Phi(|u|),\Phi(|v|)\}^*
=
\Phi(\{u,v\}^*).
\end{equation*}

\item[(iii)] For every $1\le p<\infty$,
\begin{equation*}
\|\{u,v\}^*\|_p^p
=
\|u\|_p^p+\|v\|_p^p.
\end{equation*}

\item[(iv)] If $u,v\in H^s(\mathbb R^N)$, then
$\{u,v\}^*\in H^s(\mathbb R^N)$ and
\begin{equation*}
\bigl[\{u,v\}^*\bigr]_s^2
\le
[u]_s^2+[v]_s^2.
\end{equation*}

\item[(v)] For nonnegative Borel measurable functions
$u_1,u_2,v_1,v_2$ vanishing at infinity,
\begin{equation*}
\int_{\mathbb R^N}(u_1v_1+u_2v_2)\,dx
\le
\int_{\mathbb R^N}
\{u_1,u_2\}^*\{v_1,v_2\}^*\,dx.
\end{equation*}
\end{enumerate}
\end{lemma}

\begin{proof}
Assertions (i), (ii), (iii), and (v) follow from
\cite[Lemma 2.4]{GuoHeShuaiZhong2026}.
It remains to prove (iv).

First, let $u,v\in C_c^\infty(\mathbb R^N)$ be nonnegative.
Choose $z\in\mathbb R^N$ such that
$\operatorname{supp}u\cap\operatorname{supp}v_z=\varnothing$,
where $v_z(x):=v(x-z)$, and set $w_z:=u+v_z$.
For every $t>0$,
\begin{equation*}
\operatorname{mes}\{w_z>t\}
=
\operatorname{mes}\{u>t\}
+
\operatorname{mes}\{v>t\},
\end{equation*}
so $w_z^*=\{u,v\}^*$.
Since $uv_z=0$ and $[v_z]_s=[v]_s$,
\begin{equation*}
\begin{aligned}
\bigl[w_z\bigr]_s^2
=
[u]_s^2+[v]_s^2
-2C(N,s)
\iint_{\mathbb R^N\times\mathbb R^N}
\frac{u(x)v_z(y)}{|x-y|^{N+2s}}\,dx\,dy\le [u]_s^2+[v]_s^2.
\end{aligned}
\end{equation*}
By the fractional P\'olya--Szeg\"o inequality
\cite{AlmgrenLieb1989,DeNapoliFernandezBonderSalort2021},
\begin{equation*}
\bigl[\{u,v\}^*\bigr]_s^2
=
[w_z^*]_s^2
\le [w_z]_s^2
\le [u]_s^2+[v]_s^2.
\end{equation*}

Now let $u,v\in H^s(\mathbb R^N)$ be nonnegative.
By cutoff and mollification, choose nonnegative
$u_n,v_n\in C_c^\infty(\mathbb R^N)$ such that
\begin{equation*}
u_n\to u,\qquad v_n\to v
\quad\text{in }H^s(\mathbb R^N).
\end{equation*}
By (iii) and (v),
\begin{equation*}
\bigl\|\{u_n,v_n\}^*-\{u,v\}^*\bigr\|_2^2
\le
\|u_n-u\|_2^2+\|v_n-v\|_2^2
\longrightarrow0.
\end{equation*}
Passing to a subsequence, the convergence also holds
almost everywhere. Hence, Fatou's lemma yields
\begin{equation*}
\bigl[\{u,v\}^*\bigr]_s^2
\le
\liminf_{n\to\infty}
\bigl[\{u_n,v_n\}^*\bigr]_s^2\le
\lim_{n\to\infty}\bigl([u_n]_s^2+[v_n]_s^2\bigr)
=
[u]_s^2+[v]_s^2.
\end{equation*}
Together with (iii), this proves
$\{u,v\}^*\in H^s(\mathbb R^N)$.

Finally, for arbitrary real-valued
$u,v\in H^s(\mathbb R^N)$,
$\{u,v\}^*=\{|u|,|v|\}^*$ and
$[|u|]_s\le [u]_s$, $[|v|]_s\le [v]_s$.
Therefore,
\begin{equation*}
\bigl[\{u,v\}^*\bigr]_s^2
=
\bigl[\{|u|,|v|\}^*\bigr]_s^2
\le
[|u|]_s^2+[|v|]_s^2
\le
[u]_s^2+[v]_s^2,
\end{equation*}
which proves (iv).
\end{proof}

For $u\in H^s(\mathbb R^N)$, let $\tilde u$ denote
its Caffarelli--Silvestre extension
\cite{CaffarelliSilvestre2007}, namely the finite-energy
weak solution of
\begin{equation*}
\begin{cases}
-\operatorname{div}(y^{1-2s}\nabla\tilde u)=0,
& \text{in }\mathbb R^{N+1}_+,\\
\tilde u=u,
& \text{on }\mathbb R^N\times\{0\},
\end{cases}
\end{equation*}
where the boundary condition is understood in the trace sense.
With $\kappa_s>0$ fixed by the normalization of $[\,\cdot\,]_s$,
the weighted Dirichlet principle gives
\begin{equation*}
[u]_s^2
=
\kappa_s
\int_{\mathbb R^{N+1}_+}
y^{1-2s}|\nabla\tilde u|^2\,dx\,dy
\le
\kappa_s
\int_{\mathbb R^{N+1}_+}
y^{1-2s}|\nabla\tilde w|^2\,dx\,dy
\end{equation*}
for every finite-energy extension $\tilde w$ of $u$.
Moreover,
\begin{equation*}
(-\Delta)^s u
=
-\kappa_s\lim_{y\to0^+}
y^{1-2s}\partial_y\tilde u
\quad\text{in }(H^s(\mathbb R^N))^{-1},
\end{equation*}
and, for every $\varphi\in H^s(\mathbb R^N)$,
\begin{equation*}
\langle(-\Delta)^s u,\varphi\rangle
=
\kappa_s
\int_{\mathbb R^{N+1}_+}
y^{1-2s}
\nabla\tilde u\cdot\nabla\tilde\varphi\,dx\,dy,
\end{equation*}
where $\tilde\varphi$ is the Caffarelli--Silvestre
extension of $\varphi$.

We next combine the weighted Dirichlet principle
with the strict coupled rearrangement inequality
in $H^1(\mathbb R^N)$ to establish the following
fractional analogue.

\begin{lemma}\label{rek:strict-m-a-b-1}
Let $u,v\in H^s(\mathbb R^N)\setminus\{0\}$
be nonnegative, radially symmetric, and radially
non-increasing. Then
\begin{equation*}
\bigl[\{u,v\}^*\bigr]_s^2
<
[u]_s^2+[v]_s^2.
\end{equation*}
\end{lemma}
\begin{proof}
Let $\tilde u,\tilde v$ be the Caffarelli--Silvestre
extensions of $u,v$, and set
\begin{equation*}
\tilde w(x,y)
:=
\{\tilde u(\cdot,y),\tilde v(\cdot,y)\}^*(x),
\qquad y>0.
\end{equation*}
By the Poisson representation
\cite[Section 2.4]{CaffarelliSilvestre2007},
for each $y>0$, the functions
$\tilde u(\cdot,y),\tilde v(\cdot,y)$ belong to
$H^1(\mathbb R^N)\cap C^\infty(\mathbb R^N)$
and are positive, radially symmetric, and radially
non-increasing. Hence, by
\cite[Lemma 2.4(iv)]{GuoHeShuaiZhong2026},
\begin{equation*}
\|\nabla_x\tilde w(\cdot,y)\|_2^2
<
\|\nabla_x\tilde u(\cdot,y)\|_2^2
+
\|\nabla_x\tilde v(\cdot,y)\|_2^2,
\qquad y>0.
\end{equation*}
By Lemma~\ref{lem:estiamte-u-v-1}(iii), (v),
for $y,y+h>0$,
\begin{equation*}
\|\tilde w(\cdot,y+h)-\tilde w(\cdot,y)\|_2^2\le
\|\tilde u(\cdot,y+h)-\tilde u(\cdot,y)\|_2^2
+
\|\tilde v(\cdot,y+h)-\tilde v(\cdot,y)\|_2^2.
\end{equation*}
Since $\tilde u,\tilde v\in
C^1((0,\infty);L^2(\mathbb R^N))$,
$\tilde w$ is locally Lipschitz as an $L^2(\mathbb R^N)$-valued
map. Therefore,
\begin{equation*}
\tilde w\in H^1_{\mathrm{loc}}
((0,\infty);L^2(\mathbb R^N)),
\qquad
\|\partial_y\tilde w(\cdot,y)\|_2^2
\le
\|\partial_y\tilde u(\cdot,y)\|_2^2
+
\|\partial_y\tilde v(\cdot,y)\|_2^2
\end{equation*}
for almost every $y>0$.
Moreover, Lemma~\ref{lem:estiamte-u-v-1}(iii), (v) implies
\begin{equation*}
\|\tilde w(\cdot,y)-\{u,v\}^*\|_2^2
\le
\|\tilde u(\cdot,y)-u\|_2^2
+
\|\tilde v(\cdot,y)-v\|_2^2
\longrightarrow0
\quad\text{as }y\to0^+.
\end{equation*}
Thus $\tilde w$ is a finite-energy extension of
$\{u,v\}^*$.
By the weighted Dirichlet principle,
\begin{equation*}
\begin{aligned}
\bigl[\{u,v\}^*\bigr]_s^2
&\le
\kappa_s
\int_{\mathbb R^{N+1}_+}
y^{1-2s}|\nabla\tilde w|^2\,dx\,dy\\
&<
\kappa_s
\int_{\mathbb R^{N+1}_+}
y^{1-2s}
\bigl(|\nabla\tilde u|^2+|\nabla\tilde v|^2\bigr)
\,dx\,dy\\
&=
[u]_s^2+[v]_s^2.
\end{aligned}
\end{equation*}
\end{proof}

Let $\alpha,\beta\ge1$, and let $u_1,u_2,v_1,v_2$
be Borel measurable functions vanishing at infinity.
Applying Lemma~\ref{lem:estiamte-u-v-1}(v), followed by
(ii) with $\Phi(t)=t^\alpha$ and $\Phi(t)=t^\beta$,
we obtain
\begin{equation}\label{eqn:u-v-alpha-beta-1}
\begin{aligned}
\int_{\mathbb{R}^{N}}
\left(|u_{1}|^{\alpha}|v_{1}|^{\beta}
+|u_{2}|^{\alpha}|v_{2}|^{\beta}\right) dx
&\leq
\int_{\mathbb{R}^{N}}
\left\{|u_{1}|^{\alpha},|u_{2}|^{\alpha}\right\}^{*}
\left\{|v_{1}|^{\beta},|v_{2}|^{\beta}\right\}^{*} dx  \\
&=
\int_{\mathbb{R}^{N}}
\bigl(\{u_{1},u_{2}\}^{*}\bigr)^{\alpha}
\bigl(\{v_{1},v_{2}\}^{*}\bigr)^{\beta} dx .
\end{aligned}
\end{equation}

\begin{lemma}\label{lem:additional-inequality-1}
Let $a,b>0$ and $\nu \in (0,\nu_0)$, where $\nu_0$ is given by Lemma \ref{lem:estimate-m-leq-I}.
Then for any $(a_1,b_1),(a_2,b_2) \in [0,a]\times[0,b]$ with
$a_1+a_2 \leq a$, $b_1+b_2 \leq b$, it holds that
\begin{equation}\label{eqn:additional-equatity-1}
m_{\nu, s}(a_1+a_2,b_1+b_2)
\leq
m_{\nu, s}(a_1,b_1)+m_{\nu, s}(a_2,b_2).
\end{equation}
Moreover, if $ 0 \leq a_2 \leq a_1 \leq a,  0 \leq b_2 \leq b_1 \leq b$ and  $(a_1-a_2,b_1-b_2) \neq (0,0)$,
\begin{equation}\label{eqn:strict-additional-equatity-1}
m_{\nu, s}(a_1,b_1)<m_{\nu, s}(a_2,b_2).
\end{equation}
\end{lemma}
\begin{proof}
For any $\varepsilon>0$, we take $(u_{1}, v_{1})\in A_{\rho_0}^{a_1,b_1}$ and $(u_{2}, v_{2})\in A_{\rho_0}^{a_2, b_2}$ such that
\begin{equation*}
I(u_{1},v_{1}) < m_{\nu, s}(a_{1},b_{1})+\varepsilon,
\qquad
I(u_{2},v_{2}) < m_{\nu, s}(a_{2},b_{2})+\varepsilon .
\end{equation*}
Now, let $u=\{u_{1},u_{2}\}^{*}$, $v=\{v_{1},v_{2}\}^{*}$, then by Lemma   \ref{lem:estiamte-u-v-1}, one can see that
$(u,v) \in A_{2\rho_{0}}^{a_{1}+a_{2},b_{1}+b_{2}}$.
Combining with Remark \ref{rem:m-A-a-b} and \eqref{eqn:u-v-alpha-beta-1}, we conclude that
\begin{equation*}
\begin{aligned}
m_{\nu, s}(a_{1}+a_{2},b_{1}+b_{2})
&=
\inf_{(\phi, \psi)\in A_{2\rho_{0}}^{a_{1}+a_{2},b_{1}+b_{2}}}
I_{\nu}(\phi, \psi)
\leq I_{\nu}(u, v) \\
&=
\frac12([u]_s^2+[v]_s^2)
-\frac{\mu_1}{p}\|u\|_p^p
-\frac{\mu_2}{q}\|v\|_q^q
-\nu\int_{\mathbb R^N}|u|^\alpha |v|^\beta\,dx\\
&\leq
\frac{1}{2}\left(
[ u_{1}]_{s}^{2}
+[u_{2}]_{s}^{2}
+[v_{1}]_{s}^{2}
+[ v_{2}]_{s}^{2}
\right)
-\frac{\mu_{1}}{p}\left(|u_{1}|_{p}^{p}+|u_{2}|_{p}^{p}\right)
-\frac{\mu_{2}}{q}\left(|v_{1}|_{q}^{q}+|v_{2}|_{q}^{q}\right) \\
&\quad
-\nu\int_{\mathbb{R}^{N}}
\left(|u_{1}|^{\alpha}|v_{1}|^{\beta}
+|u_{2}|^{\alpha}|v_{2}|^{\beta}\right)\,dx \\
&=
I_{\nu}(u_{1},v_{1})+I_{\nu}(u_{2},v_{2}) \\
&\leq
m_{\nu, s}(a_{1},b_{1})+m_{\nu, s}(a_{2},b_{2})+2\varepsilon .
\end{aligned}
\end{equation*}
By the arbitrary of $\varepsilon>0$, we get \eqref{eqn:additional-equatity-1}. And \eqref{eqn:strict-additional-equatity-1} follows by Lemma \ref{lem:estimate-m-leq-I}.
\end{proof}
\begin{remark}\label{rek:estimate-I-a-b-1}
Let $(a_{1},b_{1}) \in [0,a]\times[0,b]\setminus\{(0,0)\}$.
For any $(u,v)\in A_{\rho_{0}}^{a_{1},b_{1}}$, suppose that $u^{*},v^{*}$
be the Schwarz symmetric rearrangement of $u$ and $v$, respectively, then
\begin{equation*}
I_{\nu}(u^{*},v^{*}) \leq I_{\nu}(u,v).
\end{equation*}
\end{remark}

\begin{lemma}\label{lem:strict-additional-m-a-b-1}
Fix $\nu\in(0,\nu_0)$, where $\nu_0$ is given by
Lemma~\ref{lem:estimate-m-leq-I}.
Let
$(a_1,b_1),(a_2,b_2)\in[0,a]\times[0,b]\setminus\{(0,0)\}$
satisfy
$a_1+a_2\leq a$ and $b_1+b_2\leq b$.
If both $m_{\nu,s}(a_1,b_1)$ and $m_{\nu,s}(a_2,b_2)$
are attained, then
\begin{equation*}
m_{\nu,s}(a_1+a_2,b_1+b_2)
<
m_{\nu,s}(a_1,b_1)+m_{\nu,s}(a_2,b_2).
\end{equation*}
\end{lemma}

\begin{proof}
Let $(u_i,v_i)\in A_{\rho_0}^{a_i,b_i}$ attain
$m_{\nu,s}(a_i,b_i)$ for $i=1,2$.
By Remark~\ref{rek:estimate-I-a-b-1}, we may assume that
$u_i=u_i^*$ and $v_i=v_i^*$ for $i=1,2$.
Set $u:=\{u_1,u_2\}^*$ and $v:=\{v_1,v_2\}^*.$
By Lemma~\ref{lem:estiamte-u-v-1} and
Remark~\ref{rem:m-A-a-b},
\begin{equation*}
(u,v)\in A_{2\rho_0}^{a_1+a_2,b_1+b_2},
\qquad
m_{\nu,s}(a_1+a_2,b_1+b_2)\leq I_\nu(u,v).
\end{equation*}
Assume first that $u_1\not\equiv0$ and $u_2\not\equiv0$.
By Lemma~\ref{rek:strict-m-a-b-1},
\begin{equation*}
[u]_s^2
=
\bigl[\{u_1,u_2\}^*\bigr]_s^2
<
[u_1]_s^2+[u_2]_s^2.
\end{equation*}
Together with Lemma~\ref{lem:estiamte-u-v-1}(iii), (iv)
and \eqref{eqn:u-v-alpha-beta-1}, this implies
\begin{equation*}
\begin{aligned}
I_\nu(u,v)
&<
\frac12
\bigl([u_1]_s^2+[u_2]_s^2+[v_1]_s^2+[v_2]_s^2\bigr)\\
&\quad
-\frac{\mu_1}{p}
\bigl(\|u_1\|_p^p+\|u_2\|_p^p\bigr)
-\frac{\mu_2}{q}
\bigl(\|v_1\|_q^q+\|v_2\|_q^q\bigr)
-\nu\int_{\mathbb R^N}
\bigl(|u_1|^\alpha|v_1|^\beta
+|u_2|^\alpha|v_2|^\beta\bigr)\,dx\\
&=
I_\nu(u_1,v_1)+I_\nu(u_2,v_2)\\
&=
m_{\nu,s}(a_1,b_1)+m_{\nu,s}(a_2,b_2).
\end{aligned}
\end{equation*}
Hence
\begin{equation*}
m_{\nu,s}(a_1+a_2,b_1+b_2)
<
m_{\nu,s}(a_1,b_1)+m_{\nu,s}(a_2,b_2).
\end{equation*}
If $u_1\equiv0$ or $u_2\equiv0$, while
$v_1\not\equiv0$ and $v_2\not\equiv0$,
Lemma~\ref{rek:strict-m-a-b-1} implies
\begin{equation*}
[v]_s^2
=
\bigl[\{v_1,v_2\}^*\bigr]_s^2
<
[v_1]_s^2+[v_2]_s^2.
\end{equation*}
By Lemma~\ref{lem:estiamte-u-v-1}(iii), (iv)
and \eqref{eqn:u-v-alpha-beta-1},
\begin{equation*}
\begin{aligned}
m_{\nu,s}(a_1+a_2,b_1+b_2)
&\leq I_\nu(u,v)\\
&<I_\nu(u_1,v_1)+I_\nu(u_2,v_2)\\
&=m_{\nu,s}(a_1,b_1)+m_{\nu,s}(a_2,b_2).
\end{aligned}
\end{equation*}
In the remaining case, after interchanging the two
pairs if necessary,
\begin{equation*}
v_1\equiv0,\qquad u_2\equiv0,
\qquad u_1\not\equiv0,\qquad v_2\not\equiv0.
\end{equation*}
Thus $b_1=a_2=0$ and
\begin{equation*}
u=\{u_1,0\}^*=u_1,
\qquad
v=\{0,v_2\}^*=v_2.
\end{equation*}
Since $u_1$ and $v_2$ are nonzero and Schwarz symmetric,
both are positive almost everywhere on a common ball
centered at the origin. Hence
\begin{equation*}
\int_{\mathbb R^N}|u_1|^\alpha|v_2|^\beta\,dx>0.
\end{equation*}
Since $\nu>0$, we obtain
\begin{equation*}
\begin{aligned}
m_{\nu,s}(a_1+a_2,b_1+b_2)
&\leq I_\nu(u_1,v_2)\\
&=
I_\nu(u_1,0)+I_\nu(0,v_2)
-\nu\int_{\mathbb R^N}|u_1|^\alpha|v_2|^\beta\,dx\\
&<
m_{\nu,s}(a_1,0)+m_{\nu,s}(0,b_2)\\
&=
m_{\nu,s}(a_1,b_1)+m_{\nu,s}(a_2,b_2).
\end{aligned}
\end{equation*}
This completes the proof.
\end{proof}

We now introduce the following terminology to describe concentration phenomena
at finite points and at infinity.
\begin{definition}\label{def:concentration-1}
We say that a sequence $\{f_n\}$ exhibits a concentration phenomenon
at a point $\bar{x} \in \mathbb{R}^N$ if, up to a subsequence,
\begin{equation*}
\lim_{\epsilon \to 0^+} \lim_{n \to \infty}
\int_{B_\epsilon(\bar{x})} |f_n| \, dx > 0,
\end{equation*}
and at infinity if
\begin{equation*}
\lim_{R \to \infty} \lim_{n \to \infty}
\int_{|x| \geq R} |f_n| \, dx > 0.
\end{equation*}
\end{definition}

We shall use the following fractional concentration-compactness framework for
critical Sobolev embeddings; see \cite{PalatucciPisante2014} and also
\cite{BonderSaintierSilva2018} for related results in unbounded domains. Let
$\{u_n\}$ be bounded in $H^s(\mathbb R^N)$, then the
weighted energy densities
$
\kappa_s y^{1-2s}|\nabla \tilde{u}_{n}|^2\,dxdy
$
are locally uniformly bounded as Radon measures on
$\overline{\mathbb R^{N+1}_+}$. Hence, after passing to a subsequence, they admit
weak star limits in the space of finite Radon measures. This observation will be used
below to define the fractional energy concentration measures. In particular, for a
weakly convergent sequence $u_n\rightharpoonup u_0$ in $H^s(\mathbb R^N)$,  the defect measures are naturally
defined through
\begin{equation*}
\kappa_s y^{1-2s}|\nabla(\tilde{u}_{n}-\tilde{u}_0)|^2\,dxdy
\stackrel{*}{\rightharpoonup} \xi
\quad\text{  in }\mathcal{M}(\overline{\mathbb R^{N+1}_+}).
\end{equation*}

\begin{proof}[\textbf{Existence of a local minimizer and proof of
Theorem \ref{thm:mass-subcritical-critical-1}}]
Fix $\nu\in(0,\nu_0)$ and
$(a_1,b_1)\in(0,a]\times(0,b]$.
Let $\{(\phi_n,\psi_n)\}\subset A_{\rho_0}^{a_1,b_1}$
be a minimizing sequence at the level $m_{\nu,s}(a_1,b_1)$.
By Remark~\ref{rek:estimate-I-a-b-1},
\begin{equation*}
(\phi_n^*,\psi_n^*)\in A_{\rho_0}^{a_1,b_1},
\qquad
I_\nu(\phi_n^*,\psi_n^*)\longrightarrow m_{\nu,s}(a_1,b_1).
\end{equation*}
Apply Ekeland's variational principle to $I_\nu$ on the
complete metric space
\begin{equation*}
\left\{(u,v)\in T_{\mathrm{rad}}(a_1,b_1):
[u]_s^2+[v]_s^2\leq\rho_0\right\},
\end{equation*}
endowed with the $H^s(\mathbb R^N)^2$ metric.
By Lemma~\ref{lem:estimate-m-leq-I}, its infimum is
$m_{\nu,s}(a_1,b_1)<0$, whereas
$I_\nu\geq k_0>0$ on the boundary
$[u]_s^2+[v]_s^2=\rho_0$.
Thus, after discarding finitely many terms, we obtain
\begin{equation*}
\begin{gathered}
(u_n,v_n)\in
A_{\rho_0}^{a_1,b_1}\cap T_{\mathrm{rad}}(a_1,b_1),\\
\|u_n-\phi_n^*\|_{H^s}
+\|v_n-\psi_n^*\|_{H^s}\longrightarrow0,\\
I_\nu(u_n,v_n)\longrightarrow m_{\nu,s}(a_1,b_1),
\qquad
\left(I_\nu|_{T_{\mathrm{rad}}(a_1,b_1)}\right)'
(u_n,v_n)\longrightarrow0.
\end{gathered}
\end{equation*}
Since rotational averaging preserves the tangent spaces
at radial pairs and is contractive in $H^s(\mathbb R^N)^2$,
the rotational invariance of $I_\nu$ implies
\begin{equation*}
\left(I_\nu|_{T(a_1,b_1)}\right)'(u_n,v_n)
\longrightarrow0.
\end{equation*}
Hence, there exist $\lambda_{1,n},\lambda_{2,n}\in\mathbb R$
such that
\begin{equation}\label{eqn:limit-un-vn-1}
\begin{cases}
(-\Delta)^s u_n+\lambda_{1,n}u_n
=
\mu_1|u_n|^{p-2}u_n
+\nu\alpha|u_n|^{\alpha-2}u_n|v_n|^\beta
+o_n(1),\\
(-\Delta)^s v_n+\lambda_{2,n}v_n
=
\mu_2|v_n|^{q-2}v_n
+\nu\beta|u_n|^\alpha|v_n|^{\beta-2}v_n
+o_n(1),
\end{cases}
\end{equation}
where both remainders converge to zero in
$(H^s(\mathbb R^N))^{-1}$.

Testing \eqref{eqn:limit-un-vn-1} with $u_n$ and $v_n$,
respectively, and using $a_1,b_1>0$, we obtain bounded
sequences $\{\lambda_{1,n}\}$ and $\{\lambda_{2,n}\}$.
By the compact radial embedding, up to a subsequence,
\begin{equation*}
\begin{gathered}
(u_n,v_n)\rightharpoonup(u_0,v_0)
\quad\text{in }H_{\mathrm{rad}}^s(\mathbb R^N)^2,\\
u_n\longrightarrow u_0\quad\text{in }L^p(\mathbb R^N),
\qquad
v_n\longrightarrow v_0\quad\text{in }L^q(\mathbb R^N),\\
(u_n,v_n)\longrightarrow(u_0,v_0)
\quad\text{a.e. in }\mathbb R^N,\\
\lambda_{1,n}\longrightarrow\lambda_1,
\qquad
\lambda_{2,n}\longrightarrow\lambda_2.
\end{gathered}
\end{equation*}
Moreover,
$\phi_n^*\to u_0$ in $L^p(\mathbb R^N)$ and
$\psi_n^*\to v_0$ in $L^q(\mathbb R^N)$.
Consequently, $u_0$ and $v_0$ are nonnegative
Schwarz symmetric functions.

Let $\tilde u_n,\tilde v_n,\tilde u_0,\tilde v_0$
be the Caffarelli--Silvestre extensions, and set
\begin{equation*}
\tilde w_n:=\tilde u_n-\tilde u_0,
\qquad
\tilde z_n:=\tilde v_n-\tilde v_0.
\end{equation*}
After passing to a further subsequence, there exist
nonnegative finite Radon measures
$\xi_1,\xi_2\in\mathcal M(\overline{\mathbb R^{N+1}_+})$
and $\eta_1,\eta_2,\eta_3\in\mathcal M(\mathbb R^N)$ such that
\begin{equation}\label{eqn:limit-un-vn-R-1}
\begin{cases}
\kappa_s y^{1-2s}|\nabla\tilde w_n|^2\,dx\,dy
\rightharpoonup^*\xi_1
&\text{in }\mathcal M(\overline{\mathbb R^{N+1}_+}),\\
\kappa_s y^{1-2s}|\nabla\tilde z_n|^2\,dx\,dy
\rightharpoonup^*\xi_2
&\text{in }\mathcal M(\overline{\mathbb R^{N+1}_+}),\\
|u_n-u_0|^{2_s^*}\,dx
\rightharpoonup^*\eta_1
&\text{in }\mathcal M(\mathbb R^N),\\
|v_n-v_0|^{2_s^*}\,dx
\rightharpoonup^*\eta_2
&\text{in }\mathcal M(\mathbb R^N),\\
|u_n-u_0|^\alpha|v_n-v_0|^\beta\,dx
\rightharpoonup^*\eta_3
&\text{in }\mathcal M(\mathbb R^N).
\end{cases}
\end{equation}
By the mixed Brezis--Lieb lemma,
\begin{equation}\label{eqn:mixed-Brezis-Lieb}
|u_n|^\alpha|v_n|^\beta\,dx
\rightharpoonup^*
|u_0|^\alpha|v_0|^\beta\,dx+\eta_3
\quad\text{in }\mathcal M(\mathbb R^N).
\end{equation}
For $\bar x\in\mathbb R^N$, write
\begin{equation*}
\xi_i(\{\bar x\}):=\xi_i(\{(\bar x,0)\}),
\qquad i=1,2.
\end{equation*}

Let $\zeta\in C^\infty(\mathbb R^N)$ satisfy
$0\leq\zeta\leq1$, $\zeta=0$ in $B_1(0)$ and
$\zeta=1$ outside $B_2(0)$.
For $R>0$, set $\zeta_R(x):=\zeta(x/R)$ and define
\begin{equation*}
\begin{aligned}
\xi_{\infty,1}
&:=
\limsup_{R\to\infty}\limsup_{n\to\infty}
[\zeta_Ru_n]_s^2,
&
\xi_{\infty,2}
&:=
\limsup_{R\to\infty}\limsup_{n\to\infty}
[\zeta_Rv_n]_s^2,\\
\eta_{\infty,1}
&:=
\lim_{R\to\infty}\limsup_{n\to\infty}
\int_{\mathbb R^N}\zeta_R^{2_s^*}|u_n|^{2_s^*}\,dx,
&
\eta_{\infty,2}
&:=
\lim_{R\to\infty}\limsup_{n\to\infty}
\int_{\mathbb R^N}\zeta_R^{2_s^*}|v_n|^{2_s^*}\,dx,\\
\eta_{\infty,3}
&:=
\lim_{R\to\infty}\limsup_{n\to\infty}
\int_{\mathbb R^N}
\zeta_R^{2_s^*}|u_n|^\alpha|v_n|^\beta\,dx.
\end{aligned}
\end{equation*}
Since $\phi_n^*,\psi_n^*$ are Schwarz symmetric
and have fixed $L^2$ norms,
\begin{equation*}
|\phi_n^*(x)|+|\psi_n^*(x)|
\leq C|x|^{-N/2},
\qquad x\neq0.
\end{equation*}
By the Sobolev embedding and the $H^s$ closeness
of the two sequences,
\begin{equation*}
\limsup_{n\to\infty}
\int_{|x|>R}
\bigl(|u_n|^{2_s^*}+|v_n|^{2_s^*}\bigr)\,dx
\leq
CR^{-\frac N2(2_s^*-2)}.
\end{equation*}
Hence, by H\"older's inequality,
\begin{equation*}
\eta_{\infty,1}
=\eta_{\infty,2}
=\eta_{\infty,3}
=0.
\end{equation*}

By the fractional concentration-compactness principle
\cite[Theorem~1.5]{PalatucciPisante2014},
$\eta_1$ and $\eta_2$ are purely atomic.
Moreover, they are finite and invariant under rotations.
Since $N\geq2$, an atom away from the origin would generate
infinitely many distinct atoms of the same positive mass.
Therefore,
\begin{equation*}
\eta_i=\eta_i(\{0\})\delta_0,
\qquad i=1,2.
\end{equation*}
For every Borel set $E\subset\mathbb R^N$,
H\"older's inequality for the limiting measures gives
\begin{equation}\label{eqn:limit-eta-3-1}
\eta_3(E)
\leq
\eta_1(E)^{\frac{\alpha}{2_s^*}}
\eta_2(E)^{\frac{\beta}{2_s^*}}.
\end{equation}
Thus,
\begin{equation*}
\eta_3=\eta_3(\{0\})\delta_0.
\end{equation*}
By the localized fractional Sobolev trace inequality,
\begin{equation}\label{eqn:limit-eta-n-S-1}
\|\eta_i\|^{\frac{2}{2_s^*}}
=
\eta_i(\{0\})^{\frac{2}{2_s^*}}
\leq
S_s^{-1}\xi_i(\{0\})
\leq
S_s^{-1}\|\xi_i\|,
\qquad i=1,2.
\end{equation}
By Lemma~\ref{lem:Localization-fractional-energy},
at every finite concentration point $\bar x$,
\begin{equation}\label{eqn:xi-bar-nu-alpha-1}
\xi_1(\{\bar x\})
=
\nu\alpha\,\eta_3(\{\bar x\}),
\qquad
\xi_2(\{\bar x\})
=
\nu\beta\,\eta_3(\{\bar x\}).
\end{equation}
Since $\eta_3$ is supported at the origin, it follows that
\begin{equation}\label{eqn:total-concentration-inequality}
\|\xi_1\|\geq\nu\alpha\|\eta_3\|,
\qquad
\|\xi_2\|\geq\nu\beta\|\eta_3\|.
\end{equation}

By weak convergence, the Brezis--Lieb lemma and the
vanishing of the critical tails, after extracting a
subsequence,
\begin{equation}\label{eqn:limit-u0-v0-n-1}
\begin{cases}
\displaystyle
\lim_{n\to\infty}[u_n]_s^2
\geq [u_0]_s^2+\|\xi_1\|,\\[2mm]
\displaystyle
\lim_{n\to\infty}[v_n]_s^2
\geq [v_0]_s^2+\|\xi_2\|,\\[2mm]
\displaystyle
\lim_{n\to\infty}\|u_n\|_{2_s^*}^{2_s^*}
=
\|u_0\|_{2_s^*}^{2_s^*}+\|\eta_1\|,\\[2mm]
\displaystyle
\lim_{n\to\infty}\|v_n\|_{2_s^*}^{2_s^*}
=
\|v_0\|_{2_s^*}^{2_s^*}+\|\eta_2\|,\\[2mm]
\displaystyle
\lim_{n\to\infty}
\int_{\mathbb R^N}|u_n|^\alpha|v_n|^\beta\,dx
=
\int_{\mathbb R^N}|u_0|^\alpha|v_0|^\beta\,dx
+\|\eta_3\|.
\end{cases}
\end{equation}
Using the strong convergence in $L^p(\mathbb R^N)$
and $L^q(\mathbb R^N)$, together with
\eqref{eqn:total-concentration-inequality}, we obtain
\begin{equation}\label{eqn:energy-splitting-exact}
\begin{aligned}
m_{\nu,s}(a_1,b_1)
&=
I_\nu(u_0,v_0)
+\frac12\lim_{n\to\infty}
\bigl([u_n-u_0]_s^2+[v_n-v_0]_s^2\bigr)
-\nu\|\eta_3\|\\
&\geq
I_\nu(u_0,v_0)
+\frac12\bigl(\|\xi_1\|+\|\xi_2\|\bigr)
-\nu\|\eta_3\|\\
&\geq
I_\nu(u_0,v_0)
+\frac{2_s^*-2}{2}\nu\|\eta_3\|.
\end{aligned}
\end{equation}
Since $m_{\nu,s}(a_1,b_1)<0$, this excludes
$(u_0,v_0)=(0,0)$.

Set $a_2:=\|u_0\|_2^2$ and $b_2:=\|v_0\|_2^2$.
Then
\begin{equation*}
(a_2,b_2)\in[0,a_1]\times[0,b_1]\setminus\{(0,0)\},
\qquad
[u_0]_s^2+[v_0]_s^2\leq\rho_0,
\end{equation*}
so $(u_0,v_0)\in A_{2\rho_0}^{a_2,b_2}$.
By Remark~\ref{rem:m-A-a-b},
Lemma~\ref{lem:additional-inequality-1} and
\eqref{eqn:energy-splitting-exact},
\begin{equation*}
\begin{aligned}
m_{\nu,s}(a_1,b_1)
&\geq
I_\nu(u_0,v_0)
+\frac{2_s^*-2}{2}\nu\|\eta_3\|\\
&\geq
m_{\nu,s}(a_2,b_2)
+\frac{2_s^*-2}{2}\nu\|\eta_3\|\\
&\geq
m_{\nu,s}(a_1,b_1)
+\frac{2_s^*-2}{2}\nu\|\eta_3\|.
\end{aligned}
\end{equation*}
Therefore,
\begin{equation*}
\eta_3=0,
\qquad
I_\nu(u_0,v_0)
=
m_{\nu,s}(a_2,b_2)
=
m_{\nu,s}(a_1,b_1).
\end{equation*}
By the strict monotonicity in
Lemma~\ref{lem:additional-inequality-1},
$a_2=a_1$ and $b_2=b_1$.
Moreover, the first equality in
\eqref{eqn:energy-splitting-exact} implies
\begin{equation*}
[u_n-u_0]_s^2+[v_n-v_0]_s^2\longrightarrow0.
\end{equation*}
Since the $L^2$ norms are also preserved in the limit,
\begin{equation*}
(u_n,v_n)\longrightarrow(u_0,v_0)
\quad\text{in }H^s(\mathbb R^N)^2.
\end{equation*}

If $[u_0]_s^2+[v_0]_s^2=\rho_0$, then
Lemma~\ref{lem:estimate-m-leq-I} gives
$I_\nu(u_0,v_0)\geq k_0>0$, a contradiction.
Hence,
\begin{equation*}
(u_0,v_0)\in A_{\rho_0}^{a_1,b_1},
\qquad
I_\nu(u_0,v_0)=m_{\nu,s}(a_1,b_1),
\end{equation*}
and $(u_0,v_0)$ is a local minimizer on $T(a_1,b_1)$.
Passing to the limit in \eqref{eqn:limit-un-vn-1},
we obtain \eqref{eqn:fractional-system-1}.

Finally, since $u_0,v_0\geq0$, $2<p,q<2_s^*$ and
$\alpha+\beta=2_s^*$, adding the first two equations in
\eqref{eqn:fractional-system-1} gives
\begin{equation*}
(-\Delta)^s(u_0+v_0)
\leq
C\bigl(1+(u_0+v_0)^{2_s^*-2}\bigr)(u_0+v_0),
\end{equation*}
where $(u_0+v_0)^{2_s^*-2}\in L^{N/(2s)}(\mathbb R^N)$.
Fractional Brezis--Kato iteration followed by interior
H\"older regularity gives
$u_0,v_0\in L^\infty_{\mathrm{loc}}(\mathbb R^N)
\cap C(\mathbb R^N)$.
Moreover,
\begin{equation*}
(-\Delta)^s u_0+(1+|\lambda_1|)u_0\geq0,
\qquad
(-\Delta)^s v_0+(1+|\lambda_2|)v_0\geq0.
\end{equation*}
Since $\|u_0\|_2^2=a_1>0$ and $\|v_0\|_2^2=b_1>0$,
the fractional strong maximum principle implies
$u_0,v_0>0$ in $\mathbb R^N$.
\end{proof}

\begin{lemma}\label{lem:Localization-fractional-energy}
Let $\{(u_n,v_n)\}$ be a bounded sequence in
$H^s(\mathbb R^N)^2$ satisfying
\eqref{eqn:limit-un-vn-1}, with bounded multiplier sequences
$\{\lambda_{1,n}\}$ and $\{\lambda_{2,n}\}$.
Assume that
$(u_n,v_n)\rightharpoonup(u_0,v_0)$ in $H^s(\mathbb R^N)^2$,
and let $\xi_1,\xi_2,\eta_1,\eta_2,\eta_3$ be defined by
\eqref{eqn:limit-un-vn-R-1}.
For $\bar x\in\mathbb R^N$, write
\begin{equation*}
\xi_i(\{\bar x\})
:=
\xi_i(\{(\bar x,0)\}),
\qquad i=1,2.
\end{equation*}
Then, at every finite concentration point
$\bar x\in\mathbb R^N$,
\begin{equation*}
\xi_1(\{\bar x\})
=
\nu\alpha\,\eta_3(\{\bar x\}),
\qquad
\xi_2(\{\bar x\})
=
\nu\beta\,\eta_3(\{\bar x\}).
\end{equation*}
\end{lemma}

\begin{proof}
Fix a finite concentration point $\bar x\in\mathbb R^N$.
Choose $\rho\in C_c^\infty(\mathbb R^{N+1})$ such that
$0\leq\rho\leq1$, $\rho=1$ in $B_1(0)$ and
$\operatorname{supp}\rho\subset B_2(0)$.
For $\varepsilon>0$, set
\begin{equation*}
\rho_\varepsilon(x,y)
:=
\rho\left(\frac{x-\bar x}{\varepsilon},
          \frac{y}{\varepsilon}\right),
\qquad
\psi_\varepsilon(x):=\rho_\varepsilon(x,0).
\end{equation*}
Thus, $\psi_\varepsilon=1$ in $B_\varepsilon(\bar x)$,
$\operatorname{supp}\psi_\varepsilon
\subset B_{2\varepsilon}(\bar x)$ and
$|\nabla\rho_\varepsilon|\leq C\varepsilon^{-1}$.
We write
\begin{equation*}
B_r^+(\bar x,0)
:=
B_r(\bar x,0)\cap\mathbb R^{N+1}_+.
\end{equation*}

For each fixed $\varepsilon>0$, multiplication by
$\psi_\varepsilon^2$ is bounded on $H^s(\mathbb R^N)$,
so
\begin{equation*}
\sup_n\|\psi_\varepsilon^2u_n\|_{H^s}<\infty.
\end{equation*}
Moreover, $\rho_\varepsilon^2\tilde u_n$ has finite
weighted Dirichlet energy and trace
$\psi_\varepsilon^2u_n$.
Testing the first equation in
\eqref{eqn:limit-un-vn-1} with $\psi_\varepsilon^2u_n$
and using the weighted harmonicity of $\tilde u_n$,
we obtain
\begin{equation}\label{eqn:kappa-y-u-psi-1}
\begin{aligned}
&\kappa_s
\int_{\mathbb R^{N+1}_+}
y^{1-2s}\nabla\tilde u_n\cdot
\nabla(\rho_\varepsilon^2\tilde u_n)\,dx\,dy
+\lambda_{1,n}
\int_{\mathbb R^N}\psi_\varepsilon^2u_n^2\,dx\\
&\qquad=
\mu_1\int_{\mathbb R^N}
\psi_\varepsilon^2|u_n|^p\,dx
+\nu\alpha\int_{\mathbb R^N}
\psi_\varepsilon^2|u_n|^\alpha|v_n|^\beta\,dx
+o_n(1).
\end{aligned}
\end{equation}
Here $\varepsilon$ is fixed when $n\to\infty$.

Since
\begin{equation}\label{eqn:nable-u-rho-1}
\nabla\tilde u_n\cdot
\nabla(\rho_\varepsilon^2\tilde u_n)
=
\rho_\varepsilon^2|\nabla\tilde u_n|^2
+
2\rho_\varepsilon\tilde u_n
\nabla\tilde u_n\cdot\nabla\rho_\varepsilon,
\end{equation}
we first estimate the second term.
By the continuity of the extension operator and
local weighted compactness, up to a subsequence,
\begin{equation*}
\begin{aligned}
\tilde u_n&\longrightarrow\tilde u_0
&&\text{in }
L^2(B_{2\varepsilon}^+(\bar x,0),y^{1-2s}),\\
\nabla\tilde u_n&\rightharpoonup\nabla\tilde u_0
&&\text{in }
L^2(B_{2\varepsilon}^+(\bar x,0),y^{1-2s})^{N+1}
\end{aligned}
\end{equation*}
for every fixed $\varepsilon>0$.
Hence,
\begin{equation*}
\begin{aligned}
&\lim_{n\to\infty}
\int_{\mathbb R^{N+1}_+}
y^{1-2s}\rho_\varepsilon\tilde u_n
\nabla\tilde u_n\cdot\nabla\rho_\varepsilon\,dx\,dy\\
&\qquad=
\int_{\mathbb R^{N+1}_+}
y^{1-2s}\rho_\varepsilon\tilde u_0
\nabla\tilde u_0\cdot\nabla\rho_\varepsilon\,dx\,dy.
\end{aligned}
\end{equation*}

Since $N>2s$, the weighted Hardy inequality gives
\begin{equation*}
\int_{\mathbb R^{N+1}_+}
\frac{y^{1-2s}|\tilde u_0|^2}
{|x-\bar x|^2+y^2}\,dx\,dy
\leq
\frac{4}{(N-2s)^2}
\int_{\mathbb R^{N+1}_+}
y^{1-2s}|\nabla\tilde u_0|^2\,dx\,dy
<\infty.
\end{equation*}
Using the support of $\nabla\rho_\varepsilon$ and
Cauchy--Schwarz, we obtain
\begin{equation*}
\begin{aligned}
&\left|
\int_{\mathbb R^{N+1}_+}
y^{1-2s}\rho_\varepsilon\tilde u_0
\nabla\tilde u_0\cdot\nabla\rho_\varepsilon\,dx\,dy
\right|\\
&\qquad\leq
C
\left(
\int_{B_{2\varepsilon}^+(\bar x,0)}
y^{1-2s}|\nabla\tilde u_0|^2\,dx\,dy
\right)^{1/2}
\left(
\int_{B_{2\varepsilon}^+(\bar x,0)}
\frac{y^{1-2s}|\tilde u_0|^2}
{|x-\bar x|^2+y^2}\,dx\,dy
\right)^{1/2}
\longrightarrow0
\end{aligned}
\end{equation*}
as $\varepsilon\to0^+$.
Therefore, by \eqref{eqn:nable-u-rho-1},
\begin{equation}\label{eqn:kappa-s-u-varepsilon-1}
\begin{aligned}
&\lim_{\varepsilon\to0^+}\lim_{n\to\infty}
\kappa_s
\int_{\mathbb R^{N+1}_+}
y^{1-2s}\nabla\tilde u_n\cdot
\nabla(\rho_\varepsilon^2\tilde u_n)\,dx\,dy=
\lim_{\varepsilon\to0^+}\lim_{n\to\infty}
\kappa_s
\int_{\mathbb R^{N+1}_+}
\rho_\varepsilon^2y^{1-2s}
|\nabla\tilde u_n|^2\,dx\,dy.
\end{aligned}
\end{equation}

For fixed $\varepsilon>0$, since
$\tilde u_n=\tilde w_n+\tilde u_0$ and
$\nabla\tilde w_n\rightharpoonup0$ locally in the
weighted $L^2$ space,
\eqref{eqn:limit-un-vn-R-1} implies
\begin{equation*}
\lim_{n\to\infty}
\kappa_s
\int_{\mathbb R^{N+1}_+}
\rho_\varepsilon^2y^{1-2s}
|\nabla\tilde u_n|^2\,dx\,dy=
\int_{\overline{\mathbb R^{N+1}_+}}
\rho_\varepsilon^2\,d\xi_1
+
\kappa_s
\int_{\mathbb R^{N+1}_+}
\rho_\varepsilon^2y^{1-2s}
|\nabla\tilde u_0|^2\,dx\,dy.
\end{equation*}
Moreover,
\begin{equation*}
0\leq\rho_\varepsilon^2\leq1,
\qquad
\rho_\varepsilon^2
\longrightarrow
\mathbf 1_{\{(\bar x,0)\}}
\quad\text{pointwise on }
\overline{\mathbb R^{N+1}_+}.
\end{equation*}
By dominated convergence and the integrability of
$y^{1-2s}|\nabla\tilde u_0|^2$,
\begin{equation*}
\begin{aligned}
\int_{\overline{\mathbb R^{N+1}_+}}
\rho_\varepsilon^2\,d\xi_1
&\longrightarrow\xi_1(\{(\bar x,0)\}),\\
\int_{\mathbb R^{N+1}_+}
\rho_\varepsilon^2y^{1-2s}
|\nabla\tilde u_0|^2\,dx\,dy
&\longrightarrow0.
\end{aligned}
\end{equation*}
Consequently,
\begin{equation}\label{eqn:limit-kappa-rho-1}
\lim_{\varepsilon\to0^+}\lim_{n\to\infty}
\kappa_s
\int_{\mathbb R^{N+1}_+}
\rho_\varepsilon^2y^{1-2s}
|\nabla\tilde u_n|^2\,dx\,dy
=
\xi_1(\{(\bar x,0)\})
=
\xi_1(\{\bar x\}).
\end{equation}
By local Sobolev compactness,
$u_n\to u_0$ in $L^r_{\mathrm{loc}}(\mathbb R^N)$
for $2\leq r<2_s^*$.
Since $\{\lambda_{1,n}\}$ is bounded,
\begin{equation}\label{eqn:varepsilon-psi-lambda-1}
\lim_{\varepsilon\to0^+}\limsup_{n\to\infty}
\left|
\lambda_{1,n}
\int_{\mathbb R^N}\psi_\varepsilon^2u_n^2\,dx
\right|
\leq
C\lim_{\varepsilon\to0^+}
\int_{\mathbb R^N}\psi_\varepsilon^2u_0^2\,dx
=0.
\end{equation}
Likewise, since $p<2_s^*$,
\begin{equation}\label{eqn:varepsilon-psi-u0-1}
\lim_{\varepsilon\to0^+}\lim_{n\to\infty}
\int_{\mathbb R^N}\psi_\varepsilon^2|u_n|^p\,dx
=
\lim_{\varepsilon\to0^+}
\int_{\mathbb R^N}\psi_\varepsilon^2|u_0|^p\,dx
=0.
\end{equation}

For the critical term, \eqref{eqn:mixed-Brezis-Lieb}
gives, for every fixed $\varepsilon>0$,
\begin{equation}\label{eqn:psi-u-v-n-0}
\begin{aligned}
\lim_{n\to\infty}
\int_{\mathbb R^N}
\psi_\varepsilon^2|u_n|^\alpha|v_n|^\beta\,dx
&=
\int_{\mathbb R^N}
\psi_\varepsilon^2|u_0|^\alpha|v_0|^\beta\,dx\\
&\quad+
\int_{\mathbb R^N}\psi_\varepsilon^2\,d\eta_3.
\end{aligned}
\end{equation}
Since $|u_0|^\alpha|v_0|^\beta\in L^1(\mathbb R^N)$,
dominated convergence implies
\begin{equation}\label{eqn:limit-psi-u0-v0-1}
\lim_{\varepsilon\to0^+}
\int_{\mathbb R^N}
\psi_\varepsilon^2|u_0|^\alpha|v_0|^\beta\,dx
=0
\end{equation}
and
\begin{equation}\label{eqn:limit-psi-eta-2}
\lim_{\varepsilon\to0^+}
\int_{\mathbb R^N}\psi_\varepsilon^2\,d\eta_3
=
\eta_3(\{\bar x\}).
\end{equation}
Thus, passing first to $n\to\infty$ and then to
$\varepsilon\to0^+$ in \eqref{eqn:kappa-y-u-psi-1},
using \eqref{eqn:kappa-s-u-varepsilon-1},
\eqref{eqn:limit-kappa-rho-1} and
\eqref{eqn:varepsilon-psi-lambda-1}--\eqref{eqn:limit-psi-eta-2},
we conclude that
\begin{equation*}
\xi_1(\{\bar x\})
=
\nu\alpha\,\eta_3(\{\bar x\}).
\end{equation*}
Testing the second equation in
\eqref{eqn:limit-un-vn-1} with $\psi_\varepsilon^2v_n$,
using $\rho_\varepsilon^2\tilde v_n$ in its extension
formulation, and taking the same successive limits gives
\begin{equation*}
\xi_2(\{\bar x\})
=
\nu\beta\,\eta_3(\{\bar x\}).
\end{equation*}
\end{proof}

\begin{remark}\label{rek:least-xi-energy-1}
Let $\bar x\in\mathbb R^N$ satisfy
$\eta_3(\{\bar x\})>0$, and set
\begin{equation*}
\bar\xi_i:=\xi_i(\{(\bar x,0)\}),
\quad i=1,2,
\qquad
\bar\eta_j:=\eta_j(\{\bar x\}),
\quad j=1,2,3.
\end{equation*}
By Lemma~\ref{lem:Localization-fractional-energy},
\begin{equation*}
\bar\xi_1=\nu\alpha\bar\eta_3,
\qquad
\bar\xi_2=\nu\beta\bar\eta_3.
\end{equation*}
Hence, the localized fractional Sobolev trace inequality
and H\"older's inequality imply
\begin{equation*}
\bar\eta_3
\leq
\bar\eta_1^{\frac{\alpha}{2_s^*}}
\bar\eta_2^{\frac{\beta}{2_s^*}}\leq
S_s^{-\frac{2_s^*}{2}}
\bar\xi_1^{\frac{\alpha}{2}}
\bar\xi_2^{\frac{\beta}{2}}\\
=
S_s^{-\frac{2_s^*}{2}}
\nu^{\frac{2_s^*}{2}}
\alpha^{\frac{\alpha}{2}}
\beta^{\frac{\beta}{2}}
\bar\eta_3^{\frac{2_s^*}{2}}.
\end{equation*}
Using $\bar\eta_3>0$ and $\alpha+\beta=2_s^*$, we have
\begin{equation}\label{eqn:estimate-eta-S-salpha-1}
\bar\eta_3
\geq
S_s^{\frac{N}{2s}}
\nu^{-\frac{N}{2s}}
\alpha^{-\frac{\alpha(N-2s)}{4s}}
\beta^{-\frac{\beta(N-2s)}{4s}}.
\end{equation}
Since $p,q<2_s^*$, local Sobolev compactness excludes
atomic contributions from the subcritical terms.
Thus, the energy concentrated at $\bar x$ satisfies
\begin{equation}\label{eqn:estimate-nu-bar-alpha-1}
\begin{aligned}
\frac12(\bar\xi_1+\bar\xi_2)-\nu\bar\eta_3
&=
\left(\frac{2_s^*}{2}-1\right)\nu\bar\eta_3
=
\frac{2s}{N-2s}\nu\bar\eta_3\\
&\geq
\frac{2s}{N-2s}
S_s^{\frac{N}{2s}}
\nu^{-\frac{N-2s}{2s}}
\alpha^{-\frac{\alpha(N-2s)}{4s}}
\beta^{-\frac{\beta(N-2s)}{4s}}.
\end{aligned}
\end{equation}

For fixed $\nu>0$, the lower bound in
\eqref{eqn:estimate-eta-S-salpha-1} is independent of
$\bar x$. Since $\|\eta_3\|<\infty$, $\eta_3$ has only
finitely many nonzero atoms.
If the sequence is radial, rotational invariance and
$N\geq2$ force every nonzero atom to lie at the origin:
an atom away from the origin would generate infinitely
many distinct atoms of the same positive mass.
\end{remark}

\subsection{Sign Properties of the Lagrange Multipliers and Proof of Theorem~\ref{thm:positive-solution-1}}
We first consider the case $2s<N\leq 4s$. Suppose by contradiction that
$\lambda_1\leq0$. Since $(u_0,v_0)$ is positive, we have
\begin{equation*}
(-\Delta)^s u_0
=
\mu_1u_0^{p-1}
+
\nu\alpha u_0^{\alpha-1}v_0^\beta
-\lambda_1u_0
\geq
\mu_1u_0^{p-1}
\quad\text{in }\mathbb R^N.
\end{equation*}
Since $
p-1\leq \frac{N}{N-2s}$
the Liouville type theorem \cite[Theorem~1.3]{FelmerQuaas2011} yields
$u_0\equiv0$, contradicting $\|u_0\|_2^2=a_1>0$. Hence $\lambda_1>0$.
The proof of $\lambda_2>0$ is the same.

We next prove Theorem~\ref{thm:positive-solution-1}-(ii), where $N>4s$.
Set
\begin{equation*}
B(a,b):=
\left\{
(u,v)\in H^s(\mathbb R^N)^2:
\|u\|_2^2\leq a,\ \|v\|_2^2\leq b
\right\},
\end{equation*}
and
\begin{equation*}
B_{\mathrm{rad}}(a,b):=
B(a,b)\cap H_{\mathrm{rad}}^s(\mathbb R^N)^2.
\end{equation*}
Define
\begin{equation*}
\tilde A_{\rho_0}^{a,b}
:=
\left\{
(u,v)\in B(a,b):
[u]_s^2+[v]_s^2<\rho_0
\right\},
\end{equation*}

\begin{equation*}
\tilde B_{\rho_0}^{a,b}
:=
\left\{
(u,v)\in B(a,b):
\rho_0\leq [u]_s^2+[v]_s^2\leq 2\rho_0
\right\},
\end{equation*}
and
\begin{equation}\label{eqn:definition-title-m-nu-1}
\tilde m_{\nu,s}(a,b)
:=
\inf_{(u,v)\in\tilde A_{\rho_0}^{a,b}} I_\nu(u,v).
\end{equation}
By the choice of $\rho_0$, $\nu_0$ and $k_0$ in
Lemma~\ref{lem:estimate-m-leq-I}, for every $(a_1,b_1)\in[0,a]\times[0,b]\setminus\{(0,0)\},~\nu\in(0,\nu_0)$, one has
\begin{equation*}
\tilde m_{\nu,s}(a_1,b_1)
=\inf_{(u,v)\in\tilde A_{\rho_0}^{a_1,b_1}} I_\nu(u,v)<0<k_0\leq\inf_{(u,v)\in\tilde B_{\rho_0}^{a_1,b_1}} I_\nu(u,v),
\end{equation*}
and hence
\begin{equation*}
\tilde m_{\nu,s}(a_1,b_1)
=
\inf_{(u,v)\in\tilde A_{\rho_0}^{a_1,b_1}} I_\nu(u,v)
=
\inf_{(u,v)\in\tilde A_{2\rho_0}^{a_1,b_1}} I_\nu(u,v).
\end{equation*}

\begin{lemma}\label{lem:title-m-nu-equality-1}
Let $\nu_{0},\rho_{0}$ be given in Lemma \ref{lem:estimate-m-leq-I}, then
$\tilde{m}_{\nu, s}(a_{1},b_{1})=m_{\nu, s}(a_{1},b_{1})$ for all
$(a_{1},b_{1})\in [0,a]\times[0,b]\setminus\{(0,0)\}$ and
$\nu\in(0,\nu_{0})$.
\end{lemma}
\begin{proof}
Since ${A}^{a_{1}, b_{1}}_{\rho_{0}}\subset\tilde{A}^{a_{1}, b_{1}}_{\rho_{0}}$, we get
\begin{equation}\label{eqn:title-m-nu-a-1}
\tilde{m}_{\nu, s}(a_{1},b_{1})\le m_{\nu, s}(a_{1},b_{1}).
\end{equation}
Since the proof of case $a_{1}=0$ or $b_{1}=0$ is similar, we only consider $a_{1}=0$.  Let $(u,v)\in \tilde A_{\rho_0}^{0,b_1}$, since
$
\|u\|_2^2\leq 0
$,
we have $u=0$. Hence
\[
I_{\nu}(u,v)=I_{\nu}(0,v)
=
\frac12[v]_s^2-\frac{\mu_2}{q}\|v\|_q^q.
\]
If $v=0$, by Lemma  \ref{lem:estimate-m-leq-I},
\[
I_{\nu}(0,v)=0>m_{\nu, s}(0,b_1).
\]
If $v\neq0$, then $(0,v)\in A_{\rho_0}^{0,\|v\|_2^2}$.
Therefore, $I_{\nu}(0,v)\geq m_{\nu, s}(0,\|v\|_2^2)$.
Since $0<\|v\|_2^2\leq b_1$, by Lemma \ref{lem:additional-inequality-1}, we have
\[
m_{\nu, s}(0,\|v\|_2^2)\geq m_{\nu, s}(0,b_1).
\]
Thus $
I_{\nu}(u,v)=I_{\nu}(0,v)\geq m_{\nu, s}(0,b_1).
$
Since $(u,v)\in \tilde A_{\rho_0}^{0,b_1}$ is arbitrary, we get
\[
\widetilde m_{\nu, s}(0,b_1)\geq m_{\nu,s}(0,b_1).
\]
Combining with \eqref{eqn:title-m-nu-a-1}, we obtain
\[
\tilde m_{\nu, s}(0,b_1)=m_{\nu, s}(0,b_1).
\]
We next consider that $a_{1}\not=0, b_{1}\not=0$. From \eqref{eqn:title-m-nu-a-1}, if $\tilde m_{\nu, s}(a_{1},b_1)\not=m_{\nu, s}(a_{1}, b_1)$, then
$$
\tilde m_{\nu, s}(a_{1},b_1)<m_{\nu, s}(a_{1}, b_1).
$$
So, by the definition in
 \eqref{eqn:definition-title-m-nu-1}, we can take some $(u, v)\in\tilde A_{\rho_0}^{a_1, b_1}$ such that $I_{\nu}(u, v)< m_{\nu, s}(a_{1}, b_1)$. Then $(u, v)\notin T(a_{1}, b_1)$. Let $a_{2}=\|u\|_{2}^{2},~b_{2}=\|v\|_{2}^{2}$, then $a_{2}\le a_{1}, b_{1}\le b_{1}$ with $(a_{1}-a_{2}, b_{1}-b_{2})\ne(0, 0)$. And
\begin{equation*}
m_{\nu, s}(a_{2}, b_{2})\le I_{\nu}(u, v)<m_{\nu, s}(a_{1}, b_{1}),
\end{equation*}
which is a contradiction to Lemma \ref{lem:additional-inequality-1}.
\end{proof}
We next introduce the Pohozaev functional
\begin{equation*}
P_{\nu,s}(u,v)
:=
[u]_s^2+[v]_s^2
-\frac{\gamma_p\mu_1}{sp}\|u\|_p^p
-\frac{\gamma_q\mu_2}{sq}\|v\|_q^q
-2_s^*\nu\int_{\mathbb R^N}|u|^\alpha|v|^\beta\,dx,
\qquad
(u,v)\in H^s(\mathbb R^N)^2.
\end{equation*}
Let $(u,v)\in T(a_1,b_1)$ be a constrained critical
point of $I_\nu$. Then $(u,v)$ satisfies
\eqref{eqn:fractional-system-1} for some
$\lambda_1,\lambda_2\in\mathbb R$.
Since $s>1/2$, fractional Brezis--Kato iteration
and interior regularity applied to
\eqref{eqn:fractional-system-1} imply
$u,v\in C^1(\mathbb R^N)$.
Moreover, Sobolev embedding and H\"older's inequality imply
\begin{equation*}
u^2,\ v^2,\ |u|^p,\ |v|^q,\ |u|^\alpha|v|^\beta
\in L^1(\mathbb R^N).
\end{equation*}
Thus, the Pohozaev identity
\cite[Theorem~4.1]{deAlbuquerqueFerrazSilva2021}
applies to \eqref{eqn:fractional-system-1} and yields
\begin{equation*}
\begin{aligned}
\frac{N-2s}{2}\bigl([u]_s^2+[v]_s^2\bigr)
+\frac N2
\bigl(\lambda_1\|u\|_2^2+\lambda_2\|v\|_2^2\bigr)
=
\frac{N\mu_1}{p}\|u\|_p^p
+\frac{N\mu_2}{q}\|v\|_q^q
+N\nu\int_{\mathbb R^N}|u|^\alpha|v|^\beta\,dx.
\end{aligned}
\end{equation*}
Testing the two equations in
\eqref{eqn:fractional-system-1} with $u$ and $v$,
respectively, and adding, we obtain
\begin{equation*}
\begin{aligned}
[u]_s^2+[v]_s^2
+\lambda_1\|u\|_2^2+\lambda_2\|v\|_2^2=
\mu_1\|u\|_p^p+\mu_2\|v\|_q^q
+2_s^*\nu\int_{\mathbb R^N}|u|^\alpha|v|^\beta\,dx.
\end{aligned}
\end{equation*}
Eliminating the multiplier terms from the Pohozaev
identity gives $P_{\nu,s}(u,v)=0$.
Hence,
\begin{equation*}
\left.
\frac{d}{dt}I_\nu(t\star u,t\star v)
\right|_{t=1}
=
sP_{\nu,s}(u,v)
=
0.
\end{equation*}
\begin{lemma}\label{lem:one-of-positive-lambda-1}
Let $(u_{0}, v_{0}, \lambda_{1}, \lambda_{2})$ be given by Theorem \ref{thm:mass-subcritical-critical-1}, then $\lambda_{1} a_{1}+\lambda_{2}b_{1}>0$. Moreover, at least one of $\lambda_{1}, \lambda_{2}$ is positive.
\end{lemma}

\begin{proof}
Testing the system in \eqref{eqn:fractional-system-1}
against \(u_0\) and \(v_0\), respectively,   we obtain
\begin{equation*}
\begin{aligned}
\lambda_1a_1+\lambda_2b_1
&=
\lambda_1\|u_0\|_2^2+\lambda_2\|v_0\|_2^2 \\
&=
\mu_1\|u_0\|_p^p+\mu_2\|v_0\|_q^q
+
2_s^*\nu\int_{\mathbb R^N}u_0^\alpha v_0^\beta\,dx
-[u_0]_s^2-[v_0]_s^2 .
\end{aligned}
\end{equation*}
Since $P_{\nu, s}(u_0,v_0)=0$, we get
\begin{equation*}
2_s^*\nu\int_{\mathbb R^N}u_0^\alpha v_0^\beta\,dx
-[u_0]_s^2-[v_0]_s^2
=
-\frac{\gamma_p}{sp}\mu_1\|u_0\|_p^p
-\frac{\gamma_q}{sq}\mu_2\|v_0\|_q^q .
\end{equation*}
Therefore,
\begin{equation*}
\begin{aligned}
\lambda_1a_1+\lambda_2b_1
&=
\left(1-\frac{\gamma_p}{sp}\right)\mu_1\|u_0\|_p^p
+
\left(1-\frac{\gamma_q}{sq}\right)\mu_2\|v_0\|_q^q  \\
&=
\frac{2N-(N-2s)p}{2sp}\mu_1\|u_0\|_p^p
+
\frac{2N-(N-2s)q}{2sq}\mu_2\|v_0\|_q^q
>0.
\end{aligned}
\end{equation*}
Here the last inequality follows from $2<p,q<2+\frac{4s}{N}$ and
$u_0,v_0>0$.
\end{proof}

\begin{proof}[\textbf{Proof of Theorem~\ref{thm:positive-solution-1}-(ii)}]
Lemma~\ref{lem:one-of-positive-lambda-1} shows that at least one of
$\lambda_1$ and $\lambda_2$ is positive. Without loss of generality, assume that $\lambda_1>0$. It remains to prove that
$\lambda_2\geq0$. Since $(u_0,v_0)$ attains $m_{\nu,s}(a_1,b_1)$, we have
\begin{equation*}
\|u_0\|_2^2=a_1,\qquad
\|v_0\|_2^2=b_1,\qquad
[u_0]_s^2+[v_0]_s^2<\rho_0 .
\end{equation*}
For $0\leq\tau<1$, it is easy to deduce that $(u_0,(1-\tau)v_0)\in\tilde A_{\rho_0}^{a_1,b_1}$.   The second equation in \eqref{eqn:fractional-system-1}, tested by $v_0$, we get
\begin{equation*}
[v_0]_s^2+\lambda_2\|v_0\|_2^2
=
\mu_2\|v_0\|_q^q
+\nu\beta\int_{\mathbb R^N}u_0^\alpha v_0^\beta\,dx .
\end{equation*}
Therefore,
\begin{equation*}
\begin{aligned}
\frac{d}{d\tau}I_\nu(u_0,(1-\tau)v_0)\bigg|_{\tau=0}=
-[v_0]_s^2
+\mu_2\|v_0\|_q^q
+\nu\beta\int_{\mathbb R^N}u_0^\alpha v_0^\beta\,dx  =
\lambda_2\|v_0\|_2^2
=
\lambda_2 b_1 .
\end{aligned}
\end{equation*}
If $\lambda_2<0$, then there exists $\tau>0$ sufficiently small such that
\begin{equation}\label{eqn:I-u0-v0-m-nu-1}
I_\nu(u_0,(1-\tau)v_0)
<
I_\nu(u_0,v_0)
=
m_{\nu,s}(a_1,b_1)
=
\tilde m_{\nu,s}(a_1,b_1).
\end{equation}
Since $(u_0,(1-\tau)v_0)\in \tilde A_{\rho_0}^{a_1,b_1}$, the definition of
$\tilde m_{\nu,s}(a_1,b_1)$ yields
\begin{equation*}
\tilde m_{\nu,s}(a_1,b_1)
\leq
I_\nu(u_0,(1-\tau)v_0),
\end{equation*}
which contradicts \eqref{eqn:I-u0-v0-m-nu-1}. Therefore $\lambda_2\geq0$.
Similarly, we can also get that  $\lambda_1\geq0$  if $\lambda_2>0$.

It remains to prove the strict positivity. Assume first that
$
p\leq \frac{2N-2s}{N-2s}
$,
suppose by contradiction that $\lambda_1\leq0$. Then, since $(u_0,v_0)>0$,
the first equation yields
\begin{equation*}
(-\Delta)^s u_0
=
\mu_1u_0^{p-1}
+\nu\alpha u_0^{\alpha-1}v_0^\beta
-\lambda_1u_0
\geq
\mu_1u_0^{p-1}
\quad\text{in }\mathbb R^N .
\end{equation*}
Since $p-1\leq \frac{N}{N-2s}$,  by the Liouville type theorem
\cite[Theorem~1.3]{FelmerQuaas2011}, we have
\begin{equation*}
u_0\equiv0,
\end{equation*}
which contradicts $ \|u_0\|_2^2=a_1>0$. Therefore, $
\lambda_1>0
$.
Similarly, if $q\leq \frac{2N-2s}{N-2s}$,
then
$
\lambda_2>0
$.
The proof is complete.
\end{proof}

We next prove that the local minimizer obtained in
Theorem~\ref{thm:mass-subcritical-critical-1} is a ground state solution,
which completes the proof of
Theorem~\ref{thm:ground-state-1}.
\begin{lemma}\label{lem:positive-roots-f-1}
Let $A,B,C,D>0$, $\tau_1,\tau_2\in(0,2s)$ and
$\tau_3\in(2s,\infty)$. Set
\begin{equation*}
f(t):=At^{2s}-Bt^{\tau_1}-Ct^{\tau_2}-Dt^{\tau_3},
\qquad t>0 .
\end{equation*}
Then $f$ has at most two critical points in $(0,\infty)$. In particular, if
$f'(1)=0$ and $f(1)>0$, then
\begin{equation*}
f(1)=\max_{t>0}f(t).
\end{equation*}
\end{lemma}

\begin{proof}
Without loss of generality, we assume that $\tau_2\leq \tau_1$. Since
\begin{equation*}
f'(t)
=
2sAt^{2s-1}
-\tau_1Bt^{\tau_1-1}
-\tau_2Ct^{\tau_2-1}
-\tau_3Dt^{\tau_3-1},
\end{equation*}
we get the positive zeros of $f'$ coincide with those of
\begin{equation*}
g(t)
:=
2sA
-\tau_1Bt^{\tau_1-2s}
-\tau_2Ct^{\tau_2-2s}
-\tau_3Dt^{\tau_3-2s}.
\end{equation*}
 By a direct computation, we also have
\begin{equation*}
\begin{aligned}
g'(t)=
\tau_1B(2s-\tau_1)t^{\tau_1-2s-1}
+\tau_2C(2s-\tau_2)t^{\tau_2-2s-1}
-\tau_3D(\tau_3-2s)t^{\tau_3-2s-1} =
t^{\tau_1-2s-1}h(t),
\end{aligned}
\end{equation*}
where $
h(t)
:=
\tau_1B(2s-\tau_1)
+\tau_2C(2s-\tau_2)t^{\tau_2-\tau_1}
-\tau_3D(\tau_3-2s)t^{\tau_3-\tau_1}
$.
Thus the positive zeros of $g'$ coincide with those of $h$. Since $\tau_2\leq\tau_1<2s<\tau_3$, one has
\begin{equation*}
\begin{aligned}
h'(t)=
\tau_2C(2s-\tau_2)(\tau_2-\tau_1)t^{\tau_2-\tau_1-1}
-\tau_3D(\tau_3-2s)(\tau_3-\tau_1)t^{\tau_3-\tau_1-1}
<0,
\qquad t>0 .
\end{aligned}
\end{equation*}
Moreover,
\begin{equation*}
\lim_{t\to0^+}h(t)
=
\begin{cases}
+\infty, & \tau_2<\tau_1,\\
\tau_1(B+C)(2s-\tau_1)>0, & \tau_2=\tau_1,
\end{cases}
\end{equation*}
and
\begin{equation*}
\lim_{t\to\infty}h(t)=-\infty.
\end{equation*}
Hence $h$ has exactly one zero in $(0,\infty)$. Consequently, $g'$ has exactly
one zero in $(0,\infty)$, and Rolle's theorem implies that $g$, and therefore
$f'$, has at most two zeros in $(0,\infty)$.

Assume now that $f'(1)=0$ and $f(1)>0$. Since $\tau_1,\tau_2<2s$, we have
\begin{equation*}
f(t)<0
\quad\text{for }t>0\text{ sufficiently small}.
\end{equation*}
Thus $f$ attains a negative minimum at some point $t_0\in(0,1)$, and
\begin{equation*}
f'(t_0)=0.
\end{equation*}
Since $f'$ has at most two zeros in $(0,\infty)$ and $f'(t_0)=f'(1)=0$, we have
\begin{equation*}
\{t>0:f'(t)=0\}=\{t_0,1\}.
\end{equation*}
Moreover, from
\begin{equation*}
f(t_0)<f(1),\qquad \lim_{t\to\infty}f(t)=-\infty,
\end{equation*}
and the fact that $f'$ has no zeros in $(t_0,1)\cup(1,\infty)$, it follows that
$f$ is increasing on $(t_0,1)$ and decreasing on $(1,\infty)$. Hence
\begin{equation*}
f(1)=\max_{t>0}f(t).
\end{equation*}
\end{proof}

\begin{remark}\label{rek:f-B-SOLUTION-1}
For fixed $B,C,D>0$,  since $\tau_1,\tau_2<2s<\tau_3$, we get
\begin{equation*}
g_{1}(t)=\tau_1Bt^{\tau_1-2s}
+\tau_2Ct^{\tau_2-2s}
+\tau_3Dt^{\tau_3-2s}
\end{equation*}
has a positive minimum on $(0,\infty)$. Hence, if $A>0$ is sufficiently small,
then
\begin{equation*}
g(t)<0,\qquad t>0.
\end{equation*}
Therefore,
\begin{equation*}
f'(t)=t^{2s-1}g(t)<0,\qquad t>0,
\end{equation*}
and $f$ is strictly decreasing on $(0,\infty)$. Since $f(t)\to0$ as
$t\to0^+$, we obtain $f(t)=0$ has no positive solution.

On the other hand, suppose that $g(t_*)=0$ for some $t_*>0$ and that
$f(t_*)>0$. Then $f'(t_*)=0$. After introducing the rescaled variable
$\sigma=t/t_*$ and applying the argument of
Lemma~\ref{lem:positive-roots-f-1}, we conclude that $f$ has exactly two
positive critical points. The smaller one is a local minimum at which $f$
is negative, whereas the larger one is the global maximum of $f$ on
$(0,\infty)$ and has positive value.
\end{remark}

\begin{corollary}\label{cor:I-u-v-t}
For $0\neq u\in H^{s}(\mathbb{R}^{N})$, $0\neq v\in H^{s}(\mathbb{R}^{N})$,
if $P_{\nu, s}(u,v)=0$ with $I(u,v)>0$, then
\begin{equation*}
I_{\nu}(u,v)=\max_{t>0} I_{\nu}(t\star u,t\star v).
\end{equation*}
\end{corollary}
\begin{proof}
This is a direct conclusion of Lemma \ref{lem:positive-roots-f-1} by taking $f(t):=I_{\nu}(t\star u,t\star v)$.
\end{proof}

\begin{proof}[\textbf{Proof of Theorem~\ref{thm:ground-state-1}}]
Fix $(a_1,b_1)\in(0,a]\times(0,b]$ and
$\nu\in(0,\nu_0)$.
Let $(u_\nu,v_\nu)$ be the local minimizer obtained in
Theorem~\ref{thm:mass-subcritical-critical-1}.
Suppose, by contradiction, that a normalized solution
$(\bar u_\nu,\bar v_\nu)\in T(a_1,b_1)$ satisfies
\begin{equation*}
I_\nu(\bar u_\nu,\bar v_\nu)
<
m_{\nu,s}(a_1,b_1)
<
0.
\end{equation*}
By the Pohozaev identity,
\begin{equation*}
P_{\nu,s}(\bar u_\nu,\bar v_\nu)=0,
\qquad
\left.
\frac{d}{dt}
I_\nu(t\star\bar u_\nu,t\star\bar v_\nu)
\right|_{t=1}
=0.
\end{equation*}

Assume first that
\begin{equation*}
\int_{\mathbb R^N}
|\bar u_\nu|^\alpha|\bar v_\nu|^\beta\,dx>0.
\end{equation*}
Since
\begin{equation*}
[t\star\bar u_\nu]_s^2+[t\star\bar v_\nu]_s^2
=
t^{2s}
\bigl([\bar u_\nu]_s^2+[\bar v_\nu]_s^2\bigr),
\end{equation*}
Lemma~\ref{lem:estimate-m-leq-I} implies
\begin{equation*}
\sup_{t>0}
I_\nu(t\star\bar u_\nu,t\star\bar v_\nu)
\geq k_0>0.
\end{equation*}
Moreover, by \eqref{eqn:scaling-energy-local} and
$0<\gamma_p,\gamma_q<2s<s2_s^*$,
\begin{equation*}
\lim_{t\to0^+}
I_\nu(t\star\bar u_\nu,t\star\bar v_\nu)=0,
\qquad
\lim_{t\to\infty}
I_\nu(t\star\bar u_\nu,t\star\bar v_\nu)=-\infty,
\end{equation*}
and
\begin{equation*}
\frac{d}{dt}
I_\nu(t\star\bar u_\nu,t\star\bar v_\nu)<0
\quad
\text{for all sufficiently small or sufficiently large }t>0.
\end{equation*}
Since the supremum is positive, the mean value theorem
also provides a point at which this derivative is positive.
Hence, by continuity and
Lemma~\ref{lem:positive-roots-f-1},
the derivative has exactly two zeros $0<t_1<t_2$, with
\begin{equation*}
\frac{d}{dt}
I_\nu(t\star\bar u_\nu,t\star\bar v_\nu)
\begin{cases}
<0, & t\in(0,t_1)\cup(t_2,\infty),\\
>0, & t\in(t_1,t_2).
\end{cases}
\end{equation*}
Consequently,
\begin{equation*}
I_\nu(t_2\star\bar u_\nu,t_2\star\bar v_\nu)
=
\max_{t>0}
I_\nu(t\star\bar u_\nu,t\star\bar v_\nu)
\geq k_0>0.
\end{equation*}
Since $t=1$ is a critical point and
$I_\nu(\bar u_\nu,\bar v_\nu)<0$, we have $t_1=1$.
Thus,
\begin{equation*}
I_\nu(t\star\bar u_\nu,t\star\bar v_\nu)<0,
\qquad 0<t\leq1.
\end{equation*}
Assume now that $
\int_{\mathbb R^N}
|\bar u_\nu|^\alpha|\bar v_\nu|^\beta\,dx=0.$
Since $P_{\nu,s}(\bar u_\nu,\bar v_\nu)=0$,
\begin{equation*}
[\bar u_\nu]_s^2+[\bar v_\nu]_s^2
=
\frac{\gamma_p\mu_1}{sp}\|\bar u_\nu\|_p^p
+
\frac{\gamma_q\mu_2}{sq}\|\bar v_\nu\|_q^q.
\end{equation*}
Therefore, for $0<t\leq1$,
\begin{equation*}
\begin{aligned}
I_\nu(t\star\bar u_\nu,t\star\bar v_\nu)
=
\frac{\mu_1}{p}
\left(
\frac{\gamma_p}{2s}t^{2s}-t^{\gamma_p}
\right)\|\bar u_\nu\|_p^p+
\frac{\mu_2}{q}
\left(
\frac{\gamma_q}{2s}t^{2s}-t^{\gamma_q}
\right)\|\bar v_\nu\|_q^q
<0,
\end{aligned}
\end{equation*}
because $0<\gamma_p,\gamma_q<2s$.

In both cases, the scaling path has negative energy
for every $0<t\leq1$. Hence,
\begin{equation*}
[\bar u_\nu]_s^2+[\bar v_\nu]_s^2<\rho_0.
\end{equation*}
Indeed, otherwise, choosing $
t=
\left(
\frac{\rho_0}
{[\bar u_\nu]_s^2+[\bar v_\nu]_s^2}
\right)^{\frac1{2s}}
\in(0,1],$
we would have
$(t\star\bar u_\nu,t\star\bar v_\nu)
\in B_{\rho_0}^{a_1,b_1}$ and, by
Lemma~\ref{lem:estimate-m-leq-I},
\begin{equation*}
0>
I_\nu(t\star\bar u_\nu,t\star\bar v_\nu)
\geq k_0>0,
\end{equation*}
a contradiction.

Thus $(\bar u_\nu,\bar v_\nu)\in A_{\rho_0}^{a_1,b_1}$,
and
\begin{equation*}
m_{\nu,s}(a_1,b_1)
\leq
I_\nu(\bar u_\nu,\bar v_\nu)
<
m_{\nu,s}(a_1,b_1),
\end{equation*}
which is impossible.
Since $I_\nu(u_\nu,v_\nu)=m_{\nu,s}(a_1,b_1)$,
the pair $(u_\nu,v_\nu)$ is a ground state.
\end{proof}

\begin{proof}[\textbf{Proof of Theorem~\ref{thm:radial-solution-1}}]
If $a_1b_1=0$, the prescribed pair
$(u_\nu^{a_1,b_1},v_\nu^{a_1,b_1})$
coincides with $(w_{p,\mu_1,a_1},w_{q,\mu_2,b_1})$
for every $\nu\in(0,\nu_0)$.
Hence, assume that $a_1,b_1>0$.

For $r\in\{p,q\}$ and $\mu,c>0$, the scalar
minimization results
\cite[Proposition~6.4]{CingolaniGalloTanaka2021}
and \cite{FrankLenzmannSilvestre2016},
together with the fractional P\'olya--Szeg\"o
inequality and mass scaling, imply
\begin{equation*}
\begin{aligned}
\inf_{\substack{u\in H^s(\mathbb R^N)\\
\|u\|_2^2=c}}
\left(\frac12[u]_s^2-\frac{\mu}{r}\|u\|_r^r\right)=
\frac12[w_{r,\mu,c}]_s^2
-\frac{\mu}{r}\|w_{r,\mu,c}\|_r^r=
c^{\frac{sr-\gamma_r}{2s-\gamma_r}}
\left(
\frac12[w_{r,\mu,1}]_s^2
-\frac{\mu}{r}\|w_{r,\mu,1}\|_r^r
\right)
<0.
\end{aligned}
\end{equation*}
Since $sr-\gamma_r>0$ and $2s-\gamma_r>0$,
these minimum energies are strictly decreasing
on $[0,\infty)$, with value zero at $c=0$.

Let $\nu_n\in(0,\nu_0)$ satisfy $\nu_n\to0^+$,
and write $
(u_n,v_n)
:=
\bigl(u_{\nu_n}^{a_1,b_1},v_{\nu_n}^{a_1,b_1}\bigr).$
By Theorem~\ref{thm:mass-subcritical-critical-1},
\begin{equation*}
(u_n,v_n)\in T_{\mathrm{rad}}(a_1,b_1),
\qquad
[u_n]_s^2+[v_n]_s^2<\rho_0.
\end{equation*}
Thus $\{(u_n,v_n)\}$ is bounded in
$H^s(\mathbb R^N)^2$.
Since $N\geq2$ and $2<p,q<2_s^*$,
the compact radial embedding implies, after
passing to a subsequence,
\begin{equation*}
\begin{gathered}
(u_n,v_n)\rightharpoonup(\tilde u,\tilde v)
\quad\text{in }H^s(\mathbb R^N)^2,\\
u_n\to\tilde u\quad\text{in }L^p(\mathbb R^N),
\qquad
v_n\to\tilde v\quad\text{in }L^q(\mathbb R^N),\\
(u_n,v_n)\to(\tilde u,\tilde v)
\quad\text{a.e. in }\mathbb R^N.
\end{gathered}
\end{equation*}
In particular, $\tilde u,\tilde v$ are nonnegative
and Schwarz symmetric, and
\begin{equation*}
a_2:=\|\tilde u\|_2^2\leq a_1,
\qquad
b_2:=\|\tilde v\|_2^2\leq b_1.
\end{equation*}
By H\"older's inequality and the Sobolev embedding,
\begin{equation*}
0\leq
\nu_n\int_{\mathbb R^N}u_n^\alpha v_n^\beta\,dx
\leq
\nu_n\|u_n\|_{2_s^*}^{\alpha}
\|v_n\|_{2_s^*}^{\beta}
\leq C\nu_n
\longrightarrow0.
\end{equation*}
By the scalar Pohozaev identities and
$0<\gamma_p,\gamma_q<2s$, for $0<t\leq1$,
\begin{equation*}
\begin{aligned}
&I_{\nu_n}
(t\star w_{p,\mu_1,a_1},t\star w_{q,\mu_2,b_1})\\
&\quad\leq
I_0(t\star w_{p,\mu_1,a_1},t\star w_{q,\mu_2,b_1})\\
&\quad=
\frac{\mu_1}{p}
\left(\frac{\gamma_p}{2s}t^{2s}-t^{\gamma_p}\right)
\|w_{p,\mu_1,a_1}\|_p^p+
\frac{\mu_2}{q}
\left(\frac{\gamma_q}{2s}t^{2s}-t^{\gamma_q}\right)
\|w_{q,\mu_2,b_1}\|_q^q
<0.
\end{aligned}
\end{equation*}
Hence Lemma~\ref{lem:estimate-m-leq-I}
excludes any intersection of this scaling path
with $B_{\rho_0}^{a_1,b_1}$.
Since
\begin{equation*}
[t\star w_{p,\mu_1,a_1}]_s^2
+[t\star w_{q,\mu_2,b_1}]_s^2
=
t^{2s}
\bigl([w_{p,\mu_1,a_1}]_s^2
+[w_{q,\mu_2,b_1}]_s^2\bigr)
\longrightarrow0
\end{equation*}
as $t\to0^+$, continuity implies
\begin{equation*}
(w_{p,\mu_1,a_1},w_{q,\mu_2,b_1})
\in A_{\rho_0}^{a_1,b_1}.
\end{equation*}
Therefore,
\begin{equation*}
\begin{aligned}
I_{\nu_n}(u_n,v_n)
=m_{\nu_n,s}(a_1,b_1)\leq
I_{\nu_n}(w_{p,\mu_1,a_1},w_{q,\mu_2,b_1})\leq
I_0(w_{p,\mu_1,a_1},0)
+I_0(0,w_{q,\mu_2,b_1}).
\end{aligned}
\end{equation*}

By the scalar minimizing characterization,
weak lower semicontinuity, and the preceding
convergences,
\begin{equation}\label{eqn:I-0-un-vn-1}
\begin{aligned}
&I_0(w_{p,\mu_1,a_2},0)
+I_0(0,w_{q,\mu_2,b_2})\\
&\quad\leq I_0(\tilde u,\tilde v)\leq
\liminf_{n\to\infty}I_{\nu_n}(u_n,v_n)\leq
\limsup_{n\to\infty}I_{\nu_n}(u_n,v_n)\leq
I_0(w_{p,\mu_1,a_1},0)
+I_0(0,w_{q,\mu_2,b_1}).
\end{aligned}
\end{equation}
Since $a_2\leq a_1$, $b_2\leq b_1$, and the scalar
minimum energies are strictly decreasing,
\begin{equation*}
a_2=a_1,\qquad b_2=b_1.
\end{equation*}
Consequently, all inequalities in
\eqref{eqn:I-0-un-vn-1} are equalities, so
$\tilde u$ and $\tilde v$ attain the corresponding
scalar constrained minima.
By their nonnegativity and Schwarz symmetry,
the uniqueness of scalar normalized ground states
\cite{FrankLenzmannSilvestre2016} implies
\begin{equation*}
(\tilde u,\tilde v)
=
(w_{p,\mu_1,a_1},w_{q,\mu_2,b_1}).
\end{equation*}
Moreover, the equality of the energy limits in
\eqref{eqn:I-0-un-vn-1} implies
\begin{equation*}
\begin{aligned}
[u_n]_s^2+[v_n]_s^2
&=
2I_{\nu_n}(u_n,v_n)
+\frac{2\mu_1}{p}\|u_n\|_p^p
+\frac{2\mu_2}{q}\|v_n\|_q^q+
2\nu_n\int_{\mathbb R^N}u_n^\alpha v_n^\beta\,dx\longrightarrow
[\tilde u]_s^2+[\tilde v]_s^2.
\end{aligned}
\end{equation*}
Together with
$\|u_n\|_2^2=\|\tilde u\|_2^2=a_1$ and
$\|v_n\|_2^2=\|\tilde v\|_2^2=b_1$,
this proves convergence of the norms in
$H^s(\mathbb R^N)^2$.
Hence weak convergence implies
\begin{equation*}
(u_n,v_n)
\longrightarrow
(w_{p,\mu_1,a_1},w_{q,\mu_2,b_1})
\quad\text{in }H^s(\mathbb R^N)^2.
\end{equation*}
By the arbitrariness of $\{\nu_n\}$ and the uniqueness
of the subsequential limit,
\begin{equation*}
\lim_{\nu\to0^+}
\left(
\|u_\nu^{a_1,b_1}-w_{p,\mu_1,a_1}\|_{H^s}^2
+
\|v_\nu^{a_1,b_1}-w_{q,\mu_2,b_1}\|_{H^s}^2
\right)
=0.
\end{equation*}
\end{proof}

\section{Existence of a mountain-pass solution}
\begin{lemma}\label{lem:I-rho-0-1}
Let $\nu_{0},\rho_{0},k_{0}>0$ be as in
Lemma~\ref{lem:estimate-m-leq-I}. For any $0<\bar{\rho}<\min\{\rho_{0},2k_{0}\}$, one has
\begin{equation}\label{eqn:sup-A-I-k-0-1}
\sup_{(u,v)\in A_{\bar{\rho}}^{a_{1},b_{1}}}
I_{\nu}(u,v)
\leq \frac{\bar{\rho}}{2}<k_{0}
\end{equation}
for every $
(a_{1},b_{1})\in
[0,a]\times[0,b]\setminus\{(0,0)\},~\nu\in(0,\nu_{0})$.
\end{lemma}

\begin{proof}
For every $(u,v)\in A_{\bar{\rho}}^{a_{1},b_{1}}$, we have $
I_{\nu}(u,v)
\leq
\frac{1}{2}\bigl([u]_{s}^{2}+[v]_{s}^{2}\bigr)
<\frac{\bar{\rho}}{2}
$. Taking the supremum over $A_{\bar{\rho}}^{a_{1},b_{1}}$, we obtain $
\sup_{(u,v)\in A_{\bar{\rho}}^{a_{1},b_{1}}}
I_{\nu}(u,v)
\leq\frac{\bar{\rho}}{2}<k_{0}$.
\end{proof}

\begin{lemma}\label{lem:mountain-pass-lower-bounded}
Under the assumptions of
Theorem~\ref{thm:Fractional-mountain-pass-solution},
let $\nu_0,\rho_0,k_0>0$ be as in
Lemma~\ref{lem:estimate-m-leq-I}, and fix
\begin{equation*}
0<\bar\rho<\min\{\rho_0,2k_0\}
\end{equation*}
as in Lemma~\ref{lem:I-rho-0-1}.
For $(a_1,b_1)\in(0,a]\times(0,b]$ and
$\nu\in(0,\nu_0)$, define
\begin{equation*}
\Gamma_\nu^{a_1,b_1}
:=
\left\{
\begin{aligned}
&\gamma=(\gamma_1,\gamma_2)
\in C([0,1],T_{\mathrm{rad}}(a_1,b_1)):\\
&[\gamma_1(0)]_s^2+[\gamma_2(0)]_s^2<\bar\rho,
\qquad
I_\nu(\gamma(1))<2m_{\nu,s}(a_1,b_1)
\end{aligned}
\right\}.
\end{equation*}
Then $\Gamma_\nu^{a_1,b_1}\neq\emptyset$ and
\begin{equation}\label{eqn:estimate-M-nu-a-b-1}
\begin{aligned}
M_{\nu,s}(a_1,b_1)
&:=
\inf_{\gamma\in\Gamma_\nu^{a_1,b_1}}
\max_{t\in[0,1]}I_\nu(\gamma(t))\geq k_0
>
\sup_{\gamma\in\Gamma_\nu^{a_1,b_1}}
\max\{I_\nu(\gamma(0)),I_\nu(\gamma(1))\}.
\end{aligned}
\end{equation}
\end{lemma}

\begin{proof}
Choose $u\geq0$ in $H_{\mathrm{rad}}^s(\mathbb R^N)$
with $\|u\|_2^2=a_1$, and set
$v:=\sqrt{b_1/a_1}\,u$. Then
\begin{equation*}
(u,v)\in T_{\mathrm{rad}}(a_1,b_1),
\qquad
\int_{\mathbb R^N}u^\alpha v^\beta\,dx>0.
\end{equation*}
Since $\gamma_p,\gamma_q<2s<s2_s^*$,
the scaling identities and
\eqref{eqn:scaling-energy-local} imply
\begin{equation*}
[t\star u]_s^2+[t\star v]_s^2
=
t^{2s}\bigl([u]_s^2+[v]_s^2\bigr)
\longrightarrow0
\quad\text{as }t\to0^+,
\end{equation*}
and
\begin{equation*}
I_\nu(t\star u,t\star v)
\longrightarrow-\infty
\quad\text{as }t\to+\infty.
\end{equation*}
Hence, there exist $0<t_0<t_1$ such that
\begin{equation*}
t_0^{2s}\bigl([u]_s^2+[v]_s^2\bigr)<\bar\rho,
\qquad
I_\nu(t_1\star u,t_1\star v)
<2m_{\nu,s}(a_1,b_1).
\end{equation*}
By the continuity of the scaling in $H^s(\mathbb R^N)$,
the path
\begin{equation*}
\gamma(t)
:=
\Bigl(
\bigl(t_0+(t_1-t_0)t\bigr)\star u,\,
\bigl(t_0+(t_1-t_0)t\bigr)\star v
\Bigr),
\qquad t\in[0,1],
\end{equation*}
belongs to $\Gamma_\nu^{a_1,b_1}$.

Now let $\gamma\in\Gamma_\nu^{a_1,b_1}$.
By Lemma~\ref{lem:estimate-m-leq-I},
\begin{equation*}
\begin{aligned}
I_\nu(\gamma(1))
<2m_{\nu,s}(a_1,b_1)
<m_{\nu,s}(a_1,b_1)=
\inf_{A_{\rho_0}^{a_1,b_1}
\cup B_{\rho_0}^{a_1,b_1}}I_\nu.
\end{aligned}
\end{equation*}
Therefore,
\begin{equation*}
[\gamma_1(0)]_s^2+[\gamma_2(0)]_s^2
<\bar\rho<\rho_0,
\qquad
[\gamma_1(1)]_s^2+[\gamma_2(1)]_s^2
>2\rho_0.
\end{equation*}
By continuity,
\begin{equation*}
\gamma([0,1])\cap B_{\rho_0}^{a_1,b_1}
\neq\emptyset,
\end{equation*}
and consequently
\begin{equation*}
\max_{t\in[0,1]}I_\nu(\gamma(t))
\geq
\inf_{B_{\rho_0}^{a_1,b_1}}I_\nu
\geq k_0.
\end{equation*}
Taking the infimum over $\Gamma_\nu^{a_1,b_1}$ gives
$M_{\nu,s}(a_1,b_1)\geq k_0$.

Finally, by \eqref{eqn:sup-A-I-k-0-1},
\begin{equation*}
\begin{aligned}
\sup_{\gamma\in\Gamma_\nu^{a_1,b_1}}
\max\{I_\nu(\gamma(0)),I_\nu(\gamma(1))\}
\leq
\max\left\{
\frac{\bar\rho}{2},\,2m_{\nu,s}(a_1,b_1)
\right\}=
\frac{\bar\rho}{2}
<k_0,
\end{aligned}
\end{equation*}
which proves \eqref{eqn:estimate-M-nu-a-b-1}.
\end{proof}

\begin{lemma}\label{lem:PS-condition-1}
Under the assumptions of
Theorem~\ref{thm:Fractional-mountain-pass-solution},
for every $\nu\in(0,\nu_0)$, there exists a bounded
sequence $\{(u_n,v_n)\}\subset T_{\mathrm{rad}}(a_1,b_1)$
such that
\begin{equation*}
\begin{aligned}
I_\nu(u_n,v_n)&\longrightarrow M_{\nu,s}(a_1,b_1),\\
\left\|
\left(I_\nu|_{T_{\mathrm{rad}}(a_1,b_1)}\right)'
(u_n,v_n)
\right\|&\longrightarrow0,\\
P_{\nu,s}(u_n,v_n)&\longrightarrow0,
\end{aligned}
\end{equation*}
and
\begin{equation*}
u_n^-\longrightarrow0,
\qquad
v_n^-\longrightarrow0
\quad\text{in }H^s(\mathbb R^N).
\end{equation*}
\end{lemma}

\begin{proof}
Since $w\mapsto|w|$ is continuous on $H^s(\mathbb R^N)$,
\begin{equation*}
[|w|]_s\leq[w]_s,
\qquad
\||w|\|_2=\|w\|_2,
\qquad
I_\nu(|u|,|v|)\leq I_\nu(u,v),
\end{equation*}
taking componentwise absolute values preserves
$\Gamma_\nu^{a_1,b_1}$. Hence, we may choose
$\gamma_n=(\gamma_{n,1},\gamma_{n,2})
\in\Gamma_\nu^{a_1,b_1}$ such that
\begin{equation*}
\gamma_{n,1}(\tau),\gamma_{n,2}(\tau)\geq0,
\qquad \tau\in[0,1],
\qquad
\max_{\tau\in[0,1]}I_\nu(\gamma_n(\tau))
\leq M_{\nu,s}(a_1,b_1)+n^{-2}.
\end{equation*}
Following the augmented-functional construction in
\cite[proof of Lemma~5.5]{BartschJeanjean2018}, set
\begin{equation*}
\mathcal I_\nu(t,u,v)
:=I_\nu(t\star u,t\star v),
\qquad
(t,u,v)\in(0,\infty)\times T_{\mathrm{rad}}(a_1,b_1).
\end{equation*}
By the scaling identities,
\begin{equation*}
\begin{aligned}
t\partial_t\mathcal I_\nu(t,u,v)
&=
s t^{2s}\bigl([u]_s^2+[v]_s^2\bigr)
-\frac{\gamma_p\mu_1}{p}t^{\gamma_p}\|u\|_p^p
-\frac{\gamma_q\mu_2}{q}t^{\gamma_q}\|v\|_q^q
-s\,2_s^*\nu t^{s2_s^*}
\int_{\mathbb R^N}|u|^\alpha|v|^\beta\,dx\\
&=
sP_{\nu,s}(t\star u,t\star v).
\end{aligned}
\end{equation*}
By \eqref{eqn:estimate-M-nu-a-b-1}, the endpoint
energies of $\gamma_n$ are uniformly below
$M_{\nu,s}(a_1,b_1)$.
Moreover, every endpoint-fixing deformation of the
lifted path $\tau\mapsto(1,\gamma_n(\tau))$ projects
under
\begin{equation*}
(t,u,v)\longmapsto(t\star u,t\star v)
\end{equation*}
to a path in $\Gamma_\nu^{a_1,b_1}$.
Applying the quantitative deformation lemma in the
coordinate $\log t$, with the product metric induced
by $H^s(\mathbb R^N)^2$, we obtain
\begin{equation*}
(t_n,\tilde u_n,\tilde v_n)
\in(0,\infty)\times T_{\mathrm{rad}}(a_1,b_1)
\end{equation*}
such that
\begin{equation*}
\mathcal I_\nu(t_n,\tilde u_n,\tilde v_n)
\longrightarrow M_{\nu,s}(a_1,b_1),
\end{equation*}
\begin{equation*}
\begin{aligned}
&t_n\partial_t
\mathcal I_\nu(t_n,\tilde u_n,\tilde v_n)
\longrightarrow0,\\
&\left\|
\partial_{(u,v)}
\mathcal I_\nu(t_n,\tilde u_n,\tilde v_n)
\right\|_{
\left(
T_{(\tilde u_n,\tilde v_n)}
T_{\mathrm{rad}}(a_1,b_1)
\right)^*}
\longrightarrow0,
\end{aligned}
\end{equation*}
and
\begin{equation*}
|\log t_n|
+
\operatorname{dist}_{H^s(\mathbb R^N)^2}
\bigl(
(\tilde u_n,\tilde v_n),\gamma_n([0,1])
\bigr)
\longrightarrow0.
\end{equation*}
In particular, $t_n\to1$.

Set
\begin{equation*}
u_n:=t_n\star\tilde u_n,
\qquad
v_n:=t_n\star\tilde v_n.
\end{equation*}
Then $(u_n,v_n)\in T_{\mathrm{rad}}(a_1,b_1)$ and
\begin{equation*}
I_\nu(u_n,v_n)\longrightarrow M_{\nu,s}(a_1,b_1),
\qquad
P_{\nu,s}(u_n,v_n)\longrightarrow0.
\end{equation*}
For every
$(\varphi,\psi)\in
T_{(u_n,v_n)}T_{\mathrm{rad}}(a_1,b_1)$,
the pair
$(t_n^{-1}\star\varphi,t_n^{-1}\star\psi)$ belongs to
$T_{(\tilde u_n,\tilde v_n)}T_{\mathrm{rad}}(a_1,b_1)$.
Since $\|t_n^{-1}\star\varphi\|_{H^s}^2
=
\|\varphi\|_2^2+t_n^{-2s}[\varphi]_s^2
\leq C\|\varphi\|_{H^s}^2$,
the chain rule implies
\begin{equation*}
\langle I_\nu'(u_n,v_n),(\varphi,\psi)\rangle
=
\left\langle
\partial_{(u,v)}
\mathcal I_\nu(t_n,\tilde u_n,\tilde v_n),
(t_n^{-1}\star\varphi,t_n^{-1}\star\psi)
\right\rangle=
o_n(1)\|(\varphi,\psi)\|_{H^s(\mathbb R^N)^2}.
\end{equation*}
Thus,
\begin{equation*}
\left\|
\left(I_\nu|_{T_{\mathrm{rad}}(a_1,b_1)}\right)'
(u_n,v_n)
\right\|
\longrightarrow0.
\end{equation*}
By \eqref{eqn:definition-GN-1},
\begin{equation*}
\begin{aligned}
\frac{s}{N}\bigl([u_n]_s^2+[v_n]_s^2\bigr)
&=
I_\nu(u_n,v_n)
-\frac{1}{2_s^*}P_{\nu,s}(u_n,v_n)
+\frac{\mu_1}{p}
\left(1-\frac{\gamma_p}{s2_s^*}\right)\|u_n\|_p^p
+\frac{\mu_2}{q}
\left(1-\frac{\gamma_q}{s2_s^*}\right)\|v_n\|_q^q\\
&\leq
C\left(
1+[u_n]_s^{\gamma_p/s}
+[v_n]_s^{\gamma_q/s}
\right).
\end{aligned}
\end{equation*}
Since $\gamma_p/s,\gamma_q/s<2$, Young's inequality
implies that $\{(u_n,v_n)\}$ is bounded in
$H^s(\mathbb R^N)^2$.

Since $\gamma_{n,1},\gamma_{n,2}\geq0$ and $t_n\to1$,
the Sobolev embedding and the scaling identities imply
\begin{equation*}
\begin{aligned}
\|u_n^-\|_r+\|v_n^-\|_r
&\leq
C\operatorname{dist}_{H^s(\mathbb R^N)^2}
\bigl(
(\tilde u_n,\tilde v_n),\gamma_n([0,1])
\bigr)
\longrightarrow0,
\qquad 2\leq r\leq2_s^*.
\end{aligned}
\end{equation*}
Moreover,
\begin{equation*}
\left(
u_n^-+\frac{\|u_n^-\|_2^2}{a_1}u_n,\,
v_n^-+\frac{\|v_n^-\|_2^2}{b_1}v_n
\right)
\in T_{(u_n,v_n)}T_{\mathrm{rad}}(a_1,b_1).
\end{equation*}
These tangent vectors are bounded in
$H^s(\mathbb R^N)^2$ because $[w^-]_s\leq[w]_s$.
Since $I_\nu'(u_n,v_n)$ is bounded in the dual space
and $\|u_n^-\|_2+\|v_n^-\|_2\to0$, the constrained
Palais--Smale condition gives
\begin{equation*}
\langle I_\nu'(u_n,v_n),(u_n^-,v_n^-)\rangle
=o_n(1).
\end{equation*}
Using $
\langle(-\Delta)^s w,w^-\rangle
\leq-[w^-]_s^2$
and H\"older's inequality, we obtain
\begin{equation*}
\begin{aligned}
[u_n^-]_s^2+[v_n^-]_s^2
&\leq
\mu_1\|u_n^-\|_p^p
+\mu_2\|v_n^-\|_q^q
+\nu\alpha
\|u_n^-\|_{2_s^*}^{\alpha}
\|v_n\|_{2_s^*}^{\beta}
+\nu\beta
\|u_n\|_{2_s^*}^{\alpha}
\|v_n^-\|_{2_s^*}^{\beta}
+o_n(1)\longrightarrow0.
\end{aligned}
\end{equation*}
Together with the $L^2$ convergence of the negative
parts, this proves
\begin{equation*}
u_n^-\longrightarrow0,
\qquad
v_n^-\longrightarrow0
\quad\text{in }H^s(\mathbb R^N).
\end{equation*}
\end{proof}

\begin{remark}\label{rek:title-u-v-1}
By Lemma~\ref{lem:PS-condition-1}, we may replace the Palais--Smale
sequence $\{(u_n,v_n)\}\subset T_{\mathrm{rad}}(a_1,b_1)$ by a
nonnegative one. In fact, for $n$ sufficiently large, set
\begin{equation*}
\tilde u_n
:=
\frac{\sqrt{a_1}\,u_{n,+}}{\|u_{n,+}\|_2},
\qquad
\tilde v_n
:=
\frac{\sqrt{b_1}\,v_{n,+}}{\|v_{n,+}\|_2}.
\end{equation*}
Then
\begin{equation*}
(\tilde u_n,\tilde v_n)
\in T_{\mathrm{rad}}(a_1,b_1),
\qquad
\tilde u_n,\tilde v_n\geq0,
\end{equation*}
and
\begin{equation*}
(\tilde u_n-u_n,\tilde v_n-v_n)
\to(0,0)
\qquad\text{in }H^s(\mathbb R^N)^2.
\end{equation*}
Consequently,
\begin{equation*}
I_{\nu}(\tilde u_n,\tilde v_n)
\to M_{\nu,s}(a_1,b_1),
\qquad
\left(
I_{\nu}|_{T_{\mathrm{rad}}(a_1,b_1)}
\right)'(\tilde u_n,\tilde v_n)
\to0,
\end{equation*}
and
\begin{equation*}
P_{\nu,s}(\tilde u_n,\tilde v_n)\to0.
\end{equation*}
Thus, the Palais--Smale sequence may be assumed to be nonnegative
without affecting its variational or Pohozaev asymptotic properties.
\end{remark}

\subsection{Mountain Pass Structure and Palais--Smale Sequences}

Let $\kappa_{N,s}>0$ be chosen such that the fractional Sobolev bubble
\begin{equation*}
  U_n(x):=\kappa_{N,s}
  \left(\frac{n}{1+n^2|x|^2}\right)^{\frac{N-2s}{2}},\qquad n\in\mathbb N,
\end{equation*}
satisfies $[U_n]_s^2=\|U_n\|_{2_s^*}^{2_s^*}=S_s^{\frac{N}{2s}}$.
Let $\chi\in C_c^\infty(\mathbb R^N)$ be a radial function such that $0\le\chi\le1$,
$\chi\equiv1$ in $B_1(0)$, and $\chi\equiv0$ in $\mathbb R^N\setminus B_2(0)$. Define
\begin{equation}\label{eqn:definition-chi-Un-1}
  W_n(x):=\chi(x)U_n(x).
\end{equation}
Then $W_n\in H^s_{\mathrm{rad}}(\mathbb R^N)$,  and by the standard estimates \cite{ServadeiValdinoci2015}, we have
\begin{equation}\label{eqn:estimate-Wn-s-1}
  [W_n]_s^2=S_s^{\frac{N}{2s}}+O\left(\frac{1}{n^{N-2s}}\right),\quad
  \|W_n\|_{2_s^*}^{2_s^*}
  =S_s^{\frac{N}{2s}}+O\left(\frac{1}{n^N}\right),\quad \text{as}~ n\to\infty.
\end{equation}
Moreover, for every $1\le r<2_s^*$, one has
\begin{equation}\label{eqn:estimate-Wn-r-1}
  \|W_n\|_r^r=
  \begin{cases}
  O\left(\frac{1}{n ^{ {{\frac{(N-2s)r}{2}}} }}\right),
  & 1\le r<\frac{N}{N-2s},\\[4pt]
  O\left(\dfrac{\log n}{n^{\frac N2}}\right),
  & r=\frac{N}{N-2s},\\[6pt]
  O\left(\frac{1}{n^{ N-\frac{(N-2s)r}{2}} }\right),
  & \frac{N}{N-2s}<r<2_s^*.
  \end{cases}
\end{equation}
In particular,
\begin{equation}\label{eqn:estimate-Wn-1}
  \|W_n\|_2^2=
  \begin{cases}
  O\left(\frac{1}{n^{ (N-2s)}}\right), &2s< N<4s,\\[4pt]
  O\left(\dfrac{\log n}{n^{2s}}\right), & N=4s,  \\[6pt]
  O\left(\frac{1}{n ^{2s}}\right), & N>4s,
  \end{cases}
\end{equation}
Let $(u_0, v_0)$ the local minimizer given in  Theorem \ref{thm:mass-subcritical-critical-1}, by the standard estimates for truncated fractional Sobolev bubbles \cite{ServadeiValdinoci2015,ServadeiValdinoci2013},
we claim
\begin{equation}\label{eqn:u-W-v-1}
  \int_{\mathbb R^N}u_0W_n\,dx
  =O\left(\frac{1}{n^{\frac{N-2s}{2}}}\right),
  \qquad
  \int_{\mathbb R^N}v_0W_n\,dx
  =O\left(\frac{1}{n^{\frac{N-2s}{2}}}\right),
\end{equation}
and
\begin{equation}\label{eqn:u-W-v-2}
  \int_{\mathbb R^N}u_0W_n^{2_s^*-1}\,dx
  =O\left(\frac{1}{n^{\frac{N-2s}{2}}}\right),
  \qquad
  \int_{\mathbb R^N}v_0W_n^{2_s^*-1}\,dx
  =O\left(\frac{1}{n^{\frac{N-2s}{2}}}\right).
\end{equation}
Indeed, since $\operatorname{supp}W_n\subset B_2(0)$ and $u_0,v_0\in L^\infty(B_2(0))$, we have
\[
\int_{\mathbb R^N}u_0W_n\,dx
\le C\|W_n\|_1
=O\left(\frac{1}{n ^{\frac{N-2s}{2}}}\right),
\]
and similarly
\[
\int_{\mathbb R^N}v_0W_n\,dx
=O\left(\frac{1}{n ^{\frac{N-2s}{2}}}\right).
\]
Moreover, since $
2_s^*-1=\frac{N+2s}{N-2s}>\frac{N}{N-2s}
$,
using the general $L^r$-estimate \cite{ServadeiValdinoci2015} for $W_n$, we get
\[
\|W_n\|_{2_s^*-1}^{2_s^*-1}
=
O\left(
\frac{1}{n ^{N-\frac{N-2s}{2}(2_s^*-1)}}
\right)
=
O\left(\frac{1}{n ^{\frac{N-2s}{2}}}\right).
\]
Therefore,
\begin{equation*}
\int_{\mathbb R^N}u_0W_n^{2_s^*-1}\,dx
\le C\|W_n\|_{2_s^*-1}^{2_s^*-1}
=
O\left(\frac{1}{n ^{\frac{N-2s}{2}}}\right),
\end{equation*}
and the estimate involving $v_0$ follows in the same way.

\begin{remark}\label{rem:fractional-order-comparison}
Assume that $N\geq4s$ and $\eta>2$. Then $\frac{N}{N-2s}\leq2<\eta$,
and therefore
\begin{equation*}
\|W_n\|_{\eta}^{\eta}
\asymp
\frac{1}{n^{N-\frac{(N-2s)\eta}{2}}}.
\end{equation*}
Since $
N-\frac{(N-2s)\eta}{2}<2s$,
it follows that $\frac{1}{n^{2s}}=o\bigl(\|W_n\|_{\eta}^{\eta}\bigr)$.
Hence, if $N>4s$,
\begin{equation*}
\|W_n\|_2^2
=
o\bigl(\|W_n\|_{\eta}^{\eta}\bigr),
\end{equation*}
whereas, if $N=4s$,
\begin{equation*}
\|W_n\|_2^2
=
O\left(\frac{\log n}{n^{2s}}\right)
=
o\bigl(\|W_n\|_{\eta}^{\eta}\bigr).
\end{equation*}
\end{remark}

\begin{lemma}\label{lem:T-u0-t-1}
For any $T>0$, the following results hold uniformly for $t\in[0,T]$:
\begin{enumerate}
\item[$(i)$]$
    \Big\|u_{0}+tW_{n}\Big\|_{2}^{2}=a_{1}+o_{n}(1),
    \Big\|v_{0}+\sqrt{\frac{\beta}{\alpha}}tW_{n}\Big\|_{2}^{2}
    =b_{1}+o_{n}(1)
   $;
\item[$(ii)$]$ \|u_{0}+tW_{n}\|_{p}^{p}=\|u_{0}\|_{p}^{p}+o_{n}(1),
     \Big\|v_{0}+\sqrt{\frac{\beta}{\alpha}}tW_{n} \Big\|_{q}^{q}=\|v_{0}\|_{q}^{q}+o_{n}(1)$;

\item[$(iii)$]$  \int_{\mathbb R^N}\Big|u_0+tW_n\Big|^\alpha \Big|v_0+\sqrt{\frac{\beta}{\alpha}}t W_n \Big|^\beta dx=
\int_{\mathbb R^N}u_0^\alpha v_0^\beta dx+ (\frac{\beta}{\alpha} )^{\frac{\beta}{2}}S_s^{\frac{N}{2s}}t^{2_s^*}+o_{n}(1)$;
\item[$(iv)$]$\Big[u_{0}+tW_{n}\Big]_{s}^{2}=[ u_{0}]_{s}^{2}+S_{s}^{\frac{N}{2s}}t^{2}+o_{n}(1),  \Big[v_{0}+\sqrt{\frac{\beta}{\alpha}}tW_{n} \Big]_{s}^{2}=
[ v_{0}]_{s}^{2}+\frac{\beta}{\alpha}S_{s}^{\frac{N}{2s}}t^{2}+o_{n}(1)
   $.
\item[$(v)$] For any $\eta\in \mathbb{R}, \Big(\frac{\sqrt a_{1}}{\|u_0+tW_n\|_2} \Big)^{\eta}=1+o_n(1), \Big(\frac{\sqrt b_{1}}{ \|v_0+\sqrt{\frac{\beta}{\alpha}}tW_n  \|_2}\Big)^{\eta}=1+o_n(1), \frac{d}{dt}
  \Big[(\frac{\sqrt a_{1}}{\|u_0+tW_n\|_2} )^{\eta}\Big]=o_n(1),
  \frac{d}{dt}\Big[\big(\frac{\sqrt b_{1}}{ \|v_0+\sqrt{\frac{\beta}{\alpha}}tW_n \|_2}\big)^{\eta}\Big]=o_n(1)$.
\end{enumerate}
\end{lemma}
\begin{proof}
By a direct computation, the estimates in $(i), (ii), (iii), (iv)$ and $(v)$ follow from  \eqref{eqn:estimate-Wn-s-1}, Brezis--Lieb Lemma and the embedding
$H_{\mathrm{rad}}^{s}(\mathbb{R}^{N}) \hookrightarrow L^{r}(\mathbb{R}^{N})$  is compact for
  $r\in(2,2_{s}^{*})$.
\end{proof}

For $t\geq0$, define
\begin{equation}\label{eqn:definition-Phi-Psi-1}
\begin{cases}
\displaystyle
\Phi_{n,t}
:=
\frac{\sqrt{a_1}}{\|u_0+tW_n\|_2}
(u_0+tW_n),\\[2mm]
\displaystyle
\Psi_{n,t}
:=
\frac{\sqrt{b_1}}
{\left\|v_0+\sqrt{\frac{\beta}{\alpha}}\,tW_n\right\|_2}
\left(
v_0+\sqrt{\frac{\beta}{\alpha}}\,tW_n
\right).
\end{cases}
\end{equation}
Then, for each $n\in\mathbb N$,
\begin{equation*}
\bigl\{(\Phi_{n,t},\Psi_{n,t}):t\geq0\bigr\}
\subset T_{\mathrm{rad}}(a_1,b_1),
\end{equation*}
with $(\Phi_{n,0},\Psi_{n,0})=(u_0,v_0)$.
Therefore, define $H_n:[0,\infty)\to\mathbb R$ by
\begin{equation}\label{eqn:definition-H-1}
H_n(t):=I_{\nu}(\Phi_{n,t},\Psi_{n,t}),
\qquad t\geq0,
\end{equation}
 we have the following result.

 \begin{lemma}\label{lem:relation-Hn-m-nu-1}
There exists some $T>0$ and $n_{T}\in\mathbb{N}$ such that
\begin{equation*}
H_{n}(T)<2m_{\nu, s}(a_{1},b_{1})<0,
\qquad \forall n\geq n_{T}.
\end{equation*}
\end{lemma}
\begin{proof}
Let $T>0$ be fixed, by Lemma~\ref{lem:T-u0-t-1}, uniformly
for $t\in[0,T]$, we have
\begin{align*}
  H_n(t)
  =&\,\frac12(1+o_n(1))
  \left([u_0]_s^2+S_s^{\frac{N}{2s}}t^{2}+o_n(1)\right) +\frac12(1+o_n(1))
  \left([v_0]_s^2+\frac{\beta}{\alpha}S_s^{\frac{N}{2s}}t^{2}+o_n(1)\right) \\
  &-\frac{\mu_1}{p}(1+o_n(1))
  \left(\|u_0\|_p^p+o_n(1)\right) -\frac{\mu_2}{q}(1+o_n(1))
  \left(\|v_0\|_q^q+o_n(1)\right) \\
  &-\nu(1+o_n(1))
  \left(
  \int_{\mathbb R^N}u_0^\alpha v_0^\beta\,dx
  +
  \left(\frac{\beta}{\alpha}\right)^{\frac{\beta}{2}}
  S_s^{\frac{N}{2s}}t^{2_s^*}
  +o_n(1)
  \right).
\end{align*}
Using $I(u_0,v_0)=m_{\nu, s}(a_{1},b_{1})$,  we obtain
\begin{equation*}
\begin{aligned}
 H_n(t)
  &=
  m_{\nu, s}(a_{1},b_{1})
  +
  S_s^{\frac{N}{2s}}
  \left[
  \frac{2_s^*}{2\alpha}t^{2}
  -
  \nu\left(\frac{\beta}{\alpha}\right)^{\frac{\beta}{2}}t^{2_s^*}
  \right]
  +o_n(1)\\
  &= m_{\nu, s}(a_{1},b_{1})
  +
  S_s^{\frac{N}{2s}}
  \left[
  \frac{N}{(N-2s)\alpha}t^2
  -
  \nu\left(\frac{\beta}{\alpha}\right)^{\frac{\beta}{2}}t^{2_s^*}
  \right]
  +o_n(1).
\end{aligned}
\end{equation*}
Since $\frac{N}{(N-2s)\alpha}t^{2}-\nu\left(\frac{\beta}{\alpha}\right)^{\frac{\beta}{2}}t^{2_s^*}\to-\infty$ as $t\to+\infty$,  we  choose $T>0$ large enough such that
\begin{equation*}
  S_s^{\frac{N}{2s}}\left[\frac{N}{(N-2s)\alpha}T^{2}-\nu\left(\frac{\beta}{\alpha}\right)^{\frac{\beta}{2}}T^{2_s^*}
  \right]<m_{\nu, s}(a_{1},b_{1}).
\end{equation*}
From $m_{\nu, s}(a_{1},b_{1})<0$, then there
exists $n_T\in\mathbb N$ such that, for every $n\ge n_T$,
\begin{equation*}
  H_n(T)<2m_{\nu, s}(a_{1},b_{1})<0.
\end{equation*}
The proof is complete.
\end{proof}

\begin{lemma}\label{lem:estimate-Hn-M-nu-tn}
Let $H_n$ be defined by \eqref{eqn:definition-H-1}.
Suppose that $T>0$ and $n_T\in\mathbb N$ are given by
Lemma~\ref{lem:relation-Hn-m-nu-1}.
Then, for every $n\geq n_T$, there exists $t_n\in(0,T)$ such that
\begin{equation*}
H_n(t_n)
=
\max_{t\in[0,T]}H_n(t)
\geq M_{\nu,s}(a_1,b_1).
\end{equation*}
Moreover,
\begin{equation*}
0<
\inf_{n\geq n_T}t_n
\leq
\sup_{n\geq n_T}t_n
<+\infty.
\end{equation*}
\end{lemma}

\begin{proof}
Choose $t_{1}\in(0,1)$ sufficiently small such that $\left([u_{0}]_{s}^{2}+[v_{0}]_{s}^{2}\right)t_{1}^{2s}<\bar{\rho}$. For each $n\geq n_{T}$, define
\begin{equation*}
\gamma_{n}(t):=
\begin{cases}
\left(
\bigl[(2-2t_{1})t+t_{1}\bigr]\star u_{0},
\bigl[(2-2t_{1})t+t_{1}\bigr]\star v_{0}
\right),
& t\in\left[0,\frac{1}{2}\right],\\[2mm]
\left(
\Phi_{n,T(2t-1)},
\Psi_{n,T(2t-1)}
\right),
& t\in\left[\frac{1}{2},1\right].
\end{cases}
\end{equation*}
Since $(\Phi_{n,0},\Psi_{n,0})=(u_{0},v_{0})$, we have $\gamma_{n}\in C\bigl([0,1],T(a_{1},b_{1})\bigr)$.
Moreover,
\begin{equation*}
[\gamma_{n,1}(0)]_{s}^{2}
+
[\gamma_{n,2}(0)]_{s}^{2}
=
\left([u_{0}]_{s}^{2}+[v_{0}]_{s}^{2}\right)t_{1}^{2s}
<
\bar{\rho},
\end{equation*}
and, by Lemma~\ref{lem:relation-Hn-m-nu-1},
\begin{equation*}
I_{\nu}(\gamma_{n}(1))
=
I_{\nu}(\Phi_{n,T},\Psi_{n,T})
=
H_{n}(T)
<
2m_{\nu,s}(a_{1},b_{1}).
\end{equation*}
Hence, for any  $n\geq n_{T}$, we obtain
\begin{equation*}
\gamma_{n}\in\Gamma_{\nu}^{a_{1},b_{1}},
\qquad
M_{\nu,s}(a_{1},b_{1})
\leq
\max_{t\in[0,1]}I_{\nu}(\gamma_{n}(t)).
\end{equation*}
By Theorem~\ref{thm:mass-subcritical-critical-1} and
Lemmas~\ref{lem:positive-roots-f-1} and
\ref{lem:mountain-pass-lower-bounded}, we get
\begin{equation*}
t\longmapsto I_{\nu}(t\star u_{0},t\star v_{0})
\end{equation*}
is decreasing on $(0,1]$. Since $I_{\nu}(t\star u_{0},t\star v_{0})\to0~\text{as }t\to0^{+}$, we may choose $t_{1}$ sufficiently small so that
\begin{equation*}
I_{\nu}(t_{1}\star u_{0},t_{1}\star v_{0})<0.
\end{equation*}
Therefore,
\begin{align*}
\max_{t\in[0,1]}I_{\nu}(\gamma_{n}(t))
&=
\max\left\{
\max_{t\in[0,\frac12]}I_{\nu}(\gamma_{n}(t)),
\max_{t\in[\frac12,1]}I_{\nu}(\gamma_{n}(t))
\right\}\\
&=
\max\left\{
I_{\nu}(t_{1}\star u_{0},t_{1}\star v_{0}),
\max_{t\in[0,T]}H_{n}(t)
\right\}\\
&=
\max_{t\in[\frac{1}{2},1]}I_{\nu}(\gamma_{n}(t)) \\
&=
\max_{t\in[0,T]}H_{n}(t).
\end{align*}
Combining with Lemma \ref{lem:estimate-m-leq-I}, there exists $0<t_{n}<T$ such that
\begin{equation*}
H_{n}(t_{n})
=
\max_{t\in[0,T]}H_{n}(t)
=
\max_{t\in[0,1]}I_{\nu}(\gamma_{n}(t))
\geq
M_{\nu, s}(a_{1},b_{1})
\geq k_{0}>0.
\end{equation*}
Hence,
\begin{equation*}
\sup_{n\in\mathbb{N}}t_{n}\leq T<\infty.
\end{equation*}
We finally prove $\inf_{n\geq n_{T}}t_{n}>0$. Otherwise, up to a subsequence,
\begin{equation*}
t_{n}\to0.
\end{equation*}
By \eqref{eqn:estimate-Wn-s-1},
\eqref{eqn:estimate-Wn-1},
\eqref{eqn:definition-Phi-Psi-1}, and
Lemma~\ref{lem:T-u0-t-1}$-(v)$,
\begin{equation*}
(\Phi_{n,t_{n}},\Psi_{n,t_{n}})
\to
(u_{0},v_{0})
\qquad\text{in }H^{s}(\mathbb R^{N})^{2}.
\end{equation*}
Hence, $H_{n}(t_{n})=I_{\nu}(\Phi_{n,t_{n}},\Psi_{n,t_{n}})\to I_{\nu}(u_{0},v_{0})=m_{\nu,s}(a_{1},b_{1})<0$,
contrary to $H_{n}(t_{n})\geq M_{\nu,s}(a_{1},b_{1})\geq k_{0}>0$. Therefore,
\begin{equation*}
0<
\inf_{n\geq n_{T}}t_{n}
\leq
\sup_{n\geq n_{T}}t_{n}
<+\infty.
\end{equation*}
\end{proof}

\begin{lemma}\label{lem:fractional-max-t-1}
\begin{itemize}
\item[$(i)$]
For any $A,B>0$, the function
$t\mapsto At^2-Bt^{2_s^*}$ on $[0,\infty)$
has a unique maximizer at
\begin{equation*}
t=
\left(
\frac{(N-2s)A}{NB}
\right)^{\frac{N-2s}{4s}},
\end{equation*}
and
\begin{equation*}
\max_{t\geq0}\bigl(At^2-Bt^{2_s^*}\bigr)
=
\frac{2s}{N}
\left(\frac{N-2s}{N}\right)^{\frac{N-2s}{2s}}
A^{\frac{N}{2s}}
B^{-\frac{N-2s}{2s}}.
\end{equation*}

\item[$(ii)$]
Let
\begin{equation*}
f(t)
:=
\frac{2_s^*}{2\alpha}t^2
-\nu\left(\frac{\beta}{\alpha}\right)^{\frac{\beta}{2}}
t^{2_s^*},
\qquad t\geq0.
\end{equation*}
Then $f$ has a unique maximizer
\begin{equation*}
t_*
=
\left[
\frac{1}{\alpha\nu}
\left(\frac{\alpha}{\beta}\right)^{\frac{\beta}{2}}
\right]^{\frac{N-2s}{4s}}
=
\nu^{-\frac{N-2s}{4s}}
\alpha^{\frac{4s-(N-2s)\alpha}{8s}}
\beta^{-\frac{(N-2s)\beta}{8s}},
\end{equation*}
which is the unique positive solution of $
\frac{1}{\alpha}t
-\nu\left(\frac{\beta}{\alpha}\right)^{\frac{\beta}{2}}
t^{2_s^*-1}
=0.$
Moreover,
\begin{equation*}
f(t_*)
=
\max_{t\geq0}f(t)
=
\frac{2s}{N-2s}
\nu^{-\frac{N-2s}{2s}}
\alpha^{-\frac{\alpha(N-2s)}{4s}}
\beta^{-\frac{\beta(N-2s)}{4s}}.
\end{equation*}
For $T$ and $\{t_n\}$ as in
Lemma~\ref{lem:estimate-Hn-M-nu-tn},
\begin{equation*}
t_n\longrightarrow t^*:=t_*\in(0,T)
\qquad\text{as }n\to\infty.
\end{equation*}
\end{itemize}
\end{lemma}

\begin{proof}
For $A,B>0$ and $t>0$,
\begin{equation*}
\frac{d}{dt}\bigl(At^2-Bt^{2_s^*}\bigr)
=
t\bigl(2A-2_s^*Bt^{2_s^*-2}\bigr).
\end{equation*}
Since $2_s^*>2$, the function
$t\mapsto At^2-Bt^{2_s^*}$ is strictly increasing
on $(0,t_0)$ and strictly decreasing on $(t_0,\infty)$,
where $
t_0
=
\left(
\frac{(N-2s)A}{NB}
\right)^{\frac{N-2s}{4s}}.$
Using $2At_0^2=2_s^*Bt_0^{2_s^*}$, we obtain
\begin{equation*}
\begin{aligned}
\max_{t\geq0}\bigl(At^2-Bt^{2_s^*}\bigr)
=
At_0^2-Bt_0^{2_s^*}=
\frac{2s}{N}At_0^2=
\frac{2s}{N}
\left(\frac{N-2s}{N}\right)^{\frac{N-2s}{2s}}
A^{\frac{N}{2s}}
B^{-\frac{N-2s}{2s}}.
\end{aligned}
\end{equation*}
This proves (i).
Applying (i) with
$A=\frac{2_s^*}{2\alpha}$ and
$B=\nu(\beta/\alpha)^{\beta/2}$,
and using $\alpha+\beta=2_s^*$,
proves the stated formulas for $t_*$ and $f(t_*)$.
Furthermore,
\begin{equation*}
f'(t)
=
2_s^*
\left[
\frac{1}{\alpha}t
-\nu\left(\frac{\beta}{\alpha}\right)^{\frac{\beta}{2}}
t^{2_s^*-1}
\right],
\end{equation*}
whose unique positive zero is $t_*$.

It remains to prove the convergence of $t_n$.
By Lemma~\ref{lem:T-u0-t-1} and
\eqref{eqn:definition-Phi-Psi-1}--\eqref{eqn:definition-H-1},
\begin{equation*}
\sup_{t\in[0,T]}
\left|
H_n(t)-m_{\nu,s}(a_1,b_1)
-S_s^{\frac{N}{2s}}f(t)
\right|
\longrightarrow0.
\end{equation*}
By the choice of $T$ in the proof of
Lemma~\ref{lem:relation-Hn-m-nu-1},
\begin{equation*}
S_s^{\frac{N}{2s}}f(T)
<
m_{\nu,s}(a_1,b_1)
<
0.
\end{equation*}
Since $f(0)=0$ and $f$ is strictly increasing
on $(0,t_*)$, it follows that $0<t_*<T$.

By Lemma~\ref{lem:estimate-Hn-M-nu-tn},
$H_n(t_n)\geq H_n(t_*)$.
Hence,
\begin{equation*}
0\leq f(t_*)-f(t_n)\leq
2S_s^{-\frac{N}{2s}}
\sup_{t\in[0,T]}
\left|
H_n(t)-m_{\nu,s}(a_1,b_1)
-S_s^{\frac{N}{2s}}f(t)
\right|
\longrightarrow0.
\end{equation*}
By continuity of $f$, every accumulation point
of $\{t_n\}$ maximizes $f$ on $[0,T]$.
Since $[0,T]$ is compact and $t_*$ is the unique
maximizer, we conclude that
\begin{equation*}
t_n\longrightarrow t_*=t^*.
\end{equation*}
\end{proof}
Since $u_0,v_0>0$ and $u_0,v_0\in L^\infty(B_2(0))$,
the definition of $W_n$ and the dominated convergence theorem imply
\begin{equation*}
\begin{aligned}
n^{\frac{N-2s}{2}}
\int_{\mathbb R^N}u_0W_n\,dx
&\longrightarrow
\kappa_{N,s}
\int_{\mathbb R^N}
\frac{u_0(x)\chi(x)}{|x|^{N-2s}}\,dx
\in(0,\infty),\\
n^{\frac{N-2s}{2}}
\int_{\mathbb R^N}v_0W_n\,dx
&\longrightarrow
\kappa_{N,s}
\int_{\mathbb R^N}
\frac{v_0(x)\chi(x)}{|x|^{N-2s}}\,dx
\in(0,\infty).
\end{aligned}
\end{equation*}
Moreover, for $N>4s$, a change of variables gives
\begin{equation*}
\begin{aligned}
n^{2s}\|W_n\|_2^2
=
\kappa_{N,s}^2
\int_{\mathbb R^N}
\frac{\chi(x/n)^2}{(1+|x|^2)^{N-2s}}\,dx\longrightarrow
\kappa_{N,s}^2
\int_{\mathbb R^N}
\frac{dx}{(1+|x|^2)^{N-2s}}
\in(0,\infty).
\end{aligned}
\end{equation*}
For $2s<N<6s$, \eqref{eqn:estimate-Wn-1} implies $
\|W_n\|_2^2
=
o\left(n^{-\frac{N-2s}{2}}\right)$. Since
\begin{equation*}
\begin{aligned}
\|u_0+t_nW_n\|_2^2
&=
a_1+2t_n\int_{\mathbb R^N}u_0W_n\,dx
+t_n^2\|W_n\|_2^2,\\
\left\|v_0+\sqrt{\frac{\beta}{\alpha}}\,t_nW_n\right\|_2^2
&=
b_1+2\sqrt{\frac{\beta}{\alpha}}\,t_n
\int_{\mathbb R^N}v_0W_n\,dx
+\frac{\beta}{\alpha}t_n^2\|W_n\|_2^2,
\end{aligned}
\end{equation*}
and $t_n\to t^*\in(0,T)$, Taylor's formula gives
\begin{equation}\label{eqn:estimate-u-W-l1}
\frac{\sqrt{a_1}}{\|u_0+t_nW_n\|_2}
=
\begin{cases}
1-\ell_1n^{-\frac{N-2s}{2}}
+o\left(n^{-\frac{N-2s}{2}}\right),
& 2s<N\leq6s,\\[4pt]
1-\ell_1n^{-2s}+o(n^{-2s}),
& N>6s,
\end{cases}
\end{equation}
and
\begin{equation}\label{eqn:estimate-u-W-l2}
\frac{\sqrt{b_1}}
{\left\|v_0+\sqrt{\frac{\beta}{\alpha}}\,t_nW_n\right\|_2}
=
\begin{cases}
1-\ell_2n^{-\frac{N-2s}{2}}
+o\left(n^{-\frac{N-2s}{2}}\right),
& 2s<N\leq6s,\\[4pt]
1-\ell_2n^{-2s}+o(n^{-2s}),
& N>6s,
\end{cases}
\end{equation}
where $\ell_1,\ell_2>0$ are independent of $n$. Then
\begin{equation}\label{eqn:estimate-u-W-p-l1}
\left(
\frac{\sqrt{a_1}}{\|u_0+t_nW_n\|_2}
\right)^p
=
\begin{cases}
1-p\ell_1\frac{1}{n^{\frac{N-2s}{2}}}
+o\left(\frac{1}{n^{\frac{N-2s}{2}}}\right),
& \text{if } 2s<N\le 6s,\\[6pt]
1-p\ell_1\frac{1}{n^{2s}}
+o\left(\frac{1}{n^{2s}}\right),
& \text{if } N>6s,
\end{cases}
\end{equation}
and
\begin{equation}\label{eqn:estimate-u-W-q-l1}
\left(
\frac{\sqrt{b_1}}{\left\|v_0+\sqrt{\frac{\beta}{\alpha}}t_nW_n\right\|_2}
\right)^q
=
\begin{cases}
1-q\ell_2\frac{1}{n^{\frac{N-2s}{2}}}
+o\left(\frac{1}{n^{\frac{N-2s}{2}}}\right),
& \text{if } 2s<N\le 6s,\\[6pt]
1-q\ell_2\frac{1}{n^{2s}}
+o\left(\frac{1}{n^{2s}}\right),
& \text{if } N>6s.
\end{cases}
\end{equation}

\begin{lemma}\label{lem:w-ell-1}
Let $\ell_1$ and $\ell_2$ be defined by
\eqref{eqn:estimate-u-W-l1} and \eqref{eqn:estimate-u-W-l2},
respectively. As $n\to\infty$, the following asymptotic relations hold.

If $2s<N<6s$, then
\begin{equation*}
\int_{\mathbb R^N}u_0W_n\,dx\,t_n
=
a_1\ell_1\frac{1}{n^{\frac{N-2s}{2}}}
+
o\left(
\frac{1}{n^{\frac{N-2s}{2}}}
\right),
\end{equation*}
and
\begin{equation*}
\int_{\mathbb R^N}v_0W_n\,dx\,
\sqrt{\frac{\beta}{\alpha}}\,t_n
=
b_1\ell_2\frac{1}{n^{\frac{N-2s}{2}}}
+
o\left(
\frac{1}{n^{\frac{N-2s}{2}}}
\right).
\end{equation*}

If $N=6s$, then
\begin{equation*}
2\int_{\mathbb R^N}u_0W_n\,dx\,t_n
+
\|W_n\|_2^2t_n^2
=
2a_1\ell_1\frac{1}{n^{2s}}
+
o\left(
\frac{1}{n^{2s}}
\right),
\end{equation*}
and
\begin{equation*}
2\int_{\mathbb R^N}v_0W_n\,dx\,
\sqrt{\frac{\beta}{\alpha}}\,t_n
+
\frac{\beta}{\alpha}\|W_n\|_2^2t_n^2
=
2b_1\ell_2\frac{1}{n^{2s}}
+
o\left(
\frac{1}{n^{2s}}
\right).
\end{equation*}

If $N>6s$, then
\begin{equation*}
\|W_n\|_2^2t_n^2
=
2a_1\ell_1\frac{1}{n^{2s}}
+
o\left(
\frac{1}{n^{2s}}
\right),
\qquad
\int_{\mathbb R^N}u_0W_n\,dx\,t_n
=
o\left(
\frac{1}{n^{2s}}
\right),
\end{equation*}
and
\begin{equation*}
\frac{\beta}{\alpha}\|W_n\|_2^2t_n^2
=
2b_1\ell_2\frac{1}{n^{2s}}
+
o\left(
\frac{1}{n^{2s}}
\right),
\qquad
\int_{\mathbb R^N}v_0W_n\,dx\,
\sqrt{\frac{\beta}{\alpha}}\,t_n
=
o\left(
\frac{1}{n^{2s}}
\right).
\end{equation*}
In particular, for $N>6s$,
\begin{equation*}
\frac{\ell_2}{\ell_1}
=
\frac{a_1\beta}{b_1\alpha}.
\end{equation*}
\end{lemma}

\begin{proof}
Since $
\|u_0+t_nW_n\|_2^2=a_1+2t_n\int_{\mathbb R^N}u_0W_n\,dx+t_n^2\|W_n\|_2^2$
and
$ \|v_0+\sqrt{\frac{\beta}{\alpha}}t_nW_n\|_2^2=b_1+2\sqrt{\frac{\beta}{\alpha}}t_n\int_{\mathbb R^N}v_0W_n\,dx+\frac{\beta}{\alpha}t_n^2\|W_n\|_2^2$, by   \eqref{eqn:estimate-u-W-l1} and \eqref{eqn:estimate-u-W-l2}, we also have
\[
\|u_0+t_nW_n\|_2^2
=
a_1+2a_1\ell_1\varepsilon_n+o(\varepsilon_n)
\]
and
\[
 \|v_0+\sqrt{\frac{\beta}{\alpha}}t_nW_n \|_2^2
=
b_1+2b_1\ell_2\varepsilon_n+o(\varepsilon_n),
\]
where $
\varepsilon_n=
\begin{cases}
n^{-\frac{N-2s}{2}}, & \text{if }2s<N\le 6s \\[4pt]
n^{-2s}, & \text{if }N>6s
\end{cases}
$. Therefore
\[
2t_n\int_{\mathbb R^N}u_0W_n\,dx+t_n^2\|W_n\|_2^2
=
2a_1\ell_1\varepsilon_n+o(\varepsilon_n)
\]
and
\[
2\sqrt{\frac{\beta}{\alpha}}t_n\int_{\mathbb R^N}v_0W_n\,dx
+
\frac{\beta}{\alpha}t_n^2\|W_n\|_2^2
=
2b_1\ell_2\varepsilon_n+o(\varepsilon_n).
\]
If $2s<N<6s$, then
$\frac{N-2s}{2}<2s$. Hence
\begin{equation}\label{eqn:u0-Wn-a1-tn-1}
t_n\int_{\mathbb R^N}u_0W_n\,dx\,
=
a_1\ell_1\frac{1}{n^{\frac{N-2s}{2}}}
+
o\left(\frac{1}{n^{\frac{N-2s}{2}}}\right)
\end{equation}
and
\begin{equation}\label{eqn:v0-Wn-a1-tn-1}
t_n\int_{\mathbb R^N}v_0W_n\,dx\,\sqrt{\frac{\beta}{\alpha}}
=
b_1\ell_2\frac{1}{n^{\frac{N-2s}{2}}}
+
o\left(\frac{1}{n^{\frac{N-2s}{2}}}\right).
\end{equation}
Similarly, for $N=6s$, we can prove that
\[
2\int_{\mathbb R^N}u_0W_n\,dx\,t_n
+
\|W_n\|_2^2t_n^2
=
2a_1\ell_1\frac{1}{n^{2s}}
+
o\left(\frac{1}{n^{2s}}\right),
\]
and
\[
2\int_{\mathbb R^N}v_0W_n\,dx\,\sqrt{\frac{\beta}{\alpha}}t_n
+
\frac{\beta}{\alpha}\|W_n\|_2^2t_n^2
=
2b_1\ell_2\frac{1}{n^{2s}}
+
o\left(\frac{1}{n^{2s}}\right).
\]
If $N>6s$,  we have
\begin{equation}\label{eqn:Wn-ell-a-1}
\|W_n\|_2^2t_n^2
=
2a_1\ell_1\frac{1}{n^{2s}}
+
o\left(\frac{1}{n^{2s}}\right),
\qquad
\int_{\mathbb R^N}u_0W_n\,dx\,t_n
=
o\left(\frac{1}{n^{2s}}\right),
\end{equation}
and
\begin{equation}\label{eqn:Wn-ell-b-1}
\frac{\beta}{\alpha}\|W_n\|_2^2t_n^2
=
2b_1\ell_2\frac{1}{n^{2s}}
+
o\left(\frac{1}{n^{2s}}\right),
\qquad
\int_{\mathbb R^N}v_0W_n\,dx\,\sqrt{\frac{\beta}{\alpha}}t_n
=
o\left(\frac{1}{n^{2s}}\right)
\end{equation}
In particular, using \eqref{eqn:Wn-ell-a-1} and \eqref{eqn:Wn-ell-b-1}, we obtain
$
\frac{\ell_2}{\ell_1}
=
\frac{a_1\beta}{b_1\alpha}.
$
\end{proof}

We next establish two auxiliary estimates that will be used in the
estimation of the mountain pass level. The first one applies to the range
$2s<N<6s$, while the second one is needed when $N\geq6s$.

\begin{lemma}\label{cor:alpha-u0-Wn-t-1}
Assume that $\frac{1}{2}<s<1$, $2s<N<6s$, $\alpha>1$, $\beta>1$, and $\alpha+\beta=2_s^* $. Let $ W_n $ be defined  in \eqref{eqn:definition-chi-Un-1}, then
\begin{equation}
\begin{aligned}
&\left(u_0+tW_n\right)^\alpha
\left(v_0+\sqrt{\frac{\beta}{\alpha}}\,tW_n\right)^\beta
-u_0^\alpha v_0^\beta
-\left(\frac{\beta}{\alpha}\right)^{\frac{\beta}{2}}
t^{2_s^*}W_n^{2_s^*}  \\
&\quad
-\alpha u_0^{\alpha-1}v_0^\beta tW_n
-\beta\sqrt{\frac{\beta}{\alpha}}\,
u_0^\alpha v_0^{\beta-1}tW_n  \\
&\geq
A_1\left(\frac{\beta}{\alpha}\right)^{\frac{\beta}{2}}
t^{2_s^*-1}W_n^{2_s^*-1}
-A_2\left(\frac{\beta}{\alpha}\right)^{\frac{\beta}{2}}
t^2W_n^2 .
\end{aligned}
\end{equation}
for all $t\ge 0$ and $x\in \mathbb{R}^N$, where $A_1$ and $A_2$ are given in Lemma \ref{lem:alpha-beta-L1-L2-1}.
\end{lemma}

\begin{proof}
Since $u_0$ and $v_0$ are positive radial
decreasing functions  in $\overline{B_2(0)}$,
there exist constants $0<L_1\leq L_2<+\infty$ such that
\begin{equation*}
L_1\leq u_0(x)\leq L_2,\qquad
L_1\leq \sqrt{\frac{\alpha}{\beta}}\,v_0(x)\leq L_2,
\qquad x\in \overline{B_2(0)}.
\end{equation*}
Applying Lemma \ref{lem:alpha-beta-L1-L2-1} with $t_1=u_0(x), t_2=\sqrt{\frac{\alpha}{\beta}}\,v_0(x) $ and $\tau=tW_n(x)$, we obtain, for $x\in B_2(0)$ and $t\geq 0$,
\begin{equation}\label{eqn:alpha-u-W-beta-1}
\begin{aligned}
&\left(u_0+tW_n\right)^\alpha
\left(\sqrt{\frac{\alpha}{\beta}}\,v_0+tW_n\right)^\beta
-u_0^\alpha
\left(\sqrt{\frac{\alpha}{\beta}}\,v_0\right)^\beta
-t^{2_s^*}W_n^{2_s^*}  \\
&\quad
-\alpha u_0^{\alpha-1}
\left(\sqrt{\frac{\alpha}{\beta}}\,v_0\right)^\beta tW_n
-\beta
\left(\sqrt{\frac{\alpha}{\beta}}\,v_0\right)^{\beta-1}
u_0^\alpha tW_n  \\
&\geq
A_1t^{2_s^*-1}W_n^{2_s^*-1}
-A_2t^2W_n^2 .
\end{aligned}
\end{equation}
Multiplying \eqref{eqn:alpha-u-W-beta-1} by $\left(\frac{\beta}{\alpha}\right)^{\frac{\beta}{2}}$, we have
\begin{equation*}
\begin{aligned}
&\left(\frac{\beta}{\alpha}\right)^{\frac{\beta}{2}}
\left(u_0+tW_n\right)^\alpha
\left(\sqrt{\frac{\alpha}{\beta}}\,v_0+tW_n\right)^\beta
-u_0^\alpha v_0^\beta
-\left(\frac{\beta}{\alpha}\right)^{\frac{\beta}{2}}
t^{2_s^*}W_n^{2_s^*}  \\
&\quad
-\alpha u_0^{\alpha-1}v_0^\beta tW_n
-\beta
\left(\frac{\beta}{\alpha}\right)^{\frac{\beta}{2}}
\left(\sqrt{\frac{\alpha}{\beta}}\,v_0\right)^{\beta-1}
u_0^\alpha tW_n  \\
&=\left(u_0+tW_n\right)^\alpha
\left(v_0+\sqrt{\frac{\beta}{\alpha}}\,tW_n\right)^\beta
-u_0^\alpha v_0^\beta
-\left(\frac{\beta}{\alpha}\right)^{\frac{\beta}{2}}
t^{2_s^*}W_n^{2_s^*}  \\
&\quad
-\alpha u_0^{\alpha-1}v_0^\beta tW_n
-\beta\sqrt{\frac{\beta}{\alpha}}\,
u_0^\alpha v_0^{\beta-1}tW_n  \\
&\geq
A_1\left(\frac{\beta}{\alpha}\right)^{\frac{\beta}{2}}
t^{2_s^*-1}W_n^{2_s^*-1}
-A_2\left(\frac{\beta}{\alpha}\right)^{\frac{\beta}{2}}
t^2W_n^2 .
\end{aligned}
\end{equation*}
 For $x\in \mathbb R^N\setminus B_2(0)$,since $\operatorname{supp}W_n\subset B_2(0)$, we have $
W_n(x)=0$. Hence
\begin{equation*}\small
\left(u_0+tW_n\right)^\alpha
\left(v_0+\sqrt{\frac{\beta}{\alpha}}\,tW_n\right)^\beta
-u_0^\alpha v_0^\beta
-\left(\frac{\beta}{\alpha}\right)^{\frac{\beta}{2}}
t^{2_s^*}W_n^{2_s^*}
-\alpha u_0^{\alpha-1}v_0^\beta tW_n
-\beta\sqrt{\frac{\beta}{\alpha}}\,
u_0^\alpha v_0^{\beta-1}tW_n
=0
\end{equation*}
and
\begin{equation*}
A_1\left(\frac{\beta}{\alpha}\right)^{\frac{\beta}{2}}
t^{2_s^*-1}W_n^{2_s^*-1}
-A_2\left(\frac{\beta}{\alpha}\right)^{\frac{\beta}{2}}
t^2W_n^2=0.
\end{equation*}
Therefore the pointwise estimate holds for all $x\in \mathbb R^N$. The proof is complete.
\end{proof}

\begin{lemma}\label{lem:u0-6s-p-q1}
Assume that $N\geq 6s$ and $p,q>2$. Then there exists a constant
$A>0$, independent of $n$ and $t$, such that, for all $t\geq 0$ and
$x\in\mathbb R^N$,
\begin{equation}\label{eqn:u0-theta-W-N-1}
\left(u_0+\theta W_n\right)^p-u_0^p-pu_0^{p-1}\theta W_n
\geq A \theta^p W_n^p
\end{equation}
and
\begin{equation}\label{eqn:V0-theta-W-N-1}
\left(v_0+\sqrt{\frac{\beta}{\alpha}}\,\theta W_n\right)^q
-v_0^q
-qv_0^{q-1}\sqrt{\frac{\beta}{\alpha}}\,\theta W_n
\geq
A\left(\frac{\beta}{\alpha}\right)^{\frac q2}\theta ^qW_n^q .
\end{equation}
\end{lemma}

\begin{proof}
By Lemma \ref{lem:L1-L2-eta-1}, applied with
 \begin{equation*}
 (\eta,t,\tau)=(p,u_0(x),\theta W_n(x))
\end{equation*}
 and
 \begin{equation*}
(\eta,t,\tau)=(q,v_0(x),\sqrt{\frac{\beta}{\alpha}}\,\theta W_n(x))
 \end{equation*}
respectively, and using the uniform bounds of $u_0,v_0$ on $\operatorname{supp}W_n$, we get \eqref{eqn:u0-theta-W-N-1} and  \eqref{eqn:V0-theta-W-N-1}.
\end{proof}

\subsection{Energy Estimates at the Minimax Level}

We next prove the following result.

\begin{proposition}\label{pro:Hn-tn-n-1}
Under the assumptions of
Theorem~\ref{thm:Fractional-mountain-pass-solution},
let $H_n$ be defined by \eqref{eqn:definition-H-1}
and let $t_n$ be as in
Lemma~\ref{lem:estimate-Hn-M-nu-tn}.
Then, for all sufficiently large $n$,
\begin{equation}\label{eqn:estimate-Hn-tn-m-1}
H_n(t_n)
<
m_{\nu,s}(a_1,b_1)
+\frac{2s}{N-2s}
\nu^{-\frac{N-2s}{2s}}
\alpha^{-\frac{\alpha(N-2s)}{4s}}
\beta^{-\frac{\beta(N-2s)}{4s}}
S_s^{\frac{N}{2s}}.
\end{equation}
\end{proposition}

\begin{proof}
For $\frac{N}{N-2s}<r<2_s^*$, the definition of $W_n$,
a change of variables, and the dominated convergence theorem give
\begin{equation}\label{eqn:positive-Wn-r-limit}
\begin{aligned}
n^{N-\frac{N-2s}{2}r}\|W_n\|_r^r=
\kappa_{N,s}^r
\int_{\mathbb R^N}
\frac{\chi(x/n)^r}
{(1+|x|^2)^{\frac{N-2s}{2}r}}\,dx\longrightarrow
\kappa_{N,s}^r
\int_{\mathbb R^N}
\frac{dx}
{(1+|x|^2)^{\frac{N-2s}{2}r}}
\in(0,\infty).
\end{aligned}
\end{equation}
Recall $t_n\to t^*>0$ and the function $f$ defined in
Lemma~\ref{lem:fractional-max-t-1}(ii). Then
\begin{equation*}
\frac{1}{\alpha}(t^*)^2
-
\nu\left(\frac{\beta}{\alpha}\right)^{\frac{\beta}{2}}
(t^*)^{2_s^*}
=0,
\end{equation*}
and
\begin{equation*}
f(t_n)\leq f(t^*)
=
\frac{2s}{N-2s}
\nu^{-\frac{N-2s}{2s}}
\alpha^{-\frac{\alpha(N-2s)}{4s}}
\beta^{-\frac{\beta(N-2s)}{4s}}.
\end{equation*}

Testing \eqref{eqn:fractional-system-1} at $(u_0,v_0)$
with $W_n$, we obtain
\begin{equation}\label{eqn:u0-Wn-tn-1}
\begin{aligned}
&t_n\int_{\mathbb R^N}
(-\Delta)^{s/2}u_0(-\Delta)^{s/2}W_n\,dx\\
&\quad=
-\lambda_1t_n\int_{\mathbb R^N}u_0W_n\,dx
+\mu_1t_n\int_{\mathbb R^N}u_0^{p-1}W_n\,dx
+\nu\alpha t_n\int_{\mathbb R^N}
u_0^{\alpha-1}v_0^\beta W_n\,dx
\end{aligned}
\end{equation}
and
\begin{equation}\label{eqn:v0-Wn-tn-1}
\begin{aligned}
&\sqrt{\frac{\beta}{\alpha}}\,t_n
\int_{\mathbb R^N}
(-\Delta)^{s/2}v_0(-\Delta)^{s/2}W_n\,dx\\
&=
-\lambda_2\sqrt{\frac{\beta}{\alpha}}\,t_n
\int_{\mathbb R^N}v_0W_n\,dx
+\mu_2\sqrt{\frac{\beta}{\alpha}}\,t_n
\int_{\mathbb R^N}v_0^{q-1}W_n\,dx
+\nu\beta\sqrt{\frac{\beta}{\alpha}}\,t_n
\int_{\mathbb R^N}u_0^\alpha v_0^{\beta-1}W_n\,dx.
\end{aligned}
\end{equation}
Testing the first and second equations with $u_0$ and $v_0$,
respectively, also gives
\begin{equation}\label{eqn:u0-s-nu-v0-1}
[u_0]_s^2-\mu_1\|u_0\|_p^p
-\nu\alpha\int_{\mathbb R^N}u_0^\alpha v_0^\beta\,dx
=-\lambda_1a_1
\end{equation}
and
\begin{equation}\label{eqn:u0-s-nu-v0-2}
[v_0]_s^2-\mu_2\|v_0\|_q^q
-\nu\beta\int_{\mathbb R^N}u_0^\alpha v_0^\beta\,dx
=-\lambda_2b_1.
\end{equation}
Since $I_\nu(u_0,v_0)=m_{\nu,s}(a_1,b_1)$,
by \eqref{eqn:estimate-Wn-s-1},
\eqref{eqn:u0-Wn-tn-1}, and \eqref{eqn:v0-Wn-tn-1},
\begin{equation}\label{eqn:estimate-Hn-u0-v0-1}
\begin{aligned}
&I_\nu\left(
u_0+t_nW_n,\,
v_0+\sqrt{\frac{\beta}{\alpha}}\,t_nW_n
\right)\\
&=
m_{\nu,s}(a_1,b_1)
+S_s^{\frac{N}{2s}}f(t_n)
-\lambda_1t_n\int_{\mathbb R^N}u_0W_n\,dx
-\lambda_2\sqrt{\frac{\beta}{\alpha}}\,t_n
\int_{\mathbb R^N}v_0W_n\,dx\\
&\quad
-\frac{\mu_1}{p}
\int_{\mathbb R^N}
\left[
(u_0+t_nW_n)^p-u_0^p-pu_0^{p-1}t_nW_n
\right]\,dx\\
&\quad
-\frac{\mu_2}{q}
\int_{\mathbb R^N}
\Bigg[
\left(v_0+\sqrt{\frac{\beta}{\alpha}}\,t_nW_n\right)^q
-v_0^q
-qv_0^{q-1}\sqrt{\frac{\beta}{\alpha}}\,t_nW_n
\Bigg]\,dx\\
&\quad
-\nu\int_{\mathbb R^N}
\Bigg[
(u_0+t_nW_n)^\alpha
\left(v_0+\sqrt{\frac{\beta}{\alpha}}\,t_nW_n\right)^\beta
-u_0^\alpha v_0^\beta
-\alpha u_0^{\alpha-1}v_0^\beta t_nW_n
-\beta u_0^\alpha v_0^{\beta-1}
\sqrt{\frac{\beta}{\alpha}}\,t_nW_n\\
&\hspace{22mm}
-\left(\frac{\beta}{\alpha}\right)^{\frac{\beta}{2}}
t_n^{2_s^*}W_n^{2_s^*}
\Bigg]\,dx
+O\left(n^{-(N-2s)}\right).
\end{aligned}
\end{equation}
Moreover, Taylor's formula implies
\begin{equation}\label{eqn:basic-inequality-1}
(a+b)^r
\geq
a^r+ra^{r-1}b+\frac{r(r-1)}{2}a^{r-2}b^2,
\qquad a,b\geq0,\quad r>2.
\end{equation}
Assume first that $2s<N<6s$.
By \eqref{eqn:estimate-u-W-l1},
\eqref{eqn:estimate-u-W-l2},
Lemma~\ref{lem:T-u0-t-1}(ii)--(iv), and
\eqref{eqn:u0-s-nu-v0-1}--\eqref{eqn:u0-s-nu-v0-2},
\begin{equation*}
\begin{aligned}
H_n(t_n)
&=
I_\nu\left(
u_0+t_nW_n,\,
v_0+\sqrt{\frac{\beta}{\alpha}}\,t_nW_n
\right)\\
&\quad
+\left(\lambda_1a_1\ell_1+\lambda_2b_1\ell_2\right)
n^{-\frac{N-2s}{2}}\\
&\quad
-(\alpha\ell_1+\beta\ell_2)
S_s^{\frac{N}{2s}}n^{-\frac{N-2s}{2}}
\left[
\frac{1}{\alpha}(t^*)^2
-\nu\left(\frac{\beta}{\alpha}\right)^{\frac{\beta}{2}}
(t^*)^{2_s^*}
\right]
+o\left(n^{-\frac{N-2s}{2}}\right)\\
&=
I_\nu\left(
u_0+t_nW_n,\,
v_0+\sqrt{\frac{\beta}{\alpha}}\,t_nW_n
\right)
+\lambda_1t_n\int_{\mathbb R^N}u_0W_n\,dx\\
&\quad
+\lambda_2\sqrt{\frac{\beta}{\alpha}}\,t_n
\int_{\mathbb R^N}v_0W_n\,dx
+o\left(n^{-\frac{N-2s}{2}}\right),
\end{aligned}
\end{equation*}
where the last equality follows from
Lemma~\ref{lem:w-ell-1} and the identity satisfied by $t^*$.
Consequently, \eqref{eqn:estimate-Hn-u0-v0-1},
\eqref{eqn:basic-inequality-1}, and
Lemma~\ref{cor:alpha-u0-Wn-t-1} imply
\begin{equation*}
\begin{aligned}
H_n(t_n)
&\leq
m_{\nu,s}(a_1,b_1)+S_s^{\frac{N}{2s}}f(t_n)
-\nu A_1
\left(\frac{\beta}{\alpha}\right)^{\frac{\beta}{2}}
t_n^{2_s^*-1}
\|W_n\|_{2_s^*-1}^{2_s^*-1}\\
&\quad
+\nu A_2
\left(\frac{\beta}{\alpha}\right)^{\frac{\beta}{2}}
t_n^2\|W_n\|_2^2
+o\left(n^{-\frac{N-2s}{2}}\right).
\end{aligned}
\end{equation*}
By \eqref{eqn:positive-Wn-r-limit} with $r=2_s^*-1$
and \eqref{eqn:estimate-Wn-1},
\begin{equation*}
\|W_n\|_{2_s^*-1}^{2_s^*-1}
\asymp n^{-\frac{N-2s}{2}},
\qquad
\|W_n\|_2^2
=o\left(n^{-\frac{N-2s}{2}}\right).
\end{equation*}
Since $t_n\to t^*>0$, there exists $c>0$,
independent of $n$, such that
\begin{equation*}
\begin{aligned}
H_n(t_n)
&\leq
m_{\nu,s}(a_1,b_1)+S_s^{\frac{N}{2s}}f(t_n)
-cn^{-\frac{N-2s}{2}}
+o\left(n^{-\frac{N-2s}{2}}\right)\\
&\leq
m_{\nu,s}(a_1,b_1)+S_s^{\frac{N}{2s}}f(t^*)
-\frac{c}{2}n^{-\frac{N-2s}{2}}\\
&<
m_{\nu,s}(a_1,b_1)+S_s^{\frac{N}{2s}}f(t^*)
\end{aligned}
\end{equation*}
for all sufficiently large $n$.
Thus \eqref{eqn:estimate-Hn-tn-m-1} holds for $2s<N<6s$.

Now assume that $N\geq6s$.
By \eqref{eqn:estimate-u-W-l1},
\eqref{eqn:estimate-u-W-l2}, and
Lemma~\ref{lem:T-u0-t-1}(ii)--(iv),
\begin{equation}\label{eqn:N-6s-Hn-t-1}
H_n(t_n)
=
I_\nu\left(
u_0+t_nW_n,\,
v_0+\sqrt{\frac{\beta}{\alpha}}\,t_nW_n
\right)
+O(n^{-2s}).
\end{equation}
Moreover, \eqref{eqn:u-W-v-1} and $t_n\to t^*>0$ imply
\begin{equation*}
t_n\int_{\mathbb R^N}u_0W_n\,dx
+
\sqrt{\frac{\beta}{\alpha}}\,t_n
\int_{\mathbb R^N}v_0W_n\,dx
=
O\left(n^{-\frac{N-2s}{2}}\right)
=
O(n^{-2s}).
\end{equation*}

Since $p,q>2>\frac{N}{N-2s}$,
Lemma~\ref{lem:u0-6s-p-q1} and
\eqref{eqn:positive-Wn-r-limit} give
\begin{equation*}
\begin{aligned}
\frac{\mu_1}{p}
\int_{\mathbb R^N}
\left[
(u_0+t_nW_n)^p-u_0^p-pu_0^{p-1}t_nW_n
\right]\,dx\geq
c\|W_n\|_p^p
\geq c n^{-N+\frac{N-2s}{2}p}
\end{aligned}
\end{equation*}
and
\begin{equation*}
\begin{aligned}
&\frac{\mu_2}{q}
\int_{\mathbb R^N}
\Bigg[
\left(v_0+\sqrt{\frac{\beta}{\alpha}}\,t_nW_n\right)^q
-v_0^q
-qv_0^{q-1}\sqrt{\frac{\beta}{\alpha}}\,t_nW_n
\Bigg]\,dx\geq
c\|W_n\|_q^q
\geq c n^{-N+\frac{N-2s}{2}q}
\end{aligned}
\end{equation*}
for all sufficiently large $n$.
By Lemma~\ref{lem:t1-tau1-1}, the mixed remainder
in \eqref{eqn:estimate-Hn-u0-v0-1} is nonnegative.
Hence \eqref{eqn:estimate-Hn-u0-v0-1} and
\eqref{eqn:N-6s-Hn-t-1} imply
\begin{equation*}
\begin{aligned}
H_n(t_n)
&\leq
m_{\nu,s}(a_1,b_1)+S_s^{\frac{N}{2s}}f(t_n)
+Cn^{-2s}\\
&\quad
-cn^{-N+\frac{N-2s}{2}p}
-cn^{-N+\frac{N-2s}{2}q}.
\end{aligned}
\end{equation*}
Since $2<p,q<2_s^*$,
\begin{equation*}
0<N-\frac{N-2s}{2}r<2s,
\qquad r\in\{p,q\}.
\end{equation*}
Therefore, for all sufficiently large $n$,
\begin{equation*}
\begin{aligned}
H_n(t_n)
\leq
m_{\nu,s}(a_1,b_1)+S_s^{\frac{N}{2s}}f(t^*)
-\frac{c}{2}
n^{-N+\frac{N-2s}{2}\max\{p,q\}}<
m_{\nu,s}(a_1,b_1)+S_s^{\frac{N}{2s}}f(t^*).
\end{aligned}
\end{equation*}
This proves \eqref{eqn:estimate-Hn-tn-m-1}.
\end{proof}

\subsection{Concentration Analysis and Strong Convergence}

Let $\{(u_n,v_n)\}\subset T_{\rm rad}(a_1,b_1)$ be a nonnegative
$(PSP)_{M_{\nu,s}(a_1,b_1)}$ sequence for
$I_{\nu}|_{T_{\rm rad}(a_1,b_1)}$ as in
Remark~\ref{rek:title-u-v-1}, then
\begin{equation*}
u_n,v_n\in H_{\rm rad}^s(\mathbb R^N),\qquad
u_n,v_n\geq0,\qquad
\|u_n\|_2^2=a_1,\qquad
\|v_n\|_2^2=b_1.
\end{equation*}
Moreover, there exist
$\{\lambda_{1,n}\},\{\lambda_{2,n}\}\subset\mathbb R$ such that
\begin{equation}\label{eqn:fractional-PS-equation-1}
\left\{
\begin{aligned}
(-\Delta)^s u_n+\lambda_{1,n}u_n
&=
\mu_1u_n^{p-1}
+\nu\alpha u_n^{\alpha-1}v_n^\beta
+o_n(1)
&&\text{in }(H^s(\mathbb R^N))^{-1},\\
(-\Delta)^s v_n+\lambda_{2,n}v_n
&=
\mu_2v_n^{q-1}
+\nu\beta u_n^\alpha v_n^{\beta-1}
+o_n(1)
&&\text{in }(H^s(\mathbb R^N))^{-1},
\end{aligned}
\right.
\end{equation}
and
\begin{equation}\label{eqn:fractional-pohozaev-small}
P_{\nu,s}(u_n,v_n)=o_n(1).
\end{equation}

\begin{lemma}\label{lem:un-PSP-bounded-1}
Let $\{(u_n,v_n)\}\subset T_{\rm rad}(a_1,b_1)$ be a nonnegative
$(PSP)_{M_{\nu, s}(a_1,b_1)}$ sequence for
$I\big|_{T_{\rm rad}(a_1,b_1)}$,
then $\{(u_n,v_n)\}$ is bounded in $H^s(\mathbb R^N)^2$.
In particular, $\{\lambda_{1,n}\}$ and $\{\lambda_{2,n}\}$ are bounded in $\mathbb R$.
\end{lemma}

\begin{proof}
Since $I_{\nu}(u_n,v_n)\to M_{\nu, s}(a_1,b_1)$ and $ P_{\nu, s}(u_n,v_n)=o_n(1)$,
we have
\[
I(u_n,v_n)-\frac1{2_s^*}P_{\nu, s}(u_n,v_n)=M_{\nu, s}(a_1,b_1)+o_n(1).
\]
By the definitions of $I_{\nu}$ and $P_{\nu, s}$, we get
\[
\Bigl(\frac12-\frac1{2_s^*}\Bigr)\bigl([u_n]_s^2+[v_n]_s^2\bigr)
=
M_{\nu, s}(a_1,b_1)
+\mu_1\Bigl(\frac1p-\frac{\gamma_p}{sp\,2_s^*}\Bigr)\|u_n\|_p^p
+\mu_2\Bigl(\frac1q-\frac{\gamma_q}{sq\,2_s^*}\Bigr)\|v_n\|_q^q
+o_n(1).
\]
Using the fractional Gagliardo--Nirenberg inequality, we obtain
\[
\|u_n\|_p^p
\le C_p a_1^{\frac12\left(p-\frac{\gamma_p}{s}\right)}
[u_n]_s^{\frac{\gamma_p}{s}},
\qquad
\|v_n\|_q^q
\le C_q b_1^{\frac12\left(q-\frac{\gamma_q}{s}\right)}
[v_n]_s^{\frac{\gamma_q}{s}} .
\]
Hence, there exists $C_{1}, C_{2}, C_{3}$ such that
\[
[u_n]_s^2+[v_n]_s^2
\le C_1 + C_2 [u_n]_s^{\frac{\gamma_p}{s}}+C_3 [v_n]_s^{\frac{\gamma_q}{s} }.
\]
Since $\frac{\gamma_p}{s}<2$ and $\frac{\gamma_q}{s}<2$, it follows that
$\{[u_n]_s^2+[v_n]_s^2\}$ is bounded.
Together with the fixed $L^2$ constraints, we conclude that
$\{(u_n,v_n)\}$ is bounded in $H^s(\mathbb R^N)^2$.

Next, testing \eqref{eqn:fractional-PS-equation-1} by $u_n$ and $v_n$, respectively, we get
\[
[u_n]_s^2+\lambda_{1,n}a_1
=
\mu_1\|u_n\|_p^p
+\nu\alpha\int_{\mathbb R^N}u_n^\alpha v_n^\beta\,dx
+o_n(1),
\]
and
\[
[v_n]_s^2+\lambda_{2,n}b_1
=
\mu_2\|v_n\|_q^q
+\nu\beta\int_{\mathbb R^N}u_n^\alpha v_n^\beta\,dx
+o_n(1).
\]
Since $\{(u_n,v_n)\}$ is bounded in $H^s(\mathbb R^N)^{2}$, all terms on the
right-hand sides are bounded. Therefore, $\{\lambda_{1,n}\}$ and
$\{\lambda_{2,n}\}$ are bounded in $\mathbb R$.
\end{proof}

\begin{lemma}\label{lem: un-xi1-concentration-1}
Let $\{(u_n,v_n)\}$ be the sequence in
Lemma~\ref{lem:un-PSP-bounded-1}, and let
$\xi_1,\xi_2,\eta_1,\eta_2,\eta_3$ be its concentration
defect measures, defined as in
\eqref{eqn:limit-un-vn-R-1}.
For every $x_0\in\mathbb R^N$, the masses
\begin{equation*}
\xi_1(\{(x_0,0)\}),\quad
\xi_2(\{(x_0,0)\}),\quad
\eta_1(\{x_0\}),\quad
\eta_2(\{x_0\}),\quad
\eta_3(\{x_0\})
\end{equation*}
are either all zero or all positive. Moreover,
\begin{equation*}
\eta_{\infty,1}
=
\eta_{\infty,2}
=
\eta_{\infty,3}
=
0.
\end{equation*}
\end{lemma}

\begin{proof}
By Lemma~\ref{lem:un-PSP-bounded-1},
$\{(u_n,v_n)\}$ is bounded in
$H^s(\mathbb R^N)^2$, and both multiplier sequences
are bounded.
Hence, Lemma~\ref{lem:Localization-fractional-energy},
applied to \eqref{eqn:fractional-PS-equation-1},
implies
\begin{equation*}
\xi_1(\{(x_0,0)\})
=
\nu\alpha\,\eta_3(\{x_0\}),
\qquad
\xi_2(\{(x_0,0)\})
=
\nu\beta\,\eta_3(\{x_0\}).
\end{equation*}
By the localized fractional Sobolev trace inequality
and H\"older's inequality,
\begin{equation*}
S_s\eta_i(\{x_0\})^{\frac{2}{2_s^*}}
\leq
\xi_i(\{(x_0,0)\}),
\qquad i=1,2,
\end{equation*}
and
\begin{equation*}
\eta_3(\{x_0\})
\leq
\eta_1(\{x_0\})^{\frac{\alpha}{2_s^*}}
\eta_2(\{x_0\})^{\frac{\beta}{2_s^*}}.
\end{equation*}
If $\eta_3(\{x_0\})=0$, the identities imply
$\xi_1(\{(x_0,0)\})=\xi_2(\{(x_0,0)\})=0$,
and the trace inequality implies
$\eta_1(\{x_0\})=\eta_2(\{x_0\})=0$.
If $\eta_3(\{x_0\})>0$, both energy masses are positive,
and H\"older's inequality implies
$\eta_1(\{x_0\}),\eta_2(\{x_0\})>0$.

To exclude critical concentration at infinity,
recall that $1/2<s<N/2$ and $u_n,v_n$ are radial.
By the fractional radial lemma
\cite[Proposition~1]{ChoOzawa2009},
\begin{equation*}
|u_n(x)|+|v_n(x)|
\leq
C|x|^{-\frac{N-2s}{2}}
\bigl([u_n]_s+[v_n]_s\bigr)
\leq
C|x|^{-\frac{N-2s}{2}},
\qquad x\neq0,
\end{equation*}
with $C>0$ independent of $n$.
Since
$\frac{N-2s}{2}(2_s^*-2)=2s$,
\begin{equation*}
\begin{aligned}
\sup_n
\int_{|x|>R}
\bigl(|u_n|^{2_s^*}+|v_n|^{2_s^*}\bigr)\,dx
&\leq
CR^{-2s}
\sup_n\bigl(\|u_n\|_2^2+\|v_n\|_2^2\bigr)\\
&=
C(a_1+b_1)R^{-2s}
\longrightarrow0
\qquad\text{as }R\to\infty.
\end{aligned}
\end{equation*}
Thus $\eta_{\infty,1}=\eta_{\infty,2}=0$.
Finally, H\"older's inequality gives
\begin{equation*}
0\leq\eta_{\infty,3}
\leq
\eta_{\infty,1}^{\frac{\alpha}{2_s^*}}
\eta_{\infty,2}^{\frac{\beta}{2_s^*}}
=
0.
\end{equation*}
\end{proof}

\begin{remark}\label{rem:fractional-energy-concentration-1}
By Lemma~\ref{lem: un-xi1-concentration-1} and
Remark~\ref{rek:least-xi-energy-1}, for every
$x_0\in\mathbb R^N$ with $\eta_3(\{x_0\})>0$,
\begin{equation*}
\begin{aligned}
&\frac12
\bigl(\xi_1(\{(x_0,0)\})+\xi_2(\{(x_0,0)\})\bigr)
-\nu\eta_3(\{x_0\})\\
&\qquad=
\frac{2s}{N-2s}\nu\eta_3(\{x_0\})\\
&\qquad\geq
\frac{2s}{N-2s}
\nu^{-\frac{N-2s}{2s}}
\alpha^{-\frac{\alpha(N-2s)}{4s}}
\beta^{-\frac{\beta(N-2s)}{4s}}
S_s^{\frac{N}{2s}}.
\end{aligned}
\end{equation*}
Since $N\geq2$ and $\eta_3$ is a finite
rotation-invariant measure, every nonzero atom of
$\eta_3$ lies at the origin.
\end{remark}

\begin{corollary}\label{cor:psp-un-vn-compactness}
Under the assumptions of
Theorem~\ref{thm:mass-subcritical-critical-1},
let $\nu\in(0,\nu_0)$,
$(a_1,b_1)\in(0,a]\times(0,b]$, and let
$\{(u_n,v_n)\}\subset T_{\mathrm{rad}}(a_1,b_1)$
be a nonnegative
$(PSP)_{M_{\nu,s}(a_1,b_1)}$ sequence for
$I_\nu|_{T_{\mathrm{rad}}(a_1,b_1)}$.
If
\begin{equation*}
0<M_{\nu,s}(a_1,b_1)
<
m_{\nu,s}(a_1,b_1)
+
\frac{2s}{N-2s}
\nu^{-\frac{N-2s}{2s}}
\alpha^{-\frac{\alpha(N-2s)}{4s}}
\beta^{-\frac{\beta(N-2s)}{4s}}
S_s^{\frac{N}{2s}},
\end{equation*}
then, up to a subsequence,
\begin{equation*}
(u_n,v_n)\longrightarrow(\bar u,\bar v)
\quad\text{in }D^{s,2}(\mathbb R^N)^2,
\end{equation*}
where
$(\bar u,\bar v)\in H_{\mathrm{rad}}^s(\mathbb R^N)^2$
and $\bar u\not\equiv0$, $\bar v\not\equiv0$.
\end{corollary}

\begin{proof}
By Lemma~\ref{lem:un-PSP-bounded-1} and the compact
radial embedding, after passing to a subsequence,
\begin{equation*}
\begin{gathered}
(u_n,v_n)\rightharpoonup(\bar u,\bar v)
\quad\text{in }H_{\mathrm{rad}}^s(\mathbb R^N)^2,\\
u_n\longrightarrow\bar u
\quad\text{in }L^p(\mathbb R^N),
\qquad
v_n\longrightarrow\bar v
\quad\text{in }L^q(\mathbb R^N),\\
(u_n,v_n)\longrightarrow(\bar u,\bar v)
\quad\text{a.e. in }\mathbb R^N,\\
\lambda_{1,n}\longrightarrow\bar\lambda_1,
\qquad
\lambda_{2,n}\longrightarrow\bar\lambda_2.
\end{gathered}
\end{equation*}
In particular, $\bar u,\bar v\geq0$.
Since the critical nonlinearities are bounded in
$L^{2_s^*/(2_s^*-1)}(\mathbb R^N)$,
their almost everywhere convergence implies weak
convergence in this space.
Passing to the limit in
\eqref{eqn:fractional-PS-equation-1}, we obtain
\begin{equation*}
\begin{cases}
(-\Delta)^s\bar u+\bar\lambda_1\bar u
=
\mu_1\bar u^{p-1}
+\nu\alpha\bar u^{\alpha-1}\bar v^\beta,\\
(-\Delta)^s\bar v+\bar\lambda_2\bar v
=
\mu_2\bar v^{q-1}
+\nu\beta\bar u^\alpha\bar v^{\beta-1}.
\end{cases}
\end{equation*}
Set
\begin{equation*}
\bar a:=\|\bar u\|_2^2\leq a_1,
\qquad
\bar b:=\|\bar v\|_2^2\leq b_1.
\end{equation*}

Fractional Brezis--Kato estimates and interior
regularity imply
$\bar u,\bar v\in C_{\mathrm{loc}}^1(\mathbb R^N)$,
since $s>1/2$.
Moreover,
$\bar u^2,\bar v^2,\bar u^p,\bar v^q,
\bar u^\alpha\bar v^\beta\in L^1(\mathbb R^N)$.
Applying the fractional Pohozaev identity to the
limiting system, with cutoffs in the extension
variables and then passing to infinity, gives
\begin{equation*}
\begin{aligned}
&\frac{N-2s}{2}
\bigl([\bar u]_s^2+[\bar v]_s^2\bigr)
+\frac N2
\bigl(\bar\lambda_1\bar a+\bar\lambda_2\bar b\bigr)\\
&\qquad=
\frac{N\mu_1}{p}\|\bar u\|_p^p
+\frac{N\mu_2}{q}\|\bar v\|_q^q
+N\nu\int_{\mathbb R^N}
\bar u^\alpha\bar v^\beta\,dx.
\end{aligned}
\end{equation*}
Testing the equations for $\bar u$ and $\bar v$
with $\bar u$ and $\bar v$, respectively, and
eliminating the multiplier terms, we obtain
\begin{equation*}
P_{\nu,s}(\bar u,\bar v)=0.
\end{equation*}

We first establish
$I_\nu(\bar u,\bar v)\geq m_{\nu,s}(\bar a,\bar b)$.
If $\bar a\bar b>0$, this follows from
Theorem~\ref{thm:ground-state-1}.
If $\bar a=\bar b=0$, it follows from
$I_\nu(0,0)=m_{\nu,s}(0,0)=0$.
Suppose now that
$\bar a\bar b=0<\bar a+\bar b$.
Since the mixed term vanishes,
$P_{\nu,s}(\bar u,\bar v)=0$ implies
\begin{equation*}
\begin{aligned}
I_\nu(t\star\bar u,t\star\bar v)
&=
\frac{\mu_1}{p}
\left(
\frac{\gamma_p}{2s}t^{2s}-t^{\gamma_p}
\right)\|\bar u\|_p^p\\
&\quad+
\frac{\mu_2}{q}
\left(
\frac{\gamma_q}{2s}t^{2s}-t^{\gamma_q}
\right)\|\bar v\|_q^q
<0,
\qquad 0<t\leq1.
\end{aligned}
\end{equation*}
By Lemma~\ref{lem:estimate-m-leq-I}, this scaling
path cannot intersect $B_{\rho_0}^{\bar a,\bar b}$.
Since
\begin{equation*}
[t\star\bar u]_s^2+[t\star\bar v]_s^2
=
t^{2s}\bigl([\bar u]_s^2+[\bar v]_s^2\bigr)
\longrightarrow0
\quad\text{as }t\to0^+,
\end{equation*}
we have
$(\bar u,\bar v)\in A_{\rho_0}^{\bar a,\bar b}$,
and hence
$I_\nu(\bar u,\bar v)\geq m_{\nu,s}(\bar a,\bar b)$.
Consequently, Lemma~\ref{lem:additional-inequality-1}
implies
\begin{equation*}
I_\nu(\bar u,\bar v)
\geq
m_{\nu,s}(\bar a,\bar b)
\geq
m_{\nu,s}(a_1,b_1).
\end{equation*}

Set $w_n:=u_n-\bar u$ and $z_n:=v_n-\bar v$,
and define the defect measures as in
\eqref{eqn:limit-un-vn-R-1}.
By the fractional concentration-compactness principle
\cite[Theorem~1.5]{PalatucciPisante2014},
$\eta_1$ and $\eta_2$ are purely atomic.
Since they are finite and invariant under rotations,
and $N\geq2$, their atoms can occur only at the origin.
H\"older's inequality for the limiting measures
then implies
\begin{equation*}
\eta_j=\eta_j(\{0\})\delta_0,
\qquad j=1,2,3.
\end{equation*}
Moreover, Lemma~\ref{lem: un-xi1-concentration-1}
gives
$\eta_{\infty,1}=\eta_{\infty,2}=\eta_{\infty,3}=0$.
Since $\bar u,\bar v\in L^{2_s^*}(\mathbb R^N)$,
the critical tails of $w_n,z_n$ also vanish.
Therefore,
\begin{equation*}
\int_{\mathbb R^N}|w_n|^\alpha|z_n|^\beta\,dx
\longrightarrow
\eta_3(\{0\}).
\end{equation*}
By the mixed Brezis--Lieb lemma,
\begin{equation*}
\int_{\mathbb R^N}u_n^\alpha v_n^\beta\,dx
=
\int_{\mathbb R^N}\bar u^\alpha\bar v^\beta\,dx
+
\int_{\mathbb R^N}|w_n|^\alpha|z_n|^\beta\,dx
+o_n(1).
\end{equation*}

Using Hilbert space splitting, the strong
$L^p\times L^q$ convergence, and
$P_{\nu,s}(u_n,v_n)=o_n(1)$,
$P_{\nu,s}(\bar u,\bar v)=0$, we obtain
\begin{equation*}
\begin{aligned}
[w_n]_s^2+[z_n]_s^2
&=
\nu2_s^*
\int_{\mathbb R^N}|w_n|^\alpha|z_n|^\beta\,dx
+o_n(1)\\
&\longrightarrow
\nu2_s^*\eta_3(\{0\}).
\end{aligned}
\end{equation*}
Hence the energy splitting gives
\begin{equation*}
\begin{aligned}
M_{\nu,s}(a_1,b_1)
&=
I_\nu(\bar u,\bar v)
+\left(\frac{2_s^*}{2}-1\right)
\nu\eta_3(\{0\})\\
&=
I_\nu(\bar u,\bar v)
+\frac{2s}{N-2s}\nu\eta_3(\{0\}).
\end{aligned}
\end{equation*}
If $\eta_3(\{0\})>0$, then
Remark~\ref{rem:fractional-energy-concentration-1}
and the lower bound for $I_\nu(\bar u,\bar v)$ imply
\begin{equation*}
M_{\nu,s}(a_1,b_1)
\geq
m_{\nu,s}(a_1,b_1)
+
\frac{2s}{N-2s}
\nu^{-\frac{N-2s}{2s}}
\alpha^{-\frac{\alpha(N-2s)}{4s}}
\beta^{-\frac{\beta(N-2s)}{4s}}
S_s^{\frac{N}{2s}},
\end{equation*}
contrary to the assumed upper bound.
Thus $\eta_3(\{0\})=0$, and consequently
\begin{equation*}
[w_n]_s^2+[z_n]_s^2\longrightarrow0,
\qquad
I_\nu(\bar u,\bar v)=M_{\nu,s}(a_1,b_1)>0.
\end{equation*}

Finally, if $\bar u\equiv0$ or $\bar v\equiv0$,
then $P_{\nu,s}(\bar u,\bar v)=0$ implies
\begin{equation*}
\begin{aligned}
I_\nu(\bar u,\bar v)
&=
\frac{\mu_1}{p}
\left(\frac{\gamma_p}{2s}-1\right)
\|\bar u\|_p^p\\
&\quad+
\frac{\mu_2}{q}
\left(\frac{\gamma_q}{2s}-1\right)
\|\bar v\|_q^q
\leq0,
\end{aligned}
\end{equation*}
which contradicts
$I_\nu(\bar u,\bar v)=M_{\nu,s}(a_1,b_1)>0$.
Therefore, $\bar u\not\equiv0$ and
$\bar v\not\equiv0$.
\end{proof}

By Lemma~\ref{lem:un-PSP-bounded-1}, the sequences
$\{\lambda_{1,n}\}$ and $\{\lambda_{2,n}\}$ are bounded.
Hence, after passing to a subsequence, there exist
$\bar\lambda_1,\bar\lambda_2\in\mathbb R$ such that
\begin{equation*}
\lambda_{1,n}\to\bar\lambda_1,
\qquad
\lambda_{2,n}\to\bar\lambda_2.
\end{equation*}
Passing to the limit in \eqref{eqn:fractional-PS-equation-1}, we find that
$(\bar u,\bar v)$ satisfies
\begin{equation}\label{eqn:limit-un-vn-lambdan-1}
\begin{cases}
(-\Delta)^s\bar u+\bar\lambda_1\bar u
=\mu_1\bar u^{p-1}
+\nu\alpha\bar u^{\alpha-1}\bar v^\beta
&\text{in }\mathbb R^N,\\[4pt]
(-\Delta)^s\bar v+\bar\lambda_2\bar v
=\mu_2\bar v^{q-1}
+\nu\beta\bar u^\alpha\bar v^{\beta-1}
&\text{in }\mathbb R^N.
\end{cases}
\end{equation}
Testing the first equation in
\eqref{eqn:limit-un-vn-lambdan-1} with $\bar u$, we have
\begin{equation*}
\bar\lambda_1\|\bar u\|_2^2
=
\mu_1\|\bar u\|_p^p
+\nu\alpha\int_{\mathbb R^N}\bar u^\alpha\bar v^\beta\,dx
-[\bar u]_s^2.
\end{equation*}
On the other hand, testing the first equation in
\eqref{eqn:fractional-PS-equation-1} with $u_n$ yields
\begin{equation*}
\lambda_{1,n}a_1
=
\mu_1\|u_n\|_p^p
+\nu\alpha\int_{\mathbb R^N}u_n^\alpha v_n^\beta\,dx
-[u_n]_s^2
+o_n(1).
\end{equation*}
By the $D^{s,2}(\mathbb R^N)$-compactness established in
Corollary~\ref{cor:psp-un-vn-compactness}, together with the compact embedding, we have
\begin{equation*}
\bar\lambda_1\|\bar u\|_2^2
=
\lim_{n\to\infty}\lambda_{1,n}a_1
=
\bar\lambda_1a_1.
\end{equation*}
Hence,
\begin{equation}\label{eqn:lambda-bar-u-1}
\bar\lambda_1
\bigl(\|\bar u\|_2^2-a_1\bigr)=0.
\end{equation}
Applying the same argument to the second equations in \eqref{eqn:fractional-PS-equation-1} and
\eqref{eqn:limit-un-vn-lambdan-1}, we obtain
\begin{equation}\label{eqn:lambda-bar-v-1}
\bar\lambda_2
\bigl(\|\bar v\|_2^2-b_1\bigr)=0.
\end{equation}
We have thus obtained the following conclusion.

\begin{corollary}\label{cor:bar-u-v-1}
It follows that $\bigl(\|\bar u\|_2^2-a_1\bigr)\bigl(\|\bar v\|_2^2-b_1\bigr)=0$. In particular, at least one of the convergences $u_n\to\bar u~\text{or} ~v_n\to\bar v$ holds strongly in $L^2(\mathbb R^N)$.
\end{corollary}

\begin{proof}
Repeating the argument used in the proof of
Lemma~\ref{lem:one-of-positive-lambda-1}, we obtain
\begin{equation*}
\bar\lambda_1\|\bar u\|_2^2
+\bar\lambda_2\|\bar v\|_2^2>0.
\end{equation*}
Hence, at least one of $\bar\lambda_1$ and $\bar\lambda_2$ is nonzero.
It then follows from
\eqref{eqn:lambda-bar-u-1} and
\eqref{eqn:lambda-bar-v-1} that $\|\bar u\|_2^2=a_1~\text{or}~ \|\bar v\|_2^2=b_1.$
Therefore,
\begin{equation*}
\bigl(\|\bar u\|_2^2-a_1\bigr)
\bigl(\|\bar v\|_2^2-b_1\bigr)=0.
\end{equation*}
Since
$u_n\rightharpoonup\bar u,~v_n\rightharpoonup\bar v~\text{in }L^2(\mathbb R^N)$,
 $\|u_n\|_2^2=a_1$ and $\|v_n\|_2^2=b_1$,
we deduce that at least one of
$u_n\to\bar u$ and $v_n\to\bar v$ holds strongly in
$L^2(\mathbb R^N)$.
\end{proof}

\begin{lemma}\label{lem:bar-u-bar-v-1}
Let $(\bar u,\bar v)$ be the limit obtained in
Corollary~\ref{cor:psp-un-vn-compactness}. Then
\begin{equation*}
(\bar u,\bar v)\in T_{\mathrm{rad}}(a_1,b_1),
\qquad
(u_n,v_n)\longrightarrow(\bar u,\bar v)
\quad\text{in }L^2(\mathbb R^N)^2.
\end{equation*}
\end{lemma}

\begin{proof}
By Corollaries~\ref{cor:psp-un-vn-compactness}
and~\ref{cor:bar-u-v-1},
\begin{equation*}
0<\bar a=\|\bar u\|_2^2\leq a_1,
\qquad
0<\bar b=\|\bar v\|_2^2\leq b_1,
\qquad
(\bar a-a_1)(\bar b-b_1)=0.
\end{equation*}
Assume first that $\bar a=a_1$ and, by contradiction,
$\bar b<b_1$.
Since
\begin{equation*}
P_{\nu,s}(\bar u,\bar v)=0,
\qquad
I_\nu(\bar u,\bar v)=M_{\nu,s}(a_1,b_1)>0,
\end{equation*}
Corollary~\ref{cor:I-u-v-t} implies
\begin{equation*}
M_{\nu,s}(a_1,b_1)
=
\max_{\tau>0}
I_\nu(\tau\star\bar u,\tau\star\bar v).
\end{equation*}
Moreover, these identities and $\gamma_p,\gamma_q<2s$
imply
$\int_{\mathbb R^N}\bar u^\alpha\bar v^\beta\,dx>0$.
Hence, by \eqref{eqn:scaling-energy-local},
\begin{equation*}
I_\nu(\tau\star\bar u,\tau\star\bar v)
\longrightarrow-\infty
\quad\text{as }\tau\to\infty.
\end{equation*}
Choose $t_2>1$ such that
\begin{equation*}
I_\nu(t_2\star\bar u,t_2\star\bar v)
<2m_{\nu,s}(a_1,b_1).
\end{equation*}
Let $w:=w_{q,\mu_2,b_1-\bar b}$ and
$\phi:=t_2^{-1}\star w$.
By the scalar Pohozaev identity,
\begin{equation*}
\|\phi\|_2^2=\|w\|_2^2=b_1-\bar b,
\qquad
[w]_s^2=\frac{\gamma_q\mu_2}{sq}\|w\|_q^q.
\end{equation*}
Since $0<\gamma_q<2s$, for $0<\tau\leq t_2$,
\begin{equation*}
I_\nu(0,\tau\star\phi)
=
I_\nu\left(0,\frac{\tau}{t_2}\star w\right)=
\frac{\mu_2}{q}\|w\|_q^q
\left[
\frac{\gamma_q}{2s}
\left(\frac{\tau}{t_2}\right)^{2s}
-
\left(\frac{\tau}{t_2}\right)^{\gamma_q}
\right]
<0.
\end{equation*}
Choose $t_1\in(0,1)$ such that $
t_1^{2s}
\bigl([\bar u]_s^2+[\bar v]_s^2+[\phi]_s^2\bigr)
<\bar\rho.$
For $t\in[0,1]$, set $
\sigma(t):=t_1+(t_2-t_1)t$ and $
\gamma(t):=(\gamma_1(t),\gamma_2(t))
:=
\bigl(
\sigma(t)\star\bar u^*,
\sigma(t)\star\{\bar v,\phi\}^*
\bigr).
$
By Lemma~\ref{lem:estiamte-u-v-1}(iii), (iv),
\begin{equation*}
\|\bar u^*\|_2^2=a_1,
\qquad
\|\{\bar v,\phi\}^*\|_2^2
=\bar b+\|\phi\|_2^2=b_1.
\end{equation*}
Thus, the continuity of the scaling in $H^s(\mathbb R^N)$
implies
$\gamma\in C([0,1],T_{\mathrm{rad}}(a_1,b_1))$.

Since $\{\bar u,0\}^*=\bar u^*$,
Lemma~\ref{lem:estiamte-u-v-1}(iii), (iv) and
\eqref{eqn:u-v-alpha-beta-1} imply
\begin{equation*}
\begin{aligned}
[\bar u^*]_s^2+[\{\bar v,\phi\}^*]_s^2
&\leq
[\bar u]_s^2+[\bar v]_s^2+[\phi]_s^2,\\
\|\bar u^*\|_p^p&=\|\bar u\|_p^p,\\
\|\{\bar v,\phi\}^*\|_q^q
&=\|\bar v\|_q^q+\|\phi\|_q^q,
\end{aligned}
\end{equation*}
and
\begin{equation*}
\int_{\mathbb R^N}
(\bar u^*)^\alpha
\bigl(\{\bar v,\phi\}^*\bigr)^\beta\,dx
\geq
\int_{\mathbb R^N}\bar u^\alpha\bar v^\beta\,dx.
\end{equation*}
Consequently, for every $t\in[0,1]$,
\begin{equation*}
I_\nu(\gamma(t))
\leq
I_\nu(\sigma(t)\star\bar u,\sigma(t)\star\bar v)
+
I_\nu(0,\sigma(t)\star\phi).
\end{equation*}
In particular,
\begin{equation*}
\begin{aligned}
[\gamma_1(0)]_s^2+[\gamma_2(0)]_s^2
&\leq
t_1^{2s}
\bigl([\bar u]_s^2+[\bar v]_s^2+[\phi]_s^2\bigr)
<\bar\rho,\\
I_\nu(\gamma(1))
&\leq
I_\nu(t_2\star\bar u,t_2\star\bar v)+I_\nu(0,w)\\
&<2m_{\nu,s}(a_1,b_1).
\end{aligned}
\end{equation*}
Hence $\gamma\in\Gamma_\nu^{a_1,b_1}$.

Since $\tau\mapsto I_\nu(0,\tau\star\phi)$ is
continuous and negative on $[t_1,t_2]$,
\begin{equation}\label{eqn:I-M-a-b-1}
\begin{aligned}
\max_{t\in[0,1]}I_\nu(\gamma(t))
&\leq
M_{\nu,s}(a_1,b_1)
+
\max_{\tau\in[t_1,t_2]}I_\nu(0,\tau\star\phi)\\
&<
M_{\nu,s}(a_1,b_1).
\end{aligned}
\end{equation}
This contradicts
\begin{equation*}
M_{\nu,s}(a_1,b_1)
=
\inf_{\gamma\in\Gamma_\nu^{a_1,b_1}}
\max_{t\in[0,1]}I_\nu(\gamma(t)).
\end{equation*}
Therefore $\bar b=b_1$.

Interchanging the two components, together with
$(p,\mu_1,\alpha)$ and $(q,\mu_2,\beta)$,
treats the alternative $\bar b=b_1$.
Thus
$(\bar a,\bar b)=(a_1,b_1)$ and
$(\bar u,\bar v)\in T_{\mathrm{rad}}(a_1,b_1)$.
Finally, weak convergence in $L^2(\mathbb R^N)^2$
implies
\begin{equation*}
\|u_n-\bar u\|_2^2+\|v_n-\bar v\|_2^2
=
a_1+b_1-\bar a-\bar b+o_n(1)
\longrightarrow0.
\end{equation*}
\end{proof}

\begin{remark}\label{rek:lambda-positive-1}
Standard regularity theory and the strong maximum principle imply that
$\bar u,\bar v>0$ in $\mathbb R^N$. Assume that $2s<N\leq4s$. Then $\bar\lambda_1>0, \bar\lambda_2>0$.
Indeed, if $\bar\lambda_1\leq0$, then
\begin{equation*}
(-\Delta)^s\bar u=\mu_1\bar u^{p-1}+\nu\alpha\bar u^{\alpha-1}\bar v^\beta-\bar\lambda_1\bar u\geq\mu_1\bar u^{p-1}\quad\text{in }\mathbb R^N.
\end{equation*}
Since $1<p-1<1+\frac{4s}{N}\leq\frac{N}{N-2s}$, the Liouville-type theorem
\cite[Theorem~1.3]{FelmerQuaas2011} yields
$\bar u\equiv0$, contradicting $\|\bar u\|_2^2>0$.
Thus, $\bar\lambda_1>0$. Repeating the argument for the second equation yields
$\bar\lambda_2>0$.

When $N>4s$, the above Liouville argument is no longer available in
general, since the assumptions do not guarantee that $\max\{p-1,q-1\}\leq\frac{N}{N-2s}$. Nevertheless, since $\bar\lambda_1\|\bar u\|_2^2+\bar\lambda_2\|\bar v\|_2^2>0$,
we still have $\max\{\bar\lambda_1,\bar\lambda_2\}>0$.
\end{remark}

\begin{proof}[\rm \textbf{Proof of Theorem \ref{thm:Fractional-mountain-pass-solution}}]
By Remark~\ref{rek:title-u-v-1}, there exists a nonnegative $(PSP)_{M_{\nu,s}(a_1,b_1)}$ sequence $\{(u_n,v_n)\}\subset T_{\rm rad}(a_1,b_1)$ for $I_\nu|_{T_{\rm rad}(a_1,b_1)}$ such that
\begin{equation*}
I_\nu(u_n,v_n) \to M_{\nu,s}(a_1,b_1),\quad \bigl(I_\nu|_{T_{\rm rad}(a_1,b_1)}\bigr)'(u_n,v_n) \to0,\quad P_{\nu,s}(u_n,v_n) \to0 \quad\text{as}~n\to\infty.
\end{equation*}
Using Lemma~\ref{lem:mountain-pass-lower-bounded},
Lemma~\ref{lem:estimate-Hn-M-nu-tn}, and
Proposition~\ref{pro:Hn-tn-n-1}, we obtain, for all sufficiently large $n$,
\begin{equation*}
\begin{aligned}
0
<
M_{\nu,s}(a_1,b_1)
\leq H_n(t_n)<
m_{\nu,s}(a_1,b_1)
+\frac{2s}{N-2s}
\nu^{-\frac{N-2s}{2s}}
\alpha^{-\frac{\alpha(N-2s)}{4s}}
\beta^{-\frac{\beta(N-2s)}{4s}}
S_s^{\frac{N}{2s}}.
\end{aligned}
\end{equation*}
By Corollary~\ref{cor:psp-un-vn-compactness} and
Lemma~\ref{lem:bar-u-bar-v-1}, after passing to a subsequence, we deduce that $
(u_n,v_n)\to(\bar u,\bar v)~\text{in }H^s(\mathbb R^N)^2$, with $(\bar u,\bar v)\in T_{\rm rad}(a_1,b_1)$.
In particular, $I_\nu(\bar u,\bar v)=M_{\nu,s}(a_1,b_1)$. Passing to the limit in
\eqref{eqn:fractional-PS-equation-1}, we obtain
\eqref{eqn:limit-un-vn-lambdan-1}. Hence,
$(\bar u,\bar v,\bar\lambda_1,\bar\lambda_2)$ is a normalized radial
solution of \eqref{eqn:fractional-system-1}.
Since $\bar u,\bar v\geq0, \|\bar u\|_2^2=a_1>0,$ and $\|\bar v\|_2^2=b_1>0$, by standard regularity theory and the strong maximum principle, we deduce that $\bar u>0,\bar v>0~\text{in }\mathbb R^N$.
This completes the proof.
\end{proof}

\appendix

\setcounter{theorem}{0}
\setcounter{equation}{0}
\renewcommand{\thetheorem}{A.\arabic{theorem}}
\renewcommand{\theequation}{A.\arabic{equation}}

{\raggedright\section{Auxiliary estimates}}
This appendix contains three auxiliary inequalities used in the
estimation of the mountain-pass level.

\begin{lemma} \cite[Lemma 3.11]{GuoHeShuaiZhong2026} \label{lem:alpha-beta-L1-L2-1}
Let $\alpha>1$, $\beta>1$, $\alpha+\beta>3$, and let
$0<L_1\leq L_2<\infty$. Then there exist constants $A_1>0$ and
$A_2>0$ such that
\begin{equation}\label{eqn:t1-alpha-beta-A-B-1}
\begin{aligned}
(t_1+\tau)^\alpha(t_2+\tau)^\beta
-t_1^\alpha t_2^\beta-\tau^{\alpha+\beta}
-\alpha t_1^{\alpha-1}t_2^\beta\tau
-\beta t_2^{\beta-1}t_1^\alpha\tau  \geq A_1\tau^{\alpha+\beta-1}-A_2\tau^2
\end{aligned}
\end{equation}
for all $(t_1,t_2,\tau)\in [L_1,L_2]^2\times \mathbb R^{+}$.
\end{lemma}

\begin{lemma}\cite[Lemma 3.13]{GuoHeShuaiZhong2026}\label{lem:t1-tau1-1}
Let $\alpha>1$ and $\beta>1$. Then, for any
$t_1, t_2, \tau_1, \tau_2\in\mathbb R^+$, it holds that
\begin{equation}
\begin{aligned}
&(t_1+t_2)^\alpha(\tau_1+\tau_2)^\beta
-t_1^\alpha \tau_1^\beta
-\alpha t_1^{\alpha-1}\tau_1^\beta t_2
-\beta t_1^\alpha \tau_1^{\beta-1}\tau_2
-t_2^\alpha \tau_2^\beta
\geq 0 .
\end{aligned}
\end{equation}
\end{lemma}

\begin{lemma}\cite[Lemma 3.14]{GuoHeShuaiZhong2026}\label{lem:L1-L2-eta-1}
Let $0<L_1\leq L_2<+\infty$ and $\eta>2$, then there exists some $A>0$ such that
\[
(t+\tau)^\eta-t^\eta-\eta t^{\eta-1}\tau\geq A \tau^\eta,\quad
\forall (t,\tau)\in [L_1,L_2]\times [0,+\infty).
\]
\end{lemma}

\subsection*{Acknowledgments}
The research has been supported by the National Natural Science Foundation of China [No.12371121].

\subsection*{Conflict of interest}

No potential conflict of interest was reported by the author(s).

\subsection*{Data Availability}

Data sharing is not applicable to this article as no new data
were created or analyzed in this study.

\vspace{0.8em}

\bibliographystyle{elsarticle-num}

\end{document}